\documentclass[11pt]{article}

\usepackage{etoolbox}
\usepackage{setspace}

\usepackage{amsmath}
\usepackage{amssymb}
\usepackage{amsthm}
\usepackage[dvipsnames]{xcolor}
\usepackage{tikz}
\usepackage{bm}
\IfFileExists{bbm.sty}{\usepackage{bbm}}{}
\usepackage{color}
\usepackage{comment}
\IfFileExists{dsfont.sty}{\usepackage{dsfont}}{}
\usepackage{etoolbox}
\usepackage{fullpage}
\usepackage[utf8]{inputenc}
\usepackage{mathtools}
\usepackage{multirow} % for multirow in tables
\usepackage{pgf}
\usepackage{pgfplots}
\usepackage{placeins} % for \FloatBarrier 
\usepackage{tcolorbox}
\usepackage[final]{pdfpages}
\usepackage{subcaption}
\usepackage{hyperref}
\usepackage{enumitem}
\usepackage{booktabs}

\usetikzlibrary{patterns}
\usepgfplotslibrary{groupplots}

\theoremstyle{plain}
\usepackage{amsthm}
\newtheorem{theorem}{Theorem}%[chapter]
\newtheorem{proposition}[theorem]{Proposition}
\newtheorem{corollary}[theorem]{Corollary}
\newtheorem{lemma}[theorem]{Lemma}

\theoremstyle{definition}

\newtheorem{example}[theorem]{Example}

\theoremstyle{remark}

\numberwithin{equation}{section}
\numberwithin{theorem}{section}
\theoremstyle{plain}

\newtheorem*{assumptionS*}{Assumption S}

\newtheorem*{assumptionT*}{Assumption T}

\newtheorem*{assumptionU*}{Assumption U}

\newtheorem*{assumptionR*}{Assumption R}

\newtheorem*{assumptionP*}{Assumption P}

\newtheorem*{assumptionC1*}{Assumption C1}

\newtheorem*{assumptionC2*}{Assumption C2}

\newtheorem*{modelA*}{Model A}

\newtheorem*{modelB*}{Model B}

\def\bs{\boldsymbol}

\def\mcl{\mathcal}
\def\mbb{\mathbb}

\def\d{\mathop{}\!\mathrm d}

\def\E{\mathop{}\!\mbb{E}}

\def\e{\mathrm{e}}

\def\PP{\mcl P}

\renewcommand\le{\leqslant}
\renewcommand\ge{\geqslant}

\def\R{\mbb R}

\def\V{\mbb V}

\def\Z{\mbb Z}
\def\W{\mbb W}

\def\xx{\bs x}
\def\yy{\bs y}

\def\00{\bs 0}

\def\Vol{\operatorname{Vol}}

\def\b{\beta}

\def\bet{\begin{theorem}}
\def\ent{\end{theorem}}
\def\bepr{\begin{proposition}}
\def\enpr{\end{proposition}}
\def\bel{\begin{lemma}}
\def\enl{\end{lemma}}
\def\bec{\begin{corollary}}
\def\enc{\end{corollary}}
\def\bep{\begin{proof}}
\def\enp{\end{proof}}
\def\been{\begin{enumerate}}
\def\enen{\end{enumerate}}

\def\({\left(}
\def\){\right)}

\def\mc{\mathcal}

\usepackage[a4paper, width=15cm, height=24cm]{geometry}
\usepackage{fullpage}

\pgfplotsset{compat=1.18}

\usetikzlibrary{arrows.meta}
\begin{document}

\title{Functional CLT for zigzag persistent Betti numbers in dynamic Boolean models}
\author{Nikolaj N. Lundbye$^{1}$, Rasmus S. Davidsen$^{2}$, and Christian Hirsch$^{3}$}

\maketitle
\footnotetext[1]{\begin{tabular}[t]{@{}l@{}}
Department of Mathematics, Aarhus University, Denmark.\\
Email: \texttt{nnl@math.au.dk}. Corresponding author.
\end{tabular}}
\thispagestyle{empty}
\footnotetext[2]{\begin{tabular}[t]{@{}l@{}}
Department of Electrical and Computer Engineering, Aarhus University, Denmark.\\
Email: \texttt{rasda@ece.au.dk}.
\end{tabular}}
\footnotetext[3]{\begin{tabular}[t]{@{}l@{}}
Department of Mathematics, Aarhus University, Denmark.\\
Email: \texttt{hirsch@math.au.dk}.
\end{tabular}}
\begin{spacing}{1.075}

\begin{abstract}
In the dynamic Boolean model, random
convex grains arrive at the points of a homogeneous Poisson process and remain
active for random lifetimes. We use zigzag persistence to track topological
features using the nerve of the family of active grains.

Under a subcritical connectivity condition ensuring exponential decay of long space-time
connections, we prove a functional central limit theorem (CLT) for the two-parameter
field of zigzag persistent Betti numbers. As the spatial window
grows, the centered counts, divided by the square root of the window volume,
converge in the Skorokhod topology to a mean-zero Gaussian field. The proof
combines spatial stabilization with a two-parameter tightness criterion of
Davydov and Zitikis. As special cases, we also obtain a functional CLT in the
monotone model, where all lifetimes are infinite, and a functional CLT for ordinary Betti numbers.

In simulations, we assess the Normal approximation in finite windows,
investigate its behavior beyond the monotone percolation threshold, and study
the power of tests based on persistent Betti numbers to detect clustering and
repulsion. We then apply the same tests to real microscopy images of black silicon
etched for different durations. Among the spatial models considered, we obtain the closest agreement with the observed Betti numbers for a perturbed square lattice.


\end{abstract}

%\frenchspacing
\pagebreak
\tableofcontents
\pagebreak
\section{Introduction}
\label{sec:intro}

\subsection{Motivation}
\label{sec:etch-motivation}

In materials science, understanding the microscopic structure of synthesized materials is crucial for predicting their macroscopic properties, 
such as their optical, mechanical, or electronic behavior \cite{Torquato2002,LiuEtAl2014}. Consider a silicon surface which is etched by ions over time, e.g., reactive ion etching, which is a widely used microfabrication technique in the fields of, e.g., semiconductors and photovoltaics.
Much of the experimental work concerns the final surface and its optical properties, for instance in solar cells, where a nanostructured surface on the light-receiving side can minimize optical reflectance and thereby potentially improve the power conversion efficiency.
What if we instead asked how the microscopic features evolve over time? In particular, when and where do protrusions in, e.g., black silicon form, and how do neighboring features merge as etching proceeds?

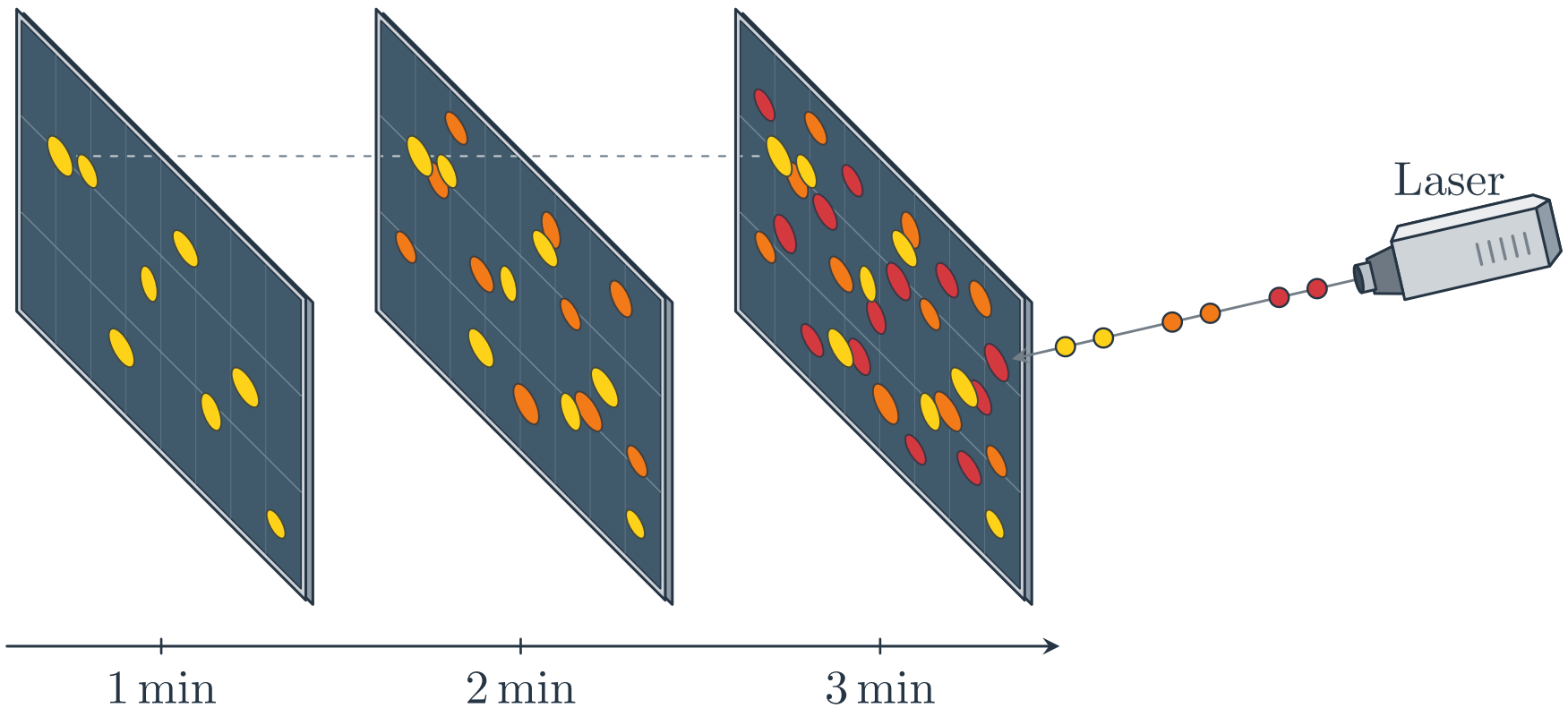
\begin{figure}[h!]
\centering
\begingroup%
\definecolor{etchInk}{HTML}{263544}%
\definecolor{etchRim}{HTML}{909CA7}%
\definecolor{etchGuide}{HTML}{74808A}%
\definecolor{etchYellow}{HTML}{FFD21A}%
\definecolor{etchOrange}{HTML}{F27A18}%
\definecolor{etchRed}{HTML}{D53940}%
\definecolor{etchFace}{HTML}{40596B}%
\definecolor{etchGrid}{HTML}{728796}%
\begin{tikzpicture}[ scale=0.9,
  x=1cm,y=1cm,line join=round,line cap=round,
  every node/.style={font=\small,text=etchInk,inner sep=1pt},
  % Horizontal edges fall to the right at exactly 45 degrees.
  surface view/.style={cm={.70,-.70,0,1,(0,0)}},
  track/.style={draw=etchGuide,dash pattern=on 1.35pt off 2.2pt,line width=.41pt},
  casing/.style={draw=etchInk,line width=.57pt}
]
  % Fixed positions and radii in surface coordinates (x/y/x radius/y radius).
  % Colors give the time of the first etch wherever grains overlap.
  \def\firstgrains{.51/1.63/.15/.13, .83/1.73/.12/.11,
    1.23/.56/.15/.12, 1.55/1.31/.10/.13, 1.98/1.90/.15/.11,
    2.28/.77/.12/.13, 2.68/1.25/.16/.12, 3.04/.38/.11/.09}
  \def\secondgrains{.35/.77/.12/.10, .72/1.58/.13/.12,
    .94/2.16/.13/.10, 1.24/1.17/.14/.11, 1.76/.47/.15/.13,
    2.05/2.10/.11/.13, 2.28/1.57/.12/.10, 2.49/.92/.16/.12,
    2.87/2.11/.13/.12, 3.06/.91/.12/.10}
  \def\thirdgrains{.34/1.93/.12/.10, .58/1.04/.13/.13,
    .90/.39/.13/.10, 1.05/1.55/.14/.11, 1.37/2.03/.12/.10,
    1.45/.64/.13/.12, 1.65/1.11/.11/.12, 1.91/1.58/.14/.12,
    2.11/.34/.12/.09, 2.48/1.99/.13/.11, 2.74/.63/.14/.10,
    2.87/1.30/.13/.11, 3.06/1.72/.14/.12}
  \def\drawgrains#1#2{%
    \foreach \gx/\gy/\rx/\ry in #1 {
      \path[fill=#2,draw=etchInk!86!#2,line width=.37pt]
        (\gx,\gy) ellipse[x radius=\rx cm,y radius=\ry cm];
    }%
  }
  \def\slicegap{2.95}
  \pgfmathsetmacro{\trackx}{.70*.51}
  \pgfmathsetmacro{\tracky}{1.63-.70*.51}
  \draw[track] (\trackx,\tracky) -- ({2*\slicegap+\trackx},\tracky);

  \foreach \minute in {1,2,3} {
    \begin{scope}[shift={({(\minute-1)*\slicegap},0)}]
      % A narrow metal edge gives each observation the same viewing angle.
      \begin{scope}[shift={(.058,-.035)},surface view]
        \path[casing,fill=etchRim] (0,0) rectangle (3.39,2.48);
      \end{scope}
      \begin{scope}[surface view]
        \path[casing,fill=etchRim!46!white] (0,0) rectangle (3.39,2.48);
        \path[draw=etchInk,line width=.30pt,fill=etchFace]
          (.055,.055) rectangle (3.335,2.425);
        \foreach \x in {.46,.87,1.28,1.69,2.10,2.51,2.92}
          \draw[etchGrid!51!etchFace,line width=.22pt] (\x,.055) -- (\x,2.425);
        \foreach \y in {.85,1.64}
          \draw[etchGrid,line width=.28pt] (.055,\y) -- (3.335,\y);
      \end{scope}
      % Draw the guide beneath the grains, from the first center to the last.
      \begin{scope}
        \clip[surface view] (.055,.055) rectangle (3.335,2.425);
        \def\guidestart{0}\def\guideend{2.39}
        \ifnum\minute=1 \def\guidestart{\trackx}\fi
        \ifnum\minute=3 \def\guideend{\trackx}\fi
        \draw[track,draw=etchGrid!45!white] (\guidestart,\tracky) -- (\guideend,\tracky);
      \end{scope}
      \begin{scope}[surface view]
        \ifnum\minute>2 \drawgrains\thirdgrains{etchRed}\fi
        \ifnum\minute>1 \drawgrains\secondgrains{etchOrange}\fi
        \drawgrains\firstgrains{etchYellow}
      \end{scope}
    \end{scope}
  }

  % The laser points left at a third-minute grain. From left to right, the beam
  % carries two yellow, two orange and two red particles.
  \begin{scope}[shift={({2*\slicegap+.70*3.06},{1.72-.70*3.06})},rotate=13]
    \draw[->,>=stealth,draw=etchInk!64,line width=.54pt] (3.03,0) -- (.13,0);
    \foreach \distance/\etchcolor in {.58/etchYellow,.90/etchYellow,
      1.48/etchOrange,1.80/etchOrange,2.38/etchRed,2.70/etchRed}
      \path[fill=\etchcolor,draw=etchInk,line width=.45pt]
        (\distance,0) circle[radius=.079cm];
    \begin{scope}[shift={(3.03,0)}]
      % Optical head, lens collar and housing. The lens is on the left.
      \path[casing,fill=etchRim!43!white] (.35,-.25) -- (1.57,-.25)
        -- (1.69,-.15) -- (1.69,.28) -- (1.57,.35) -- (.43,.35)
        -- (.35,.24) -- cycle;
      \path[casing,fill=etchRim!18!white] (.35,.24) -- (.43,.35)
        -- (1.57,.35) -- (1.69,.28) -- (1.57,.24) -- cycle;
      \path[casing,fill=etchRim] (1.57,-.25) -- (1.69,-.15)
        -- (1.69,.28) -- (1.57,.24) -- cycle;
      \path[casing,fill=etchInk!67!white] (.12,-.145) -- (.35,-.20)
        -- (.35,.20) -- (.12,.145) -- cycle;
      \path[casing,fill=etchRim!63!white] (.02,-.115) rectangle (.14,.115);
      \path[casing,fill=etchInk!90] (.02,0) ellipse[x radius=.028cm,y radius=.115cm];
      \foreach \x in {1.03,1.13,1.23,1.33,1.43}
        \draw[etchInk!62,line width=.65pt] (\x,-.11) -- (\x,.06);
      \node[anchor=south,rotate=0] at (.89,.46) {Laser};
    \end{scope}
  \end{scope}

  \draw[->,>=stealth,draw=etchInk,line width=.57pt] (-.08,-2.75) -- ({2*\slicegap+2.66},-2.75);
  \foreach \minute in {1,2,3} {
    \pgfmathsetmacro{\tickx}{(\minute-1)*\slicegap+.70*3.39/2}
    \draw[etchInk,line width=.50pt] (\tickx,-2.69) -- (\tickx,-2.81)
      node[below=2.5pt] {\minute\,min};
  }
\end{tikzpicture}%
\endgroup
\caption{Etching process on a silicon surface.
  Yellow, orange and red grains mark impacts at different times. The dashed line follows one
  yellow region as etching progresses.}
\label{fig:laser-etching}
\end{figure}

A simple theoretical framework for such a process is to model the silicon surface as a two-dimensional object and the areas etched by successive particles as disks that appear over time.
Mathematically, this can be formalized as a \emph{dynamic Boolean model}, where the locations, sizes, and arrival times of the disks are random.
We depict this process schematically in Figure~\ref{fig:laser-etching}. In recent years, \emph{topological data analysis (TDA)} has emerged as a useful tool to study the structure of complex data sets.
In particular, \emph{persistent homology} describes connected components, loops, and cavities together with the parameter ranges over which they persist.
Elsewhere in materials science, this has been used to reveal geometric structures in amorphous solids which are difficult to describe by conventional summaries \cite{NakamuraEtAl2015,HiraokaEtAl2016}.
One widely used summary in TDA is the collection of \emph{persistent Betti numbers} \cite{HiraokaShiraiTrinh2018,KrebsPolonik2025}, which count the number of 
topological features that persist over a given time interval $[s,t]$. Thus, if one knew the asymptotic distribution of these numbers under the dynamic Boolean model as the observed surface grows large, one could compare the observed counts with this distribution to assess the model's validity and perform statistical inference.

\subsection{Background}
\label{sec:background}

One of the central objects in topological data analysis is the \emph{persistence diagram}, which records the birth and death parameters of topological features across different scales \cite{Robins1999,EdelsbrunnerLetscherZomorodian2002,ZomorodianCarlsson2005}.
From the persistence diagram one may recover the persistent Betti numbers, which are the main objects of interest in the present work.
For point-cloud data, the persistence diagram can be used to infer the topology of an underlying space from a finite sample \cite{Carlsson2009}.

An early statistical question was how much of the topology of an underlying distribution one can recover from a random sample. 
For certain parametric families, the persistent homology of density level sets can be estimated from observations \cite{BubenikKim2007}, 
while confidence sets for persistence diagrams allow one to distinguish features from sampling noise \cite{FasyEtAl2014}. 
A different question arises when the point cloud itself is the random object of interest. How much does the number of holes fluctuate from one observation window to the next? 
Central limit theorems (CLTs) for ordinary Betti numbers answer this question at a fixed scale for random geometric complexes and Boolean models \cite{YogeshwaranSubagAdler2017,Pabst2026}. 
For Betti numbers indexed by the connectivity radius, finite-dimensional Gaussian limits have been established in the sparse and critical regimes, and Poisson limits in the sparse regime \cite{OwadaThomas2020}.
For persistent Betti numbers, CLTs are available at fixed pairs of scales, as well as a law of large numbers for persistence diagrams \cite{HiraokaShiraiTrinh2018}. 
Joint Gaussian limits have been established for finitely many pairs of scales, including scales at which percolation occurs \cite{KrebsPolonik2025}. 
An algebraic approach extends fixed-parameter CLTs to random chain complexes \cite{Tada2026}.

If the choice of scales is to be made after seeing the data, it is natural to ask for a limit theorem for the entire collection of counts.
A \emph{functional central limit theorem} gives convergence in distribution of the whole random function.
In the growing-window setting, functional CLTs have been used to construct goodness-of-fit tests from persistent features of bounded spatial extent \cite{BiscioEtAl2020}, 
and have been proved for persistent Betti numbers on cylindrical windows growing in one direction \cite{KrebsHirsch2022}.
Furthermore, a functional CLT for marked \v{C}ech and multicover bifiltrations was established in \cite{BotnanHirsch2024}.
Here, the filtration is monotone in the mark parameter, i.e., every disk that enters the filtration remains present.

Other results allow the underlying complex to change over time.
Functional CLTs have been proved for ordinary Betti numbers of dynamic simplicial complexes and for local statistics of spatial birth--death processes \cite{ThoppeEtAl2016,OwadaEtAl2021,OnaranEtAl2023}.
Here, the statistic at each time is computed from the configuration at that time.
From a topological perspective, spatiotemporal persistent homology has been developed for dynamic metric spaces \cite{KimMemoli2021}.
To follow individual features in a non-monotone setting, we use \emph{zigzag persistence} \cite{CarlssonDeSilva2010}, 
where the sequence of homology groups with maps in either direction admits an interval decomposition.
The resulting barcodes have, for instance, been used to study temporal networks \cite{MyersEtAl2023}.

In a different statistical setting, one can study averages of persistence landscapes or silhouettes obtained from independent observations \cite{Bubenik2015,ChazalEtAl2014}.
Recently, this approach was extended to spatiotemporal persistence landscapes associated with extended zigzag modules \cite{FlammerHueper2026}.
Their LLN and CLT concern averages of i.i.d.\ realizations of these landscapes and follow directly from the general Banach-space framework for multiparameter persistence landscapes in \cite{Vipond2020}.
This is very different from, e.g., spatially dependent zigzag persistent Betti numbers of a single evolving random geometry observed in a growing spatial window.
\subsection{Main contributions}
\label{sec:contributions}

In the present work, we consider the following setup: Take grain centers to form a homogeneous Poisson process in $\mathbb R^d$.
To each center, we independently assign an arrival time, a lifetime, and a compact and convex set as a grain, all subject to mild regularity conditions.
Using simplicial homology of the nerve complexes of the active grains, we obtain persistent Betti numbers of the evolving complex. Finite lifetimes lead us to zigzag persistence as the nerve complexes are non-monotone. Our main contributions are the following.
\begin{enumerate}
\item[(I)] \textbf{Functional CLTs for persistent Betti numbers:} Under a subcritical connectivity condition ensuring exponential decay of long space-time connections, we prove that the centered and volume-rescaled persistent Betti numbers converge in the Skorokhod topology on $[0,T]^2$ to a centered Gaussian field (Theorem~3.2). The functional CLT in the monotone model of infinite lifetimes (Theorem~3.1) follows as a special case, and we also obtain a functional CLT for the ordinary Betti numbers. To the best of our knowledge, this is the first functional CLT for zigzag persistent Betti numbers in a growing spatial window.

\item[(II)] \textbf{Statistical inference for dynamic Boolean models:} The limit theorems provide a Gaussian approximation for persistent counts under complete spatial randomness. We examine this approximation in finite observation windows in both the monotone and non-monotone regimes and compare Gaussian and Monte Carlo calibrations of a goodness-of-fit statistic. We also investigate the behavior of the approximation beyond the monotone percolation threshold and the power of the tests against spatial alternatives exhibiting clustering and repulsion.

\item[(III)] \textbf{Application to real black silicon data:}
We apply persistent Betti numbers to scanning electron microscopy images of black silicon etched for different durations \cite{Iandolo2019BlackSilicon}.
However, each image shows a different surface, so individual grain arrivals cannot be followed across images. We therefore construct two monotone filtrations within each image, one based on disks and one on pixels, using image intensity to assign arrival marks. We compare Gaussian and Monte Carlo calibrations of the same statistic. Both detect departures from the respective spatial reference models in all six images. 
\end{enumerate}

% A key observation in the proofs is that the zigzag persistence module decomposes over the space-time connected components of the particle process. Under the subcriticality condition, the sizes and spatial extents of these components can be controlled, which yields spatial stabilization. 

The rest of the manuscript is organized as follows. Section~\ref{sec:persistent_betti} introduces persistent Betti numbers in the monotone and non-monotone regimes. In Section~\ref{sec:main_results}, we define the dynamic Boolean model and state the main results. Section~\ref{sec:auxiliary_results} records auxiliary properties on persistent Betti numbers and the subcritical regime, and Section~\ref{sec:proofs} proves the functional central limit theorems. In Section~\ref{sec:auxiliary_proofs}, we prove the auxiliary results from Section~\ref{sec:auxiliary_results}, and in Section~\ref{sec:dat}, we present the simulations and the black silicon analysis. Finally, an appendix contains some extra details from the empirical analysis in Section~\ref{sec:dat}.
%
%SEC MOD
%
\pagebreak
\section{From convex bodies to persistent Betti numbers}
\label{sec:persistent_betti}

In this section, we give a swift yet rigorous introduction to the persistent Betti numbers, which are the main objects of
interest in this work. The constructions in this section are entirely deterministic. The random particle processes in the subsequent section should be viewed as random mechanisms for
generating the deterministic quantities considered here.

Let $I$ denote a finite index set and let
$
  \{A_i:i\in I\}
$
denote a finite family of compact convex subsets of $\R^d$, e.g., a family of balls of different centers and radii. For $T>0$ and each $t\in[0,T]$, let
$I_t\subseteq I$ denote the set of active indices at time $t$, to be specified later. By the compactness and convexity of the sets $A_i$, the Nerve Theorem \cite[Theorem 3.1]{BauerEtAl2023}
ensures
\begin{equation}
    \label{eq:union_homotopy}
    \mathcal C_t
    =
    \bigg\{
    \sigma\subseteq I_t:
    \bigcap_{i\in\sigma}A_i\neq\emptyset
    \bigg\}
\end{equation}
is a finite abstract simplicial complex which is homotopy equivalent to the union of the active sets $\{A_i:i\in I_t\}$ at time $t$.
Now, if the active sets are non-decreasing in time, i.e., $I_s\subseteq I_t$ for all $0\le s\le t\le T$, 
then the complexes $\mathcal C_s$ are subcomplexes of $\mathcal C_t$ and we obtain a filtration $(\mathcal C_t)_{t \in [0,T]}$ of simplicial complexes in \eqref{eq:union_homotopy}.
We call this the \emph{monotone regime} and the opposite case, where this property does not hold, the \emph{non-monotone regime}.

\subsection{The monotone regime}
\label{sec:monotone_regime}
In the monotone regime, the definition of the persistent Betti numbers is quite straightforward. We refer to \cite[Section 2]{CarlssonDeSilva2010}
for a more detailed introduction to persistent homology in this setting. Working over the field $\Z/2\Z$, 
we define the $p$-th homology group $H_p(\mathcal C_t)$ of $\mathcal C_t$ as the quotient space of the $p$-chains whose boundary is 0, where two $p$-chains are equivalent if their difference is a boundary of a $(p+1)$-chain.
From the monotonicity of the family of complexes, the inclusion $\mathcal C_s\subseteq \mathcal C_t$ induces linear maps 
$H_p(\mathcal C_s) \to H_p(\mathcal C_t)$. We make the assumption that there exist event times $0=\tau_0<\tau_1<\cdots<\tau_M =T$
 such that the complex $\mathcal C_t$ is constant on each interval $[\tau_i,\tau_{i+1})$. Then, by the Interval Decomposition Theorem \cite[Theorem 2.5]{CarlssonDeSilva2010},
the persistence module
$$
H_p(\mathcal C_0) \longrightarrow H_p(\mathcal C_{\tau_1}) \longrightarrow \cdots \longrightarrow H_p(\mathcal C_{\tau_{M}}),
$$
decomposes as a direct sum of interval modules. Each interval module corresponds to a $p$-dimensional feature which is born 
at some birth time $b$ and dies at some later death time $d$.  To be precise, an interval module supported at event indices $m_1,\ldots,m_r$ has endpoints
$$
b=\tau_{m_1},\qquad d=\begin{cases}\tau_{m_{r}+1},&m_r<M,\\ \infty,&m_r=M.\end{cases}
$$
Thus, a feature still alive at the terminal time $T$ has death time $\infty$.
We denote by $ \operatorname{PD}_p $
 the resulting $p$-th persistence diagram, i.e., the multiset of pairs $ (b,d) $ corresponding to the interval decomposition, 
 counted with multiplicity. 
We then define the \emph{persistent Betti number} $\beta_p(s,t)$ for
$(s,t)\in[0,T]^2$ by the barcode count
\begin{equation}
    \label{eq:pers_betti_def}
    \beta_p(s,t)
    =
    \#\{(b,d)\in\operatorname{PD}_p:
    b\le s,\ t<d\}.
\end{equation}
First, note that $\beta_p$ is non-decreasing in $s$ and non-increasing in $t$.
For $s\le t$, we count the $p$-dimensional features born at or before time $s$ and still alive at time $t$.
That is, we count the bars $[b,d)$ containing $[s,t]$. For $s>t$, we count the bars intersecting $[t,s]$.

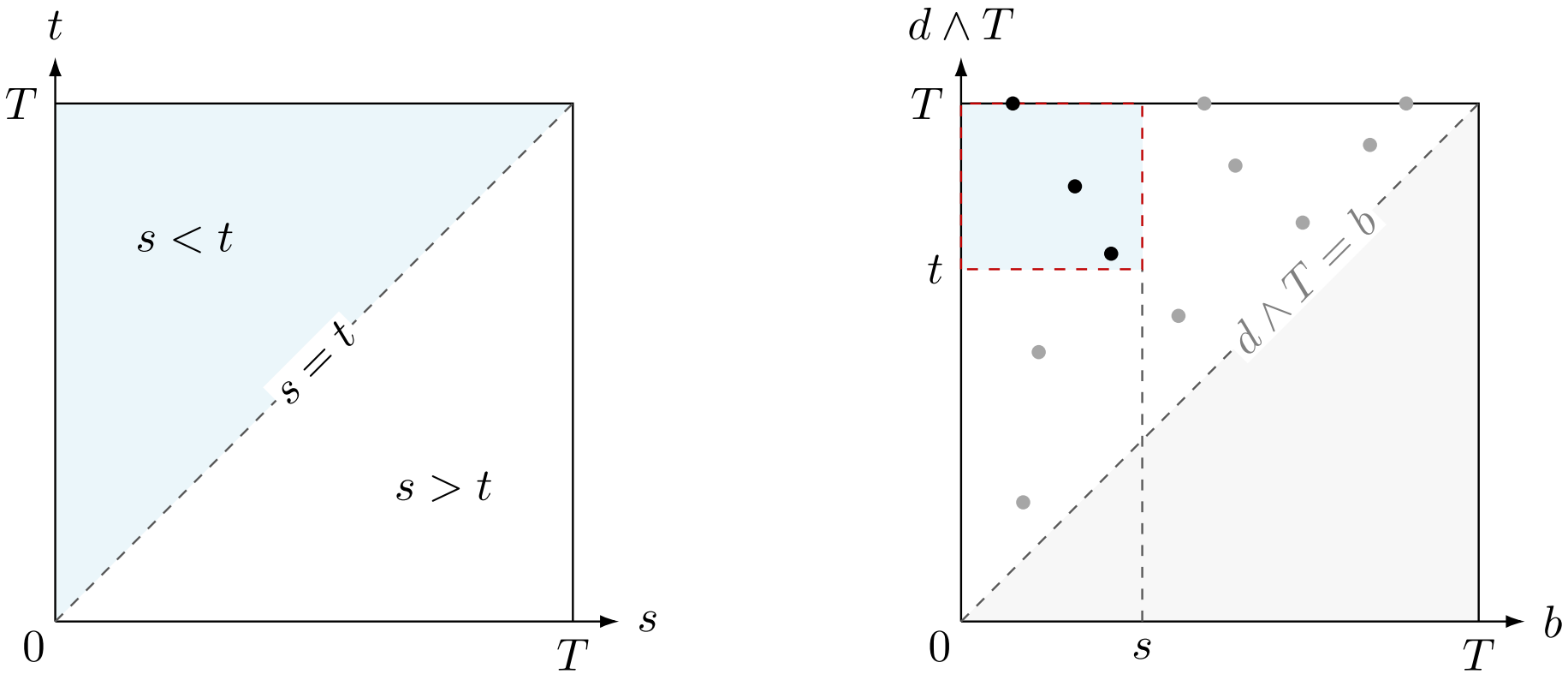
\begin{figure}[h!]
    \centering
    \begin{tikzpicture}[
  x=4cm,y=4cm,font=\small,
  line width=0.45pt,
  axis/.style={-{Latex[length=1.5mm,width=1mm]}},
  guide/.style={dash pattern=on 2.4pt off 2.4pt,black!65},
  selection/.style={red!75!black,dash pattern=on 2.4pt off 2.4pt},
  dot/.style={circle,fill=black,inner sep=1.1pt},
  faintdot/.style={circle,fill=black!35,inner sep=1.1pt}
]
\definecolor{bettiblue}{RGB}{235,246,250}

% (a) The parameter square with the diagonal s=t.
\begin{scope}
  %\node at (0.5,1.17) {(a) Parameter square};
  \fill[bettiblue] (0,0)--(1,1)--(0,1)--cycle;
  \draw (0,1)--(1,1)--(1,0);
  \draw[axis] (0,0)--(1.09,0) node[right] {$s$};
  \draw[axis] (0,0)--(0,1.09) node[above] {$t$};
  \draw[guide] (0,0)--(1,1);
  \node[rotate=45,fill=white,inner sep=1pt] at (0.50,0.50)
    {$s=t$};
  \node[below left,inner sep=2pt] at (0,0) {$0$};
  \node[below] at (1,0) {$T$};
  \node[left] at (0,1) {$T$};
  \node at (0.25,0.74) {$s<t$};
  \node at (0.75,0.26) {$s>t$};
\end{scope}

% (b) A parameter pair P inside the triangle.
\begin{scope}[shift={(1.75,0)}]
  \def\bs{0.35}
  \def\bd{0.68}
  %\node at (0.5,1.17) {(b) $P:\ s<t$};
  \fill[black!3] (0,0)--(1,0)--(1,1)--cycle;
  \fill[bettiblue] (0,\bd) rectangle (\bs,1);
  \draw (0,1)--(1,1)--(1,0);
  \draw[axis] (0,0)--(1.09,0) node[right] {$b$};
  \draw[axis] (0,0)--(0,1.09) node[above] {$d\wedge T$};
  \draw[guide] (0,0)--(1,1);
  \node[rotate=45,text=black!50,fill=white,inner sep=1pt]
    at (0.66,0.66) {$d\wedge T=b$};
  \draw[guide] (\bs,0)--(\bs,\bd);
  \draw[selection] (0,\bd) rectangle (\bs,1);
  \node[below left,inner sep=2pt] at (0,0) {$0$};
  \node[below] at (1,0) {$T$};
  \node[left] at (0,1) {$T$};
  \node[below] at (\bs,0) {$s$};
  \node[left] at (0,\bd) {$t$};
  \foreach \b/\d in {0.12/0.23,0.15/0.52,0.42/0.59,0.53/0.88,
    0.66/0.77,0.79/0.92,0.47/1,0.86/1} 
    \node[faintdot] at (\b,\d) {};
  \foreach \b/\d in {0.22/0.84,0.29/0.71,0.10/1}
    \node[dot] at (\b,\d) {};

\end{scope}
\end{tikzpicture}
\caption{The parameter square $(s,t)$ on the left and a capped persistence diagram $(b,d\wedge T)$ on the right. Each dot on the right represents a barcode interval. On the left,
the light-blue triangle represents the region where $s<t$. On the right, the light-blue rectangle contains the contributing birth--death pairs, shown in black. Gray points do not contribute.
In this particular illustration, $\beta_p(s,t) = 3$.}
\label{fig:pers_dgm}
\end{figure}

There is also a visual interpretation of \eqref{eq:pers_betti_def} in terms of the persistence diagram.
In Figure~\ref{fig:pers_dgm}, we replace each death coordinate $d$ by $d\wedge T$, so that bars surviving at $T$ are placed on the upper boundary.
For $t<T$, $\beta_p(s,t)$ is then the number of points in $[0,s]\times(t,T]$, counted with multiplicity.
For $t=T$, only bars with $b\le s$ and $d=\infty$ contribute.

Finally, we may recover the \emph{ordinary Betti numbers} from the persistent Betti numbers.
For every $u\in[0,T]$, we have
\[
\dim H_p(\mathcal C_u)=\beta_p(u,u).
\]
Indeed, a bar $[b,d)$ contributes to both sides precisely when $b\le u<d$.

\subsection{The non-monotone regime}
\label{sec:non_monotone_regime}
In the non-monotone regime, the family of complexes is no longer increasing, and hence the inclusion maps do not all point in the same direction. However,
we can utilize \emph{zigzag persistence} developed in \cite{CarlssonDeSilva2010}. The field, homology groups, and event times remain the same as in the monotone regime.
We assume that each event consists entirely of insertions or entirely of removals.
Now, for each $i\in\{1,\ldots,M\}$, either $\mathcal C_{\tau_{i-1}}\subseteq \mathcal C_{\tau_i}$ or $\mathcal C_{\tau_{i-1}}\supseteq \mathcal C_{\tau_i}$,
and hence the homology groups are connected by linear maps which can point in either direction. Thus, we obtain a zigzag persistence module 
$$
H_p(\mathcal C_0) \longleftrightarrow H_p(\mathcal C_{\tau_1}) \longleftrightarrow \cdots \longleftrightarrow H_p(\mathcal C_{\tau_M}).
$$
As before, this module decomposes as a direct sum of interval modules by the Interval Decomposition Theorem for zigzag persistence \cite[Theorem 2.5]{CarlssonDeSilva2010}. 
We denote by $\operatorname{PD}_p^{\operatorname{zz}}$ the resulting $p$-th zigzag persistence diagram,
i.e., the multiset of pairs $(b,d)$ corresponding to the interval decomposition, counted with multiplicity. As in the monotone case, an interval supported at event indices $m_1,\ldots,m_r$ has endpoints
\[
b=\tau_{m_1},\qquad d=\begin{cases}\tau_{m_r+1},&m_r<M,\\ \infty,&m_r=M.\end{cases}
\]
Then we define the \emph{zigzag persistent Betti number} $\beta^{\mathrm{zz}}_p(s,t)$ analogously as
\begin{equation}
    \label{eq:zz_pers_betti_def}
    \beta^{\mathrm{zz}}_p(s,t) = \#\bigg\{(b,d)\in \operatorname{PD}_p^{\operatorname{zz}}: b \le s, \, t<d \bigg\}.
\end{equation}
The same remarks from the monotone case on monotonicity, geometric interpretation, and ordinary Betti numbers also apply
in the non-monotone case.

Actually, at the level of persistence modules, the monotone regime is a
special case of zigzag persistence in which all arrows point forward.
However, the two probabilistic regimes considered in the next section have different
lifetime assumptions. We therefore state the main results
for the monotone and non-monotone regimes separately,
using ordinary persistence in the former case and
zigzag persistence in the latter.
At a fixed observation horizon $T>0$,
the monotone theorem will follow from the finite-lifetime 
theorem by choosing lifetimes beyond that horizon. 
The details are found in Section~\ref{sec:ordinary_betti}.

\section{Main results}
\label{sec:main_results}

This section is dedicated to stating the main theorems of the present work.
We distinguish between the monotone and non-monotone regimes,
although the overall proof structure remains the same.
We first introduce some preliminary concepts.

Let $(\Omega, \mathcal{F}, P)$ denote a probability space which is large enough to contain all random objects in the present work. 
For $R > 0$, let $\mc K_c^0(R)$ denote the set of all compact convex subsets of $\R^d$ which contain the origin and are contained in the closed ball of radius $R$ centered at the origin.
To be mathematically precise,
\begin{equation*}
\mc K_c^0(R) = \{K \subseteq \R^d: K \text{ is compact and convex}, \ 0 \in K, \ K \subseteq B(0,R)\}.
\end{equation*}
Let $\mathbb X = \R^d \times [0,\infty) \times [0,\infty] \times \mc K_c^0(R)$,
equipped with the product of the corresponding Borel $\sigma$-algebras,
where for $\mc K_c^0(R)$ we consider the Borel $\sigma$-algebra induced
by the Hausdorff metric. Let $\PP$ denote a Poisson particle process
on $\mathbb X$ with intensity measure
$$
\lambda = \vert \cdot \vert \otimes \mu_1 \otimes \mu_2 \otimes \nu. 
$$
Here, $\vert \cdot \vert$ is the Lebesgue measure on $\R^d$, 
$\mu_1$ is a probability measure on $[0,\infty)$ with bounded Lebesgue density,
 $\mu_2$ is either $\delta_\infty$ or a probability measure on $[0,\infty)$ with bounded Lebesgue density,
and $\nu$ is a probability measure on $\mc K_c^0(R)$.
We assume that $\nu(\{S \in \mc K_c^0(R):\operatorname{int}(S)\neq\emptyset\})=1$, or equivalently that $\Vol_d(S)>0$ almost surely.
In other words, we think of $X \in \PP$ as a quadruplet consisting of a \emph{spatial component} $Z_X \in \R^d$,
an \emph{arrival time} $A_X \in [0,\infty)$, a \emph{lifetime} $L_X \in [0,\infty]$, and a \emph{grain} $S_X \in \mc K_c^0(R)$, i.e.,
$$
X = (Z_X, A_X, L_X, S_X) \in \R^d \times [0,\infty) \times [0,\infty] \times \mc K_c^0(R).
$$
As an example, $\mu_1, \mu_2$ could be the uniform distribution on $[0,1]$, and $\nu$ the distribution 
concentrated on closed $d$-dimensional balls with radius uniformly distributed in $[0,R]$.

\begin{figure}[htbp]
    \centering
    \resizebox{\textwidth}{!}{
       \begin{tikzpicture}[x=0.87cm,y=0.87cm,font=\small,
  line width=0.45pt,
  grain/.style={draw=black!85,line width=0.45pt},
  connection/.style={draw=red!70!black,line width=0.65pt},
  graincenter/.style={circle,fill=black,inner sep=1.1pt}]
\definecolor{grainblue}{RGB}{235,246,250}
\definecolor{overlapblue}{RGB}{157,198,216}

% The fixed grain paths are reused in all four panels.
\def\grainOne{(1.00,1.20) ellipse[x radius=0.72,y radius=0.50]}
\def\grainTwo{(1.85,3.40) circle[radius=0.70]}
\def\grainThree{(3.2215,0.9271)--(4.3628,1.2979)--(4.0785,2.1729)--(2.9372,1.8021)--cycle}
\def\grainFour{(0.6400,1.5600)--(2.0200,1.6800)--(1.5800,3.1300)--cycle}
\def\grainFive{(3.7000,1.7200)--(3.9800,2.5700)--(3.5000,3.2000)--(2.7700,3.0000)--(2.5300,2.2200)--cycle}
\def\grainSix{(2.1000,3.0500)--(3.6700,2.9300)--(3.4900,3.9000)--(2.4500,3.9700)--cycle}
\def\grainSeven{(1.20,2.32) circle[radius=0.75]}
\def\grainEight{(3.00,3.60) circle[radius=0.64]}
\def\grainNine{(2.40,1.00) ellipse[x radius=1.00,y radius=0.43]}

% Panel (a): 3 active particles.
\begin{scope}[shift={(0.00,0)}]
  \coordinate (X1) at (1.00,1.20);
  \fill[grainblue] \grainOne;
  \coordinate (X2) at (1.85,3.40);
  \fill[grainblue] \grainTwo;
  \coordinate (X3) at (3.65,1.55);
  \fill[grainblue] \grainThree;
  % Shade actual intersections of the convex grain paths.
  \draw[grain] \grainOne;
  \draw[grain] \grainTwo;
  \draw[grain] \grainThree;
  \node[graincenter] at (X1) {};
  \node[anchor=south west,inner sep=2pt,font=\footnotesize] at (X1) {$X_1$};
  \node[graincenter] at (X2) {};
  \node[anchor=south west,inner sep=2pt,font=\footnotesize] at (X2) {$X_2$};
  \node[graincenter] at (X3) {};
  \node[anchor=north west,inner sep=2pt,font=\footnotesize] at (X3) {$X_3$};
  \draw (0,0) rectangle (4.8,4.8);
  \node[anchor=north east,inner sep=3pt] at (4.8,4.8) {$W_n$};
  \node at (2.4,-0.39) {$3$ particles $X_1,X_2,X_3$};
\end{scope}

% Panel (b): 6 active particles.
\begin{scope}[shift={(5.60,0)}]
  \coordinate (X1) at (1.00,1.20);
  \fill[grainblue] \grainOne;
  \coordinate (X2) at (1.85,3.40);
  \fill[grainblue] \grainTwo;
  \coordinate (X3) at (3.65,1.55);
  \fill[grainblue] \grainThree;
  \coordinate (X4) at (1.30,2.18);
  \fill[grainblue] \grainFour;
  \coordinate (X5) at (3.25,2.45);
  \fill[grainblue] \grainFive;
  \coordinate (X6) at (2.95,3.45);
  \fill[grainblue] \grainSix;
  % Shade actual intersections of the convex grain paths.
  \begin{scope}
    \clip \grainOne;
    \fill[overlapblue] \grainFour;
  \end{scope}
  \begin{scope}
    \clip \grainTwo;
    \fill[overlapblue] \grainFour;
  \end{scope}
  \begin{scope}
    \clip \grainTwo;
    \fill[overlapblue] \grainSix;
  \end{scope}
  \begin{scope}
    \clip \grainThree;
    \fill[overlapblue] \grainFive;
  \end{scope}
  \begin{scope}
    \clip \grainFive;
    \fill[overlapblue] \grainSix;
  \end{scope}
  \draw[grain] \grainOne;
  \draw[grain] \grainTwo;
  \draw[grain] \grainThree;
  \draw[grain] \grainFour;
  \draw[grain] \grainFive;
  \draw[grain] \grainSix;
  \draw[connection] (X1)--(X4);
  \draw[connection] (X2)--(X4);
  \draw[connection] (X2)--(X6);
  \draw[connection] (X3)--(X5);
  \draw[connection] (X5)--(X6);
  \node[graincenter] at (X1) {};
  \node[anchor=south west,inner sep=2pt,font=\footnotesize] at (X1) {$X_1$};
  \node[graincenter] at (X2) {};
  \node[anchor=south west,inner sep=2pt,font=\footnotesize] at (X2) {$X_2$};
  \node[graincenter] at (X3) {};
  \node[anchor=north west,inner sep=2pt,font=\footnotesize] at (X3) {$X_3$};
  \node[graincenter] at (X4) {};
  \node[anchor=north west,inner sep=2pt,font=\footnotesize] at (X4) {$X_4$};
  \node[graincenter] at (X5) {};
  \node[anchor=north east,inner sep=2pt,font=\footnotesize] at (X5) {$X_5$};
  \node[graincenter] at (X6) {};
  \node[anchor=south west,inner sep=2pt,font=\footnotesize] at (X6) {$X_6$};
  \draw (0,0) rectangle (4.8,4.8);
  \node[anchor=north east,inner sep=3pt] at (4.8,4.8) {$W_n$};
  \node at (2.4,-0.39) {$X_4,X_5,X_6$ arrived};
\end{scope}

% Panel (c): 4 active particles.
\begin{scope}[shift={(11.20,0)}]
  \coordinate (X1) at (1.00,1.20);
  \fill[grainblue] \grainOne;
  \coordinate (X2) at (1.85,3.40);
  \fill[grainblue] \grainTwo;
  \coordinate (X3) at (3.65,1.55);
  \fill[grainblue] \grainThree;
  \coordinate (X5) at (3.25,2.45);
  \fill[grainblue] \grainFive;
  % Shade actual intersections of the convex grain paths.
  \begin{scope}
    \clip \grainThree;
    \fill[overlapblue] \grainFive;
  \end{scope}
  \draw[grain] \grainOne;
  \draw[grain] \grainTwo;
  \draw[grain] \grainThree;
  \draw[grain] \grainFive;
  \draw[connection] (X3)--(X5);
  \node[graincenter] at (X1) {};
  \node[anchor=south west,inner sep=2pt,font=\footnotesize] at (X1) {$X_1$};
  \node[graincenter] at (X2) {};
  \node[anchor=south west,inner sep=2pt,font=\footnotesize] at (X2) {$X_2$};
  \node[graincenter] at (X3) {};
  \node[anchor=north west,inner sep=2pt,font=\footnotesize] at (X3) {$X_3$};
  \node[graincenter] at (X5) {};
  \node[anchor=north east,inner sep=2pt,font=\footnotesize] at (X5) {$X_5$};
  \draw (0,0) rectangle (4.8,4.8);
  \node[anchor=north east,inner sep=3pt] at (4.8,4.8) {$W_n$};
  \node at (2.4,-0.39) {$X_4,X_6$ disappeared};
\end{scope}

% Panel (d): 7 active particles.
\begin{scope}[shift={(16.80,0)}]
  \coordinate (X1) at (1.00,1.20);
  \fill[grainblue] \grainOne;
  \coordinate (X2) at (1.85,3.40);
  \fill[grainblue] \grainTwo;
  \coordinate (X3) at (3.65,1.55);
  \fill[grainblue] \grainThree;
  \coordinate (X5) at (3.25,2.45);
  \fill[grainblue] \grainFive;
  \coordinate (X7) at (1.20,2.32);
  \fill[grainblue] \grainSeven;
  \coordinate (X8) at (3.00,3.60);
  \fill[grainblue] \grainEight;
  \coordinate (X9) at (2.40,1.00);
  \fill[grainblue] \grainNine;
  % Shade actual intersections of the convex grain paths.
  \begin{scope}
    \clip \grainOne;
    \fill[overlapblue] \grainSeven;
  \end{scope}
  \begin{scope}
    \clip \grainOne;
    \fill[overlapblue] \grainNine;
  \end{scope}
  \begin{scope}
    \clip \grainTwo;
    \fill[overlapblue] \grainSeven;
  \end{scope}
  \begin{scope}
    \clip \grainTwo;
    \fill[overlapblue] \grainEight;
  \end{scope}
  \begin{scope}
    \clip \grainThree;
    \fill[overlapblue] \grainFive;
  \end{scope}
  \begin{scope}
    \clip \grainThree;
    \fill[overlapblue] \grainNine;
  \end{scope}
  \begin{scope}
    \clip \grainFive;
    \fill[overlapblue] \grainEight;
  \end{scope}
  \draw[grain] \grainOne;
  \draw[grain] \grainTwo;
  \draw[grain] \grainThree;
  \draw[grain] \grainFive;
  \draw[grain] \grainSeven;
  \draw[grain] \grainEight;
  \draw[grain] \grainNine;
  \draw[connection] (X1)--(X7);
  \draw[connection] (X1)--(X9);
  \draw[connection] (X2)--(X7);
  \draw[connection] (X2)--(X8);
  \draw[connection] (X3)--(X5);
  \draw[connection] (X3)--(X9);
  \draw[connection] (X5)--(X8);
  \node[graincenter] at (X1) {};
  \node[anchor=south west,inner sep=2pt,font=\footnotesize] at (X1) {$X_1$};
  \node[graincenter] at (X2) {};
  \node[anchor=south west,inner sep=2pt,font=\footnotesize] at (X2) {$X_2$};
  \node[graincenter] at (X3) {};
  \node[anchor=north west,inner sep=2pt,font=\footnotesize] at (X3) {$X_3$};
  \node[graincenter] at (X5) {};
  \node[anchor=north east,inner sep=2pt,font=\footnotesize] at (X5) {$X_5$};
  \node[graincenter] at (X7) {};
  \node[anchor=north west,inner sep=2pt,font=\footnotesize] at (X7) {$X_7$};
  \node[graincenter] at (X8) {};
  \node[anchor=south west,inner sep=2pt,font=\footnotesize] at (X8) {$X_8$};
  \node[graincenter] at (X9) {};
  \node[anchor=north,inner sep=2pt,font=\footnotesize] at (X9) {$X_9$};
  \draw (0,0) rectangle (4.8,4.8);
  \node[anchor=north east,inner sep=3pt] at (4.8,4.8) {$W_n$};
  \node at (2.4,-0.39) {$X_7,X_8,X_9$ arrived};
\end{scope}
\end{tikzpicture}
    }
    \caption{Evolution of a dynamic Boolean model at four times
with, respectively, $3$, $6$, $4$, and $7$ active particles.
The pale-blue regions are translated convex grains $Z_X\oplus S_X$,
and black dots mark their centers. Each particle is present exactly when
$A_X\le t<A_X+L_X$. Darker blue marks overlaps, and red edges join
the centers of simultaneously active particles whose grains intersect.
Each particle retains the same position and shape throughout its lifetime.}
    \label{fig:boolean_model_evolution}
\end{figure}
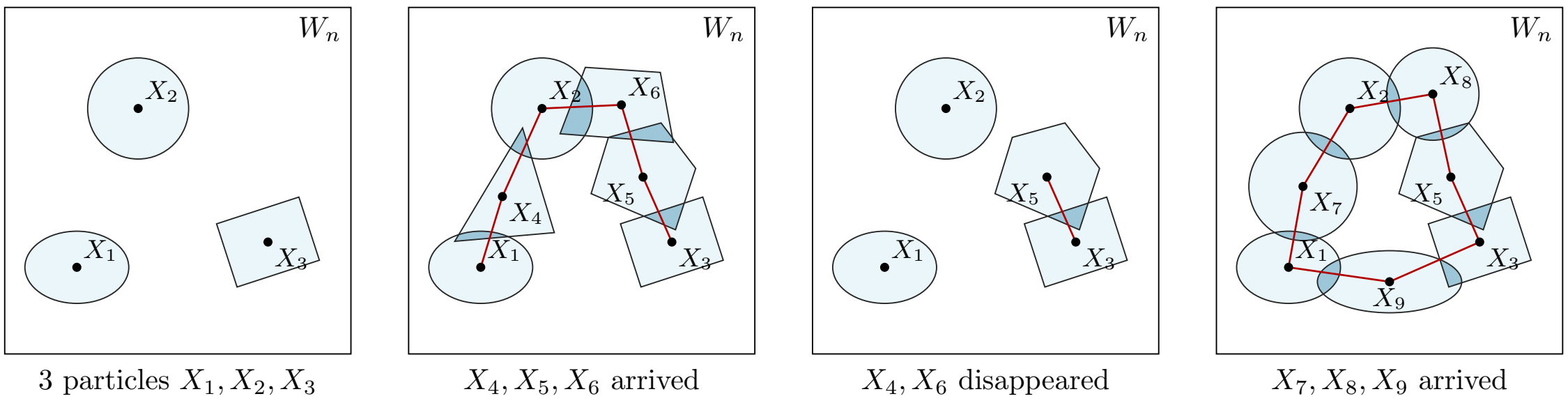

Next, for every $n \ge 1$, let $W_n \subseteq \R^d$ denote a $d$-dimensional rectangle of the form
\begin{equation*}
 W_n = [-n,n]^d.
\end{equation*}
In particular, as $n$ increases, the volume of $W_n$
grows at most polynomially with $n$. Furthermore, let $\W_n = W_n \times [0,\infty) \times [0,\infty] \times \mc K_c^0(R)$ and let
$
\PP_n = \PP \cap \W_n
$
denote the spatial restriction of $\PP$ to the rectangle $W_n$, which
leads to a sequence of Poisson particle processes on increasing windows. For $t > 0$, let
$$
\PP_{n,t} = \{X \in \PP_n: A_X \le t < A_X + L_X\}
$$
denote the subset of particles in $\PP_n$ which have arrived by time $t$ and have not yet expired. This will be used to give the set $I_t$ of active indices in \eqref{eq:union_homotopy} as all the particles in $\PP_{n,t}$. Letting $\oplus$ denote the Minkowski sum, we then consider the \emph{dynamic Boolean model} $(\mc U_n(t))_{t \ge 0}$ defined as
\begin{equation}
    \label{eq:dyn_bool_model}
    \mc U_n(t) = \bigcup_{X \in \PP_{n,t}} (Z_X \oplus S_X).
\end{equation}
We illustrate the evolution of the dynamic Boolean model over time in Figure~\ref{fig:boolean_model_evolution}.
We now distinguish between when the dynamic Boolean model is monotone or not.
\subsection{The CLT in the monotone Boolean model}
\label{sec:monotone_clt}
First, we consider the case where $\mu_2 = \delta_\infty$, i.e., all lifetimes are infinite,
so that the dynamic Boolean model in \eqref{eq:dyn_bool_model} is monotone in the sense that $\mc U_n(s) \subseteq \mc U_n(t)$ for all $0 \le s \le t \le T$.
Thus, with the notation from the previous section, we have $\mc A_t(\PP) = \{X \in \PP: A_X \le t\}$ and $\mathcal C_t = \mathcal C_t(\PP_n)$ as in \eqref{eq:union_homotopy}.
Following the construction outlined in the previous section, we then define the $p$-th persistent Betti number $\beta_{p}[\PP_n](s,t)$ as in \eqref{eq:pers_betti_def} for $(s,t) \in [0,T]^2$ and $0 \le p \le d-1$,
with notational emphasis on the point cloud $\PP_n$. 
% We also defined the centered and rescaled persistent Betti number as
% \begin{equation}
%     \label{eq:rescaled_pers_betti}
%     \widetilde \beta_{p}[\PP_n](s,t) = \frac{\beta_{p}[\PP_n](s,t) - \E[\beta_{p}[\PP_n](s,t)]}{\sqrt{\vert W_n \vert}}.
% \end{equation}

In order to control the spatial dependence of the persistent Betti numbers,
we will assume that the dynamic Boolean model is in a subcritical percolation regime.
To be precise, put $\widetilde S_X = Z_X \oplus S_X$, and let
$\mc G_t(\PP)$ denote the intersection graph with vertex set
$\mc A_t(\PP) $, in which two distinct vertices $X,Y$ are
joined by an edge if and only if $
\widetilde S_X \cap \widetilde S_Y \neq \emptyset.
$
Let $\mc K(\mc G_t(\PP))$ denote the connected components $K \subseteq \mc A_t(\PP)$ of $\mc G_t(\PP)$.
We write
$$
0 \overset{\mc G_t(\PP)}{\longleftrightarrow} \partial B(0,r)
\quad\Longleftrightarrow\quad
\exists K \in \mc K(\mc G_t(\PP)) :
0 \in \bigcup_{X \in K}\widetilde S_X
\not\subseteq B(0,r).
$$
Thus, the event occurs when a component contains a grain covering the
origin and extends outside $B(0,r)$. We then say that $t > 0$ is a \emph{subcritical filtration value with
respect to $\PP$} if there exist constants $C > 0$ and $\gamma > 0$ such that
\begin{equation}
    \label{eq:subcrit_def}
    P\big(
    0 \overset{\mc G_t(\PP)}{\longleftrightarrow} \partial B(0,r)
    \big)
    \le C \e^{-\gamma r}
    \qquad \text{for all } r > 0.
\end{equation}
We then define the \emph{critical filtration value} $T_* = T_*(\PP)$ as
\begin{equation}
    \label{eq:crit_val_def}
T_* = \sup \{ t > 0 : t \text{ is a subcritical filtration value with respect to } \PP \text{, cf. \eqref{eq:subcrit_def}}\}.
\end{equation}
We now briefly recall the definition of convergence in the Skorokhod topology: For any $T > 0$, let $D([0,T]^2)$ denote the space of real-valued functions
$f:[0,T]^2\to\R$ having finite quadrant limits at every point and which are continuous from above, i.e., $f(t,s)=\lim_{u\downarrow t,\ v\downarrow s}f(u,v)$.
For
$$
\Lambda =\{\lambda:[0,T]\to[0,T]\ \text{strictly increasing homeomorphism}\},
$$
define the Skorokhod $J_1$-type metric
$$
d_S(f,g) = \inf_{\lambda_1,\lambda_2\in\Lambda}\Big(\|\lambda_1-\mathrm{id}\|_\infty\vee \|\lambda_2-\mathrm{id}\|_\infty\vee \|f-g\circ(\lambda_1,\lambda_2)\|_\infty\Big),
$$
where $g\circ(\lambda_1,\lambda_2)(t,s)=g(\lambda_1(t),\lambda_2(s))$ and $\|\cdot\|_\infty$ is the sup-norm on $[0,T]^2$.
A sequence of two-parameter processes $(Y_n(\cdot,\cdot))_{n \ge 1}$ with sample paths in $D([0,T]^2)$ \emph{converges to a limit field $G$ in the Skorokhod topology}, written $Y_n \overset{d}{\rightarrow} G$ in $D([0,T]^2)$, 
if, for every bounded and $d_S$-continuous functional $F:D([0,T]^2)\to\R$,
$
\lim_{n \to \infty} \mathbb{E}\big[F(Y_n)\big] = \mathbb{E}\big[F(G)\big].
$

Our main result states that the recentered and rescaled persistent Betti numbers
converge to a Gaussian field in the Skorokhod topology as the window size tends to infinity. 
Recall that a Gaussian field $G$ is a collection of random variables $(G(t,s))_{t,s \in [0,T]}$ such that for any
 $(t_1,s_1),\ldots,(t_m,s_m) \in [0,T]^2$, the vector $(G(t_1,s_1),\ldots,G(t_m,s_m))$ is multivariate Gaussian.
\begin{theorem}[Functional CLT in the monotone model]
    \label{thm:clt_pers_betti}
Let $0 \le p \le d-1$ and $T < T_*$, where $T_*$ is the critical filtration value in \eqref{eq:crit_val_def}. Then, as $n \to \infty$,
\begin{equation*}
    \left\{ \frac{
    \beta_{p}[\PP_n](\mathbf{t})
    -
    \mathbb E[\beta_{p}[\PP_n](\mathbf{t})]
    }{\sqrt{|W_n|}} \right\}_{\mathbf{t}\in[0,T]^2}
    \overset{\ d\ }{\longrightarrow}
    \big\{G(\mathbf{t})\big\}_{\mathbf{t}\in[0,T]^2}
    \quad \text{in } D([0,T]^2),
\end{equation*}
where $G$ is a mean-zero Gaussian field with continuous sample paths almost surely.
\end{theorem}
The proof of Theorem~\ref{thm:clt_pers_betti} is given in Section~\ref{sec:ordinary_betti}, where we verify that the argument for finite lifetimes also applies when $\mu_2=\delta_\infty$. We now introduce the non-monotone model.

\subsection{The CLT in the non-monotone Boolean model}
\label{sec:non_monotone_clt}
We now consider the genuinely non-monotone case where particles may disappear again according to the lifetime distribution $\mu_2$.
Thus, it may happen that $\mc U_n(s) \not\subseteq \mc U_n(t)$ for some $0 \le s \le t$,
so it becomes natural to use zigzag persistence as described in Section~\ref{sec:non_monotone_regime}. Therefore, let again
$\mc A_t(\PP) = \{X \in \PP: A_X \le t\}$, $\mathcal C_t = \mathcal C_t(\PP_n)$ as in \eqref{eq:union_homotopy} using $\PP_{n,t}$ as the active set,
and the $p$-th persistent Betti number $\beta^{\mathrm{zz}}_{p}[\PP_n](s,t)$ 
as in \eqref{eq:zz_pers_betti_def} for $(s,t) \in [0,T]^2$ and $0 \le p \le d-1$. 

The main difference from the monotone case is the notion of spatial dependence. 
In the monotone model, a particle can only affect particles that are connected to it at time $T$. 
In the non-monotone model, this is no longer sufficient, 
since a feature may be transported through a chain of particles which intersect at different times. We therefore introduce a \emph{space-time intersection graph}. For $t>0$, let
$\mc G_t^{\mathrm{zz}}(\PP)$ denote the graph with vertex set $ \mc A_t(\PP)$ and an edge between $X,Y\in \mc A_t(\PP)$ if and only if
$$
\widetilde S_X \cap \widetilde S_Y \neq \emptyset \quad \text{ and } \quad [A_X, A_X + L_X) \cap [A_Y, A_Y + L_Y) \cap [0,t] \neq \emptyset.
$$
% For $X \in \PP$, let $\mathfrak C_T^{\mathrm{zz}}(X)$ be the connected component of $X$ in this graph.
% The important point is that the whole zigzag module on $[0,T]$ decomposes as a direct sum over the components of $\mathfrak G_\infty^{\mathrm{zz}}(T)$.
% Indeed, particles belonging to different space-time components never appear together in a simplex at any time, and no sequence of zigzag arrows can transfer homology classes between them.
% Consequently,
% \begin{equation}
%     \label{eq:zz_cluster_additivity}
%     \beta^{\mathrm{zz}}_p[\PP_n](s,t)
%     =
%     \sum_{\mathfrak C \in \mathrm{Comp}(\mathfrak G_n^{\mathrm{zz}}(T))}
%     \beta^{\mathrm{zz}}_{p,\mathfrak C}[\PP_n](s,t),
% \end{equation}
% where $\mathfrak G_n^{\mathrm{zz}}(T)$ denotes the restriction of $\mathfrak G_\infty^{\mathrm{zz}}(T)$ to $\PP_n$, and
% $\beta^{\mathrm{zz}}_{p,\mathfrak C}[\PP_n](s,t)$ is computed from the zigzag module restricted to particles in $\mathfrak C$.
Let $\mc K(\mc G_t^{\mathrm{zz}}(\PP))$ denote the connected components of $\mc G_t^{\mathrm{zz}}(\PP)$. We write
$$
0\overset{\mc G_t^{\mathrm{zz}}(\PP)}{\longleftrightarrow}\partial B(0,r)
\quad\Longleftrightarrow\quad
\exists K\in\mc K(\mc G_t^{\mathrm{zz}}(\PP)):
\quad 0\in\bigcup_{X\in K}\widetilde S_X
\not\subseteq B(0,r).
$$
Again, the important difference from the monotone setting is that the event occurs
even if there is a path of grains which are not necessarily connected at the same time.
We say that $t>0$ is a \emph{subcritical space-time value} if there exist constants
$C^\mathrm{zz}>0$ and $\gamma^{\mathrm{zz}}>0$ such that
\begin{equation}
    \label{eq:zz_subcrit_def}
    P\big(0 \overset{\mc G_t^{\mathrm{zz}}(\PP)}{\longleftrightarrow} \partial B(0,r)\big)
    \le C^\mathrm{zz} \e^{-\gamma^{\mathrm{zz}} r}
    \qquad \text{for all } r>0.
\end{equation}
Analogously as before, define the \emph{critical space-time value} $T_*^{\mathrm{zz}} = T_*^{\mathrm{zz}}(\PP)$ as
\begin{equation}
    \label{eq:zz_crit_val_def}
    T_*^{\mathrm{zz}}
    =
    \sup \{t>0 : t \text{ is a subcritical space-time value, cf. \eqref{eq:zz_subcrit_def}}\}.
\end{equation}
In both regimes, the corresponding exponential bound holds at every positive horizon $T>0$ strictly below its critical value.
We then have an analogous functional central limit theorem for the zigzag persistent Betti numbers in the non-monotone regime.
\begin{theorem}[Functional CLT in the non-monotone model]
    \label{thm:clt_zz_pers_betti}
Let $0 \le p \le d-1$ and let $T<T_*^{\mathrm{zz}}$, where $T_*^{\mathrm{zz}}$ is defined in \eqref{eq:zz_crit_val_def}. Then, as $n \to \infty$,
\begin{equation}
    \label{eq:clt_zz_pers_betti}
    \left\{ \frac{
    \beta^{\mathrm{zz}}_{p}[\PP_n](\mathbf{t})
    -
    \mathbb E[\beta^{\mathrm{zz}}_{p}[\PP_n](\mathbf{t})]
    }{\sqrt{|W_n|}} \right\}_{\mathbf{t}\in[0,T]^2}
    \overset{\ d\ }{\longrightarrow}
    \big\{G(\mathbf{t})\big\}_{\mathbf{t}\in[0,T]^2}
    \quad \text{in } D([0,T]^2),
\end{equation}
where $G$ is a mean-zero Gaussian field with continuous sample paths almost surely.
\end{theorem}
The full proof of Theorem~\ref{thm:clt_zz_pers_betti} is given in Section~\ref{sec:proofs}, but in the next subsection we provide an overview of the main ideas,
where the most central ingredient is Davydov's tightness criterion for differences of non-decreasing two-parameter processes in $D([0,T]^2)$, see \cite[Corollary 1]{DavydovZitikis2008_WeakConvergenceRandomFields}.
The functional CLTs also give a limit theorem for the ordinary Betti numbers.
More precisely, for $t \ge 0$, let
$$
B_p[\PP_n](t)=\dim H_p(\mathcal C_t(\PP_n))
$$
denote the ordinary $p$-th Betti number at scale $t\ge 0$.
\begin{corollary}[Functional CLT for ordinary Betti numbers]
\label{cor:clt_ordinary_betti}
Under the assumptions of Theorem~\ref{thm:clt_pers_betti} or Theorem~\ref{thm:clt_zz_pers_betti},
\[
\left\{ \frac{B_p[\PP_n](t)-\mathbb E[B_p[\PP_n](t)]}{\sqrt{|W_n|}}\right\}_{t\in[0,T]}
\xrightarrow{\ d\ }\big\{G(t,t)\big\}_{t\in[0,T]}
\quad\text{in }D([0,T]),
\]
where $G$ is the same mean-zero Gaussian field as in Theorem~\ref{thm:clt_pers_betti} or Theorem~\ref{thm:clt_zz_pers_betti}.
\end{corollary}
The proof of Corollary~\ref{cor:clt_ordinary_betti} is given in
Section~\ref{sec:ordinary_betti}.
We end this subsection with a concrete example showing that both
subcritical regimes are non-empty.

\begin{example}[Unit disks with uniform arrival times]
Let $d=2$, let the particle centers have intensity one, and take
$S_X=B(0,1)$ for every particle.
Thus, $R=1$ and $\nu=\delta_{B(0,1)}$.
Let the arrival times be uniformly distributed on $[0,1]$, i.e.,
$\mu_1=\operatorname{Uniform}([0,1])$.
For the lifetimes, take either $\mu_2=\delta_\infty$ in the monotone
model or the exponential distribution with mean one, i.e., $\mu_2=\operatorname{Exp}(1)$, in the
non-monotone model. We now claim that
\[
    T_0=\frac{1}{8\pi}
\]
is subcritical in both the monotone and non-monotone models.

Indeed, first note that the particles arriving by $T_0$ form a Poisson
process of spatial intensity $T_0$. Consider the graph $H$ on the centers, where
we place an edge between two centers if their distance is at most $2$.
Since intersecting unit disks have centers at distance at most $2$,
this graph contains every edge of both the monotone intersection
graph and the space-time intersection graph at horizon $T_0$.
For $m\ge1$, let $N_m$ denote the number of ordered paths with $m$ edges and distinct
vertices in $H$, starting at a center in $B(0,1)$.
By the multivariate Mecke formula,
\begin{equation}
\label{eq:expected_Nm}
   \E[N_m] = T_0\pi\,(4\pi T_0)^m
    = 2^{-(m+3)}.
\end{equation}
Here, $\pi$ is the area available for the first center, and $4\pi$
is the area available for each subsequent center relative to
the preceding one. Let $r>2$. If a component covers the origin and extends outside $B(0,r)$,
it contains a path from a center in $B(0,1)$ to a center
outside $B(0,r-1)$. As each edge has length at most $2$, this path has at least
$\lfloor r/2\rfloor$ edges. Thus, by Markov's inequality and \eqref{eq:expected_Nm},
\begin{equation}
  \label{eq:subcritical_bound}
    P\big(
        0\overset{\mc G_{T_0}(\PP)}{\longleftrightarrow}
        \partial B(0,r)
    \big) \vee
    P\big(
        0\overset{\mc G_{T_0}^{\mathrm{zz}}(\PP)}
        {\longleftrightarrow}\partial B(0,r)
    \big)
\le
2^{-(\lfloor r/2\rfloor + 3)}.
\end{equation}
The bound in \eqref{eq:subcritical_bound} decays exponentially in $r$.
Increasing the multiplicative constant covers $0<r\le2$, proving
\eqref{eq:subcrit_def} and \eqref{eq:zz_subcrit_def}. 
The same calculation gives exponential decay at every horizon $t<1/(4\pi)$, since $4\pi t<1$. Hence
$T_*\wedge T_*^{\mathrm{zz}}\ge 1/(4\pi)$.
This implies that
choosing any $T \in [0, 1/(8 \pi)]$ satisfies the assumptions of Theorems~\ref{thm:clt_pers_betti} and \ref{thm:clt_zz_pers_betti}.
\end{example}

\subsection{Overview of the proofs}
\label{sec:proof_overview}

This section is dedicated to providing an overview of the proof of Theorem~\ref{thm:clt_zz_pers_betti}.
To prove the functional CLT, we follow the standard two-step route: (1) prove convergence of finite-dimensional marginals and
(2) prove tightness in a suitable Skorokhod space. 
The main technical challenge lies in verifying tightness, for which we will use a two-parameter version of \emph{Davydov's criterion} from \cite{DavydovZitikis2008_WeakConvergenceRandomFields}.
For convenience, we state the specialized version for differences of non-decreasing processes we intend to use, which is obtained from \cite[Corollary 1]{DavydovZitikis2008_WeakConvergenceRandomFields}.
To that end, introduce, for a sequence of integers $(k_n)_{n \ge 1}$, the set $\mc J(k_n) $ as 
$$
\mc J(k_n) = \{ (j_1,j_2,j^{\pm}_1,j^{\pm}_2) \in J_n \colon (\vert j_1 - j^{\pm}_1 \vert) \wedge (\vert j_2 - j^{\pm}_2 \vert) = 0,
 \ (\vert j_1 - j^{\pm}_1 \vert) \vee (\vert j_2 - j^{\pm}_2 \vert) = 1  \},
$$
where $J_n = \{0,\ldots,k_n\}^4$. In other words, $\mc J(k_n)$ consists of all double pairs of natural numbers up to $k_n$, 
where exactly one pair is one number apart and the other pair is equal.
Let $\|\cdot\|$ denote the sup-norm on $\R^2$, i.e., $\|\mathbf t\| = \max\{|t_1|,|t_2|\}$ for $\mathbf t = (t_1,t_2) \in \R^2$.
% Theorem
\begin{theorem}[Davydov's tightness criterion]
    \label{thm:davydos}
Let $(F_n)_{n\ge 1}$ denote a sequence of random elements
in $D([0,T]^2)$, where $F_n=U_n-V_n$ for two
coordinate-wise non-decreasing processes $U_n$ and $V_n$.
Let $(a_n)_{n\ge 1}$ denote a decreasing sequence in
$(0,\infty)$ tending to 0.
Assume:
\begin{enumerate}[label=\normalfont{(\roman*)}]
\item There exists a stochastic process $F$ such that for any
$m\in\mathbb N$ and $\mathbf t_1,\ldots,\mathbf t_m\in[0,T]^2$,
the vector $(F_n(\mathbf t_1),\ldots,F_n(\mathbf t_m))$
converges in distribution to
$(F(\mathbf t_1),\ldots,F(\mathbf t_m))$ as $n\to\infty$.

\item There exist constants $\alpha\ge\beta>2$ and $C>0$
such that for all $n\ge 1$,
\begin{align*}
\E\big[\vert F_n(\mathbf 0)\vert^\alpha\big]
&\le C,\\
\E\big[\vert F_n(\mathbf t)-F_n(\mathbf s)\vert^\alpha\big]
&\le C\|\mathbf t-\mathbf s\|^\beta,
\qquad\text{whenever }\|\mathbf t-\mathbf s\|\ge a_n.
\end{align*}

\item With $k_n=\lceil T/a_n\rceil$ and
$s_{j,n}=t_{j,n}=\min\{ja_n,T\}$ for $0\le j\le k_n$,
we have
\begin{equation}
\label{eq:modulus-vanish}
\max_{(j_1,j_2,j_1^{\pm},j_2^{\pm})\in\mc J(k_n)}
\big\vert
V_n(s_{j_1^{\pm},n},t_{j_2^{\pm},n})
-V_n(s_{j_1,n},t_{j_2,n})
\big\vert
\xrightarrow{\ P\ }0.
\end{equation}
\end{enumerate}
Then the process $F$ admits a modification $\widetilde F$ with continuous
sample paths almost surely, and
$F_n\xrightarrow{\ d\ }\widetilde F$ in $D([0,T]^2)$
as $n\to\infty$.
\end{theorem}

It remains to verify the three conditions in Theorem~\ref{thm:davydos} for the recentered and rescaled persistent Betti numbers after reversing the second coordinate.
%and make a choice of the sequence $(a_n)_{n \ge 1}$ which is suitable for the present setting. 
We now outline the steps in Sections~\ref{sec:auxiliary_results} and~\ref{sec:proofs} for this purpose.

\noindent\emph{Step 1. Properties of the space-time components.}
First, we show that for $T<T_*^{\mathrm{zz}}$, the probability that a space-time component has a particle center in a given unit cube and another one at distance greater than $r$ from the center of the cube decays exponentially in $r$.
When resampling the particles with centers in the cube, we only need to consider the space-time components containing such a particle in either configuration, since the contributions from all other components cancel. We use this to establish stabilization and to bound the moments of the resampling cost in Lemma~\ref{lem:pi-perturb-moment}.

\noindent\emph{Step 2. Convergence of finite-dimensional marginals.}
We partition $W_n$ into lexicographically ordered unit cubes. Since the Poisson process is stationary and its restrictions to disjoint cubes are independent, the particle configurations in these cubes translated back to $[0,1)^d$ are independent and identically distributed.
Thus, by Step~1, we can apply the CLT for independent lattice inputs in \cite[Theorem~2.1]{Penrose2005} to linear combinations of the persistent Betti numbers. By the Cram\'er--Wold device, this verifies Theorem~\ref{thm:davydos}(i).

\noindent\emph{Step 3. Variance scaling for increments.}
For $\mathbf s,\mathbf t\in[0,T]^2$, put
$$
Y_n=\beta^{\mathrm{zz}}_p[\PP_n](\mathbf s)-\beta^{\mathrm{zz}}_p[\PP_n](\mathbf t).
$$
By the Poincaré inequality, it suffices to control the squared add-one cost of $Y_n$ in expectation. Using Mecke's formula, the bounded density of $\mu_1$ and the component size bounds from Step~1, we obtain
$$
\V[Y_n]\le C\vert W_n\vert\|\mathbf s-\mathbf t\|.
$$
\noindent\emph{Step 4. Cumulant scaling for increments.}
We now reveal the particles in the cubes from Step~2 one cube at a time and write $Y_n-\E[Y_n]$ as a sum of martingale differences.
On the diagonal, it suffices to bound the moments of the martingale differences. For the off-diagonal terms, we restrict the resampling costs to neighborhoods of the corresponding cubes. The idea is to choose these neighborhoods such that the resulting martingale differences can be split into two independent groups, so that their joint cumulant vanishes.
Using the exponential bound from Step~1 to control the error, we obtain
$$
\big\vert\mathbb{K}_r[Y_n]\big\vert\le C_r\vert W_n\vert,\qquad r\in\{3,\ldots,8\}.
$$
Here, it is worth noting that we only need the factor $\|\mathbf s-\mathbf t\|$ in the variance bound.

\noindent\emph{Step 5. Verification of the moment condition.}
Let $F_n$ denote the centered and rescaled process in \eqref{eq:clt_zz_pers_betti} and put $a_n=\vert W_n\vert^{-3/4}$. By combining the bounds from Steps~3 and~4 with the eighth moment--cumulant identity in Lemma~\ref{lem:eighth_moment_cumulants}, we obtain for $\|\mathbf s-\mathbf t\|\ge a_n$,
$$
\E\big[\vert F_n(\mathbf s)-F_n(\mathbf t)\vert^8\big]
\le C\|\mathbf s-\mathbf t\|^{7/3}.
$$
Thus, we verify Theorem~\ref{thm:davydos}(ii) with $\alpha=8$ and $\beta=7/3>2$.

\noindent\emph{Step 6. Increments between neighboring grid points.}
Finally, after reversing the second coordinate, the persistent Betti numbers are non-decreasing in both coordinates. Thus, it suffices to control their expected increments between neighboring grid points. Since the distance between two such grid points is at most $a_n$, then by Lemma~\ref{lem:uniform_mean_increment}, the rescaled expected increments are bounded by
$$
C\sqrt{\vert W_n\vert}\,a_n=C\vert W_n\vert^{-1/4}\longrightarrow 0,
$$
which verifies Theorem~\ref{thm:davydos}(iii).

\noindent\emph{Conclusion.}
Having verified all three conditions in Theorem~\ref{thm:davydos}, we reverse the second coordinate once more and obtain the convergence of $F_n$ in $D([0,T]^2)$ to a mean-zero Gaussian field with almost surely continuous sample paths, as claimed in Theorem~\ref{thm:clt_zz_pers_betti}.

In the following, whenever applying Theorem~\ref{thm:davydos},
we identify the limiting process with its continuous
modification and hence write $F$ instead of $\widetilde F$.

\section{Auxiliary results}
\label{sec:auxiliary_results}
Before continuing with the proof of Theorem~\ref{thm:clt_zz_pers_betti}, we collect a series of intermediate steps that will be useful in the proof.
In order to verify tightness, or, more specifically, the moment condition in item (ii) of Davydov's criterion,
we need to control powers of $\vert F_n(\mathbf s)-F_n(\mathbf t) \vert $. 
We choose to work with $\alpha = 8$, and for this purpose we will use the following identity between moments and cumulants,
 which follows by collecting the partitions in the moment--cumulant formula. For a derivation, see \cite{Speed1983}.
\begin{lemma}[Eighth moment--cumulant identity]\label{lem:eighth_moment_cumulants}
Let $Y$ be a centered real random variable with finite eighth moment and cumulants $(\mathbb{K}_r[Y])_{1\le r\le8}$. Then
\begin{align*}
\E\big[Y^{8}\big]
=105\mathbb{V}[Y]^{4} +210\mathbb{V}[Y]^{2}\mathbb{K}_4[Y]& +280\mathbb{V}[Y]\mathbb{K}_3[Y]^{2}+35\mathbb{K}_4[Y]^{2} \\
& + 56\mathbb{K}_3[Y]\mathbb{K}_5[Y]+28\mathbb{V}[Y]\mathbb{K}_6[Y]+\mathbb{K}_8[Y].
\end{align*}
\end{lemma}
Once we have invoked Lemma~\ref{lem:eighth_moment_cumulants}, we need to bound individual cumulants of the difference of persistent Betti numbers. To that end,
we will need to control the change in the persistent Betti numbers when adding a single particle to the configuration.
We first record a lemma which will help separate terms.
This is an immediate consequence of the definition of convexity.
\begin{lemma}[``Freshman's reality'']
    \label{lem:reality}
   For any natural $m,M \ge 1$ and $a_1, \ldots,a_M \ge 0$,
   $$
   \Big(\sum_{i=1}^M a_i \Big)^m \le M^{m-1} \sum_{i=1}^M a_i^m.
   $$
\end{lemma}

In two tempi, we proceed to record some fundamental properties of persistent Betti numbers
 and subsequently some results we can derive in the subcritical regime.
The proofs of Lemmas~\ref{lem:component_additivity}--\ref{lem:uniform_mean_increment} are postponed to Section~\ref{sec:auxiliary_proofs}.

\subsection{Properties of persistent Betti numbers}
\label{sec:pbn_properties}

To begin with, we record the additive decomposition of the persistent Betti numbers over space-time components. As before, we consider finite particle configurations for which each event consists entirely of insertions or entirely of removals.

\begin{lemma}[Additivity]
\label{lem:component_additivity}
Let $D\subseteq\mathbb X$ denote a finite set. For any $\mathbf t\in[0,T]^2$,
\begin{equation*}
\beta^{\mathrm{zz}}_p[D](\mathbf t)
=
\sum_{K\in\mc K(\mc G_T^{\mathrm{zz}}(D))}
\beta^{\mathrm{zz}}_p[K](\mathbf t).
\end{equation*}
\end{lemma}

We also need a bound on the total number of barcode intervals in terms of the number of particles. To be precise, let
\[
N(D)=\sum_{(b,d)\in\operatorname{PD}_p^{\mathrm{zz}}[D]} 1
\]
denote the number of $p$-dimensional barcode intervals, including terminal intervals and counting multiplicities.

\begin{lemma}[Total barcode bound]
\label{lem:total_bar_bound}
Let $D\subseteq\mathbb X$ denote a finite set. Then
\begin{equation*}
N(D)\le(2\vert D\vert+2)\binom{\vert D\vert}{p+1}\le C_p(1+\vert D\vert)^{p+2},
\end{equation*}
where $C_p>0$ depends only on $p$.
\end{lemma}

As the last step, we identify the particle events that can cause increments of the persistent Betti numbers. For $\mathbf s=(s_1,s_2),\mathbf t=(t_1,t_2)\in[0,T]^2$, put
\begin{equation}
\label{eq:interval_definition}
I_{\mathbf s,\mathbf t}
=
[s_1\wedge t_1,s_1\vee t_1]
\cup
[s_2\wedge t_2,s_2\vee t_2].
\end{equation}
That is, $I_{\mathbf s,\mathbf t}$ is the union of the time intervals between the two birth time thresholds and between the two death time thresholds. The following lemma says that if no particle arrives or departs in either of these intervals, then the persistent Betti numbers at $\mathbf s$ and $\mathbf t$ coincide.

\begin{lemma}[Relevant time intervals for PBN increments]
\label{lem:betti_event_grid}
Let $D\subseteq\mathbb X$ denote a finite set and let $\mathbf s,\mathbf t\in[0,T]^2$.
If $A_X,A_X+L_X\notin I_{\mathbf s,\mathbf t}$ for every $X\in D$, then $\beta^{\mathrm{zz}}_p[D](\mathbf s)=\beta^{\mathrm{zz}}_p[D](\mathbf t)$.
\end{lemma}

\begin{figure}[!ht]
\centering
\resizebox{.95\linewidth}{!}{%
\begin{tikzpicture}[font=\small,>=stealth,line width=.5pt]
  % Both coordinates are event times. Here s_1 < t_1 < s_2 < t_2.
  \foreach \panel in {0,1}{
    \begin{scope}[xshift={\panel*8.15cm}]
      % Only pairs with arrival before departure are possible.
      \begin{scope}
        \clip (0,0)--(0,6)--(6,6)--cycle;
        \foreach \lo/\hi in {1.15/2.10,3.55/4.95}{
          \fill[cyan!12] (\lo,0) rectangle (\hi,6);
          \fill[cyan!12] (0,\lo) rectangle (6,\hi);
        }
        \foreach \v in {1.15,2.10,3.55,4.95}{
          \draw[thin,dashed,black!65] (\v,6)--(\v,\v)--(0,\v);
        }
      \end{scope}
      \draw (0,0)--(6,6)--(0,6);
      \draw[->] (0,0)--(6.48,0) node[right] {$A_X$};
      \draw[->] (0,0)--(0,6.48) node[above] {$A_X+L_X$};
      \node[below left,inner sep=2pt] at (0,0) {$0$};
      \foreach \v/\lab in {1.15/s_1,2.10/t_1,3.55/s_2,4.95/t_2,6/T}{
        \draw (\v,0)--(\v,-.08) node[below,inner sep=2pt] {$\lab$};
        \draw (0,\v)--(-.08,\v) node[left,inner sep=2pt] {$\lab$};
      }
      % Each dot represents one particle with both event times outside I.
      \ifnum\panel=1
        \foreach \arrival/\departure in {
          .24/.67,.68/.98,.31/2.44,.85/2.88,.53/3.27,
          2.34/2.74,2.76/3.31,3.05/3.24,
          .38/5.38,.91/5.76,2.37/5.54,2.91/5.19,
          3.28/5.80,5.17/5.61,5.53/5.84}
          \fill (\arrival,\departure) circle[radius=1.75pt];
      \fi
    \end{scope}
  }
\end{tikzpicture}%
}
\caption{Illustration of Lemma~\ref{lem:betti_event_grid} for
$s_1<t_1<s_2<t_2$. We shade the region of pairs for which the arrival or departure time
belongs to $I_{\mathbf s,\mathbf t}$. On the right, each dot represents a particle
$X\in D$. All events are outside $I_{\mathbf s,\mathbf t}$ and hence the persistent Betti numbers remain unchanged, i.e., $\beta^{\mathrm{zz}}_p[D](\mathbf s)=\beta^{\mathrm{zz}}_p[D](\mathbf t)$.}
\label{fig:relevant-time-intervals}
\end{figure}
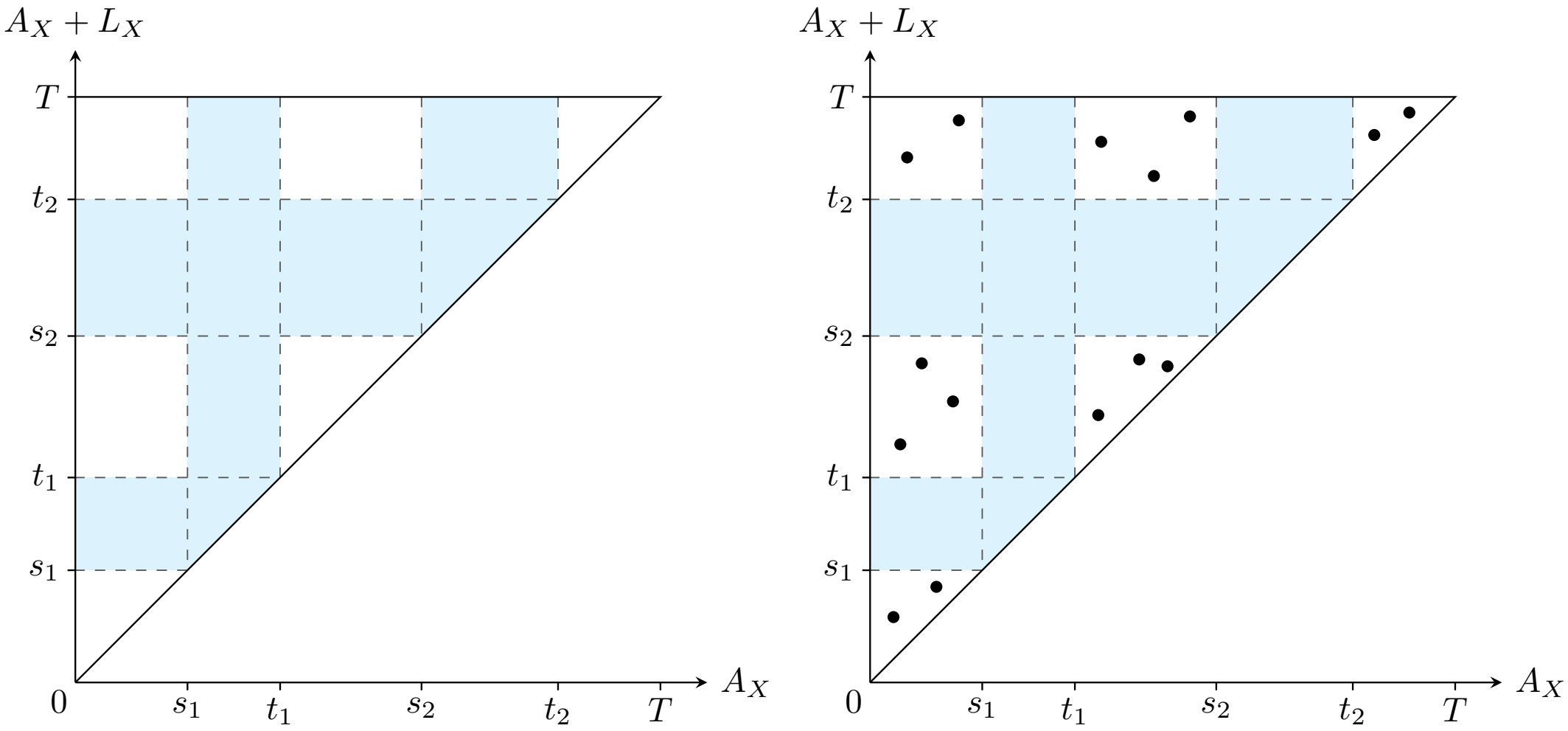

\subsection{Properties of the subcritical regime}
\label{sec:subcritical_properties}

Let $\PP^x=\PP\cup\{x\}$ denote the Poisson process $\PP$ with the particle $x$ added, and let $\PP_n^x=\PP^x\cap\mathbb W_n$. For a functional $H$, we write
\begin{equation*}
D_xH(\PP_n)=H(\PP_n^x)-H(\PP_n).
\end{equation*}
For a particle configuration $D$, $x\in D$ and $t\in[0,T]$, let $K_t^{\mathrm{zz}}(x,D)$ denote the connected component of $x$ in $\mc G_t^{\mathrm{zz}}(D)$ if $A_x\le t$, and put $K_t^{\mathrm{zz}}(x,D)=\emptyset$ otherwise.
At $t=0$ we use the same edge condition with $[0,t]=\{0\}$.

\begin{lemma}[Add-one-cost persistent Betti number bound]
\label{lem:betti_change_bound}
Let $T<T_*^{\mathrm{zz}}$. Then there exists a constant $C>0$ such that for every $n\ge 1$ and every fixed $x\in\mathbb W_n$, almost surely,
\begin{equation*}
\begin{aligned}
\sup_{\mathbf t\in[0,T]^2}
\big\vert D_x \beta^{\mathrm{zz}}_p[\PP_n](\mathbf t)\big\vert
&\le C\big(1+\vert K_T^{\mathrm{zz}}(x,\PP_n^x)\vert\big)^{p+2}.
\end{aligned}
\end{equation*}
\end{lemma}

Next, we define the radius of stabilization for the add-one cost of the persistent Betti numbers. For $x\in\mathbb X$ and $t\in[0,T]$, let
\begin{equation}
\label{eq:stab_rad_def}
R_t(x)=\min\bigg\{r\in\mathbb N\colon B(Z_x,r)\supseteq\bigcup_{X\in K_t^{\mathrm{zz}}(x,\PP^x)}\widetilde S_X\bigg\},
\end{equation}
where we use the convention that $R_t(x)=\infty$ if the set on the right-hand side is empty.
If $R_T(x)<\infty$ and $B(Z_x,R_T(x))\subseteq W_n$, then all particles in $K_T^{\mathrm{zz}}(x,\PP^x)$ have their centers in $W_n$. Hence, for this realization of $\PP$, the add-one cost remains unchanged when further increasing $n$.
Using the exponential tail of this radius, we can establish that the size of the connected component of $x$ has uniformly bounded moments of every fixed order in the subcritical regime.

\begin{lemma}[Moment bound on space-time component size]
\label{lem:comp_size_bound}
Let $T<T_*^{\mathrm{zz}}$. Then, for every fixed $q\ge 1$,
\begin{equation}
\label{eq:comp_size_bound}
\sup_{x\in\mathbb X}\E\big[\vert K_T^{\mathrm{zz}}(x,\PP^x)\vert^q\big]<\infty.
\end{equation}
\end{lemma}

With this, we prove that the radius of stabilization is almost surely finite uniformly over all $t\in[0,T]$.

\begin{lemma}[Finiteness of stabilization radius]
\label{lem:stab_rad_bound}
Let $T<T_*^{\mathrm{zz}}$. For every fixed $x\in\mathbb X$,
\begin{equation*}
\sup_{t\in[0,T]}R_t(x)=R_T(x)<\infty \qquad\text{$P$-a.s.}
\end{equation*}
\end{lemma}

The next result establishes the relevant events for persistent Betti number increments when adding a single point to the Poisson process. For $\mathbf s,\mathbf t\in[0,T]^2$, recall the set $I_{\mathbf s,\mathbf t}$ from \eqref{eq:interval_definition}.
For fixed $n\ge 1$ and $x\in\mathbb W_n$, define the event
\begin{equation*}
E_x(\mathbf s,\mathbf t)
=
\bigcup_{X\in K_T^{\mathrm{zz}}(x,\PP_n^x)}
\big(\{A_X\in I_{\mathbf s,\mathbf t}\}\cup\{A_X+L_X\in I_{\mathbf s,\mathbf t}\}\big),
\end{equation*}
where we suppress the dependence on $n$. Thus, $E_x(\mathbf s,\mathbf t)$ occurs if a particle in the space-time component of $x$ in $\PP_n^x$ arrives or departs in $I_{\mathbf s,\mathbf t}$. 

\begin{lemma}[Relevant events for add-one increments]
\label{lem:relevant_events}
Let $T<T_*^{\mathrm{zz}}$ and fix $n\ge 1$, $x\in\mathbb W_n$ and $\mathbf s,\mathbf t\in[0,T]^2$. Then, almost surely on $E_x(\mathbf s,\mathbf t)^c$,
\begin{equation*}
D_x\big(\beta^{\mathrm{zz}}_p[\PP_n](\mathbf s)-\beta^{\mathrm{zz}}_p[\PP_n](\mathbf t)\big)=0.
\end{equation*}
\end{lemma}
For $D=K_T^{\mathrm{zz}}(x,\PP_n^x)$, the right panel of Figure~\ref{fig:relevant-time-intervals}
illustrates $E_x(\mathbf s,\mathbf t)^c$, as all points lie outside the shaded region.

Next, we wish to control the change in the persistent Betti numbers when resampling the particles with centers in a unit cube.
To that end, let
$$
\mc Q=\{z+[0,1)^d:z\in\R^d\}
$$
denote the collection of all translates of the unit cube $[0,1)^d$ and let $z_Q$ denote the center of $Q\in\mc Q$.
Moreover, let $\widetilde{\PP}$ denote an independent copy of $\PP$ and, for $Q\in\mc Q$, put
$$
\PP^{(Q)}=(\widetilde{\PP}\cap Q)\cup(\PP\cap Q^c),
$$
where restricting a particle configuration to a spatial set means restricting its particle centers to this set.
That is, $\PP^{(Q)}$ is an independent copy of $\PP$ on $Q$, yet the same as $\PP$ outside $Q$.
For any $A\subseteq\R^d$, let
$$
\mc R(A)=\{B\subseteq A:B\text{ is bounded and }\vert\partial B\vert=0\}
$$
denote the collection of all bounded Riemann measurable subsets of $A$.
Finally, for $Q\in\mc Q$, let $\mc H_Q$ denote the union of all space-time components at time horizon $T$ containing a particle with center in $Q$ in either $\PP$ or $\PP^{(Q)}$. To be precise, we put
$$
\mc H_Q(\PP)=\bigcup_{D\in\{\PP,\PP^{(Q)}\}}\ \bigcup_{X\in D\cap Q} K_T^{\mathrm{zz}}(X,D).
$$

\begin{lemma}[Moment bound and stabilization for cube resampling]
\label{lem:pi-perturb-moment}
Let $T<T_*^{\mathrm{zz}}$ and fix $q\ge 1$. Then there exist constants $C,c,C_q>0$ such that the following holds.
\begin{enumerate}[label=(\roman*)]
\item For every $r>0$,
\begin{equation}
\label{eq:cube_component_tail}
\sup_{Q\in\mc Q}P\big(\exists X\in\mc H_Q(\PP):Z_X\notin B(z_Q,r)\big)\le C\e^{-cr}.
\end{equation}
\item The number of particles in $\mc H_Q(\PP)$ satisfies
\begin{equation}
  \label{eq:cube_component_moment}
\sup_{Q\in\mc Q}\E[\vert\mc H_Q(\PP)\vert^q]\le C_q.
\end{equation}
\item For the persistent Betti numbers, we have
\begin{equation}
  \label{eq:cube_component_increment}
\sup_{Q\in\mc Q}\sup_{B\in\mc R(\R^d)}\sup_{\mathbf s\in[0,T]^2}
\E\big[\big\vert\beta^{\mathrm{zz}}_p[\PP\cap B](\mathbf s)
-\beta^{\mathrm{zz}}_p[\PP^{(Q)}\cap B](\mathbf s)\big\vert^q\big]\le C_q.
\end{equation}
\end{enumerate}
\end{lemma}

% In particular, choosing $Q=Q_{n,j}$ and $B=W_n$ in Lemma~\ref{lem:pi-perturb-moment}, we have for any fixed $q\ge 1$,
% \[
% \sup_{n\ge 1}\sup_{1\le j\le M_n}\sup_{\mathbf s\in[0,T]^2}
% \E\big[\big\vert\beta^{\mathrm{zz}}_p[\PP_n](\mathbf s)
% -\beta^{\mathrm{zz}}_p[\PP_n^{(j)}](\mathbf s)\big\vert^q\big]\le C_q.
% \]

% The exterior particles are identical in the three panels.
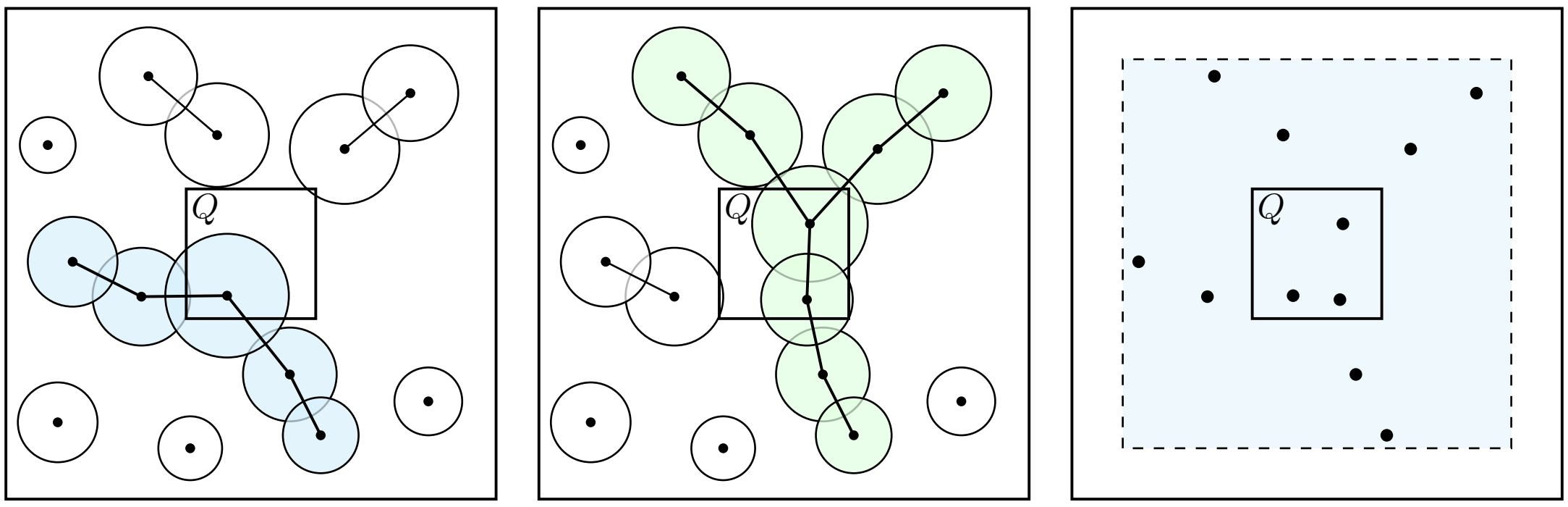
\begin{figure}[!htbp]
\centering
\resizebox{.95\linewidth}{!}{%
\begin{tikzpicture}[font=\small,line width=.55pt]
  \foreach \panel in {1,2,3}{
    \begin{scope}[xshift={(\panel-1)*5.35cm}]
      \draw[thick] (-2.46,-2.46) rectangle (2.46,2.46);
      \ifnum\panel=1
        \colorlet{west}{cyan!13}\colorlet{stem}{cyan!13}\colorlet{arms}{white}
      \else\ifnum\panel=2
        \colorlet{west}{white}\colorlet{stem}{green!11}\colorlet{arms}{green!11}
      \else
        \fill[cyan!6] (-1.95,-1.95) rectangle (1.95,1.95);
        \draw[dashed] (-1.95,-1.95) rectangle (1.95,1.95);
      \fi\fi
      % The exterior particles are the same before and after resampling.
      \foreach \name/\xx/\yy/\rad/\col in
        {L/-1.10/-.43/.49/west,LL/-1.79/-.08/.45/west,
         R/.39/-1.21/.47/stem,RR/.70/-1.82/.38/stem,
         U/-.34/1.19/.52/arms,UU/-1.03/1.78/.49/arms,
         B/.94/1.05/.55/arms,A/1.60/1.61/.48/arms,
         C/-1.94/-1.69/.40/white,D/-.61/-1.95/.32/white,
         E/-2.04/1.09/.28/white,F/1.78/-1.48/.34/white,
         old/-.24/-.42/.62/cyan!13,
         fork/.26/.30/.58/green!11,base/.23/-.46/.46/green!11}{
        \coordinate (\name) at (\xx,\yy);
        \ifnum\panel<3
          \def\showgrain{1}
          \def\oldname{old}\def\forkname{fork}\def\basename{base}
          \ifnum\panel=1
            \ifx\name\forkname \def\showgrain{0}\fi
            \ifx\name\basename \def\showgrain{0}\fi
          \else
            \ifx\name\oldname \def\showgrain{0}\fi
          \fi
          \ifnum\showgrain=1
            \draw[fill=\col,fill opacity=.72] (\name) circle[radius=\rad];
            \fill (\name) circle[radius=1.4pt];
          \fi
        \fi
      }
      \ifnum\panel=1
        \draw[thick] (LL)--(L)--(old)--(R)--(RR);
        \draw (UU)--(U) (A)--(B);
      \else\ifnum\panel=2
        \draw[thick] (UU)--(U)--(fork)--(B)--(A)
                     (fork)--(base)--(R)--(RR);
        \draw (LL)--(L);
      \else
        % The shared centers R and RR appear only once in the union.
        \foreach \name in {LL,L,old,R,RR,UU,U,fork,base,B,A}
          \fill (\name) circle[radius=1.8pt];
      \fi\fi
      \draw[thick] (-.65,-.65) rectangle (.65,.65);
      \node[anchor=north west,inner sep=1.2pt] at (-.65,.65) {$Q$};
    \end{scope}
  }
\end{tikzpicture}%
}
\caption{From left to right, $\PP$, $\PP^{(Q)}$ and the centers of the particles
in $\mc H_Q$. We shade the component of the particle in $Q$
before resampling (blue) and that of the two particles
in $Q$ after resampling (green). Once the observation window
contains the dashed square, enlarging it further does not change the resampling cost.}
\label{fig:cube-resampling}
\end{figure}

Finally, we establish a uniform bound on the expected increments of the persistent Betti numbers, which will be crucial for proving tightness.

\begin{lemma}[Uniform bound on time increments]
\label{lem:uniform_mean_increment}
Let $T<T_*^{\mathrm{zz}}$. Then there exists a constant $C>0$ such that for every $n\ge 1$ and $\mathbf s,\mathbf t\in[0,T]^2$,
\begin{equation*}
\big\vert\E[\beta^{\mathrm{zz}}_p[\PP_n](\mathbf s)]-\E[\beta^{\mathrm{zz}}_p[\PP_n](\mathbf t)]\big\vert
\le C\vert W_n\vert\|\mathbf s-\mathbf t\|.
\end{equation*}
\end{lemma}

To give some intuition behind the bound, the factor $\vert W_n\vert$
simply reflects that the expected number of particles grows proportionally
to the volume of the observation window. However, due to Lemma~\ref{lem:betti_event_grid}, only particles arriving
or departing in $I_{\mathbf s,\mathbf t}$ can give rise to an increment,
which accounts for the factor $\|\mathbf s-\mathbf t\|$. Finally, since
we are in the subcritical regime, the expected contribution from the
space-time component of any such particle is uniformly bounded,
giving rise to the constant $C$. The full details are in Section~\ref{sec:auxiliary_proofs}.

%
%SEC MOD
%
\section{Proof of the central limit theorems}
\label{sec:proofs}
This section is dedicated to proving the two functional CLTs for the persistent Betti numbers using Davydov's criterion (Theorem~\ref{thm:davydos}).
The approach we take is as follows: we split the proof into several propositions in Section~\ref{sec:proof_clt_pers_betti}, and prove Theorem~\ref{thm:clt_zz_pers_betti} from these.
These propositions will essentially cover items (i) and (ii) of Theorem~\ref{thm:davydos}, whereas we give a brief direct proof of item (iii).
We then establish the marginal convergence covered by (i) in Section~\ref{sec:finite_dimensional}, and establish bounds on the variance and cumulants in Section~\ref{sec:variance_cumulants}.
Finally, in Section~\ref{sec:ordinary_betti}, we argue why we can derive Theorem~\ref{thm:clt_pers_betti} from Theorem~\ref{thm:clt_zz_pers_betti}.
\subsection{Proof of the non-monotone case}
\label{sec:proof_clt_pers_betti}
We now proceed to state several intermediate results, which are to be used inside the proof of Theorem~\ref{thm:clt_zz_pers_betti}.
First, we record the finite-dimensional CLT for the persistent Betti numbers, which verifies condition (i) of Theorem~\ref{thm:davydos}.
\begin{proposition}[Finite-dimensional CLT]\label{prop:clt_finite_dim}
Let $m \in \mathbb{N}$ and $\mathbf t_1,\ldots,\mathbf t_m \in[0,T]^2$. Under the assumptions of Theorem~\ref{thm:clt_zz_pers_betti}, as $n\to\infty$,
$$
\vert W_n \vert^{-1/2} \bigl(\beta^{\mathrm{zz}}_p[\PP_n](\mathbf t_1) - \E[\beta^{\mathrm{zz}}_p[\PP_n](\mathbf t_1)],\ldots,\beta^{\mathrm{zz}}_p[\PP_n](\mathbf t_m) - \E[\beta^{\mathrm{zz}}_p[\PP_n](\mathbf t_m)]\bigr) \;\xrightarrow{ \ d \ }\; \mathcal N_m(0,\Sigma),
$$
for some positive semidefinite covariance matrix $\Sigma\in\mathbb R^{m\times m}$.
\end{proposition}
We now control the variance of the increment $\beta^{\mathrm{zz}}_p[\PP_n](\mathbf{s})-\beta^{\mathrm{zz}}_p[\PP_n](\mathbf{t})$, which we need for the tightness part of Davydov's criterion. 
%We write $\mathbf t = (t_1, t_2)$ and $\mathbf s = (s_1, s_2)$ for the birth and death times, respectively.
\begin{proposition}[Variance bound]\label{prop:variance-bound}
Under the assumptions of Theorem~\ref{thm:clt_zz_pers_betti}, there exists a constant $C > 0$ such that for any $n \ge 1$ and $\mathbf s, \mathbf t \in [0,T]^2$,
\begin{equation*}
\V\big[\beta^{\mathrm{zz}}_p[\PP_n](\mathbf{s})-\beta^{\mathrm{zz}}_p[\PP_n](\mathbf{t})\big] \le C \vert W_n \vert \Vert \mathbf{s}-\mathbf{t} \Vert.
\end{equation*}
\end{proposition}
Relying on the cumulant identity from Lemma~\ref{lem:eighth_moment_cumulants}, we also need sufficient control over the higher-order cumulants of the increments of the persistent Betti numbers.
\begin{proposition}[Cumulant bound]\label{prop:cumulant-bound}
Let $r \in \{3,4,5,6,7,8\}$.
Under the assumptions of Theorem~\ref{thm:clt_zz_pers_betti}, there exists a constant $C > 0$ such that for any $n \ge 1$ and $\mathbf s, \mathbf t \in [0,T]^2$,
\begin{equation*}
\big\vert \mathbb{K}_r\big[ \beta^{\mathrm{zz}}_p[\PP_n](\mathbf{s})-\beta^{\mathrm{zz}}_p[\PP_n](\mathbf{t}) \big] \big \vert \le  C \vert W_n \vert.
\end{equation*}
\end{proposition}
We can now use Lemma~\ref{lem:eighth_moment_cumulants} and Propositions~\ref{prop:clt_finite_dim} to \ref{prop:cumulant-bound} to prove Theorem~\ref{thm:clt_zz_pers_betti}.

\begin{proof}[Proof of Theorem~\ref{thm:clt_zz_pers_betti}]
Recall that we want to apply Theorem~\ref{thm:davydos} to prove that, as $n \to \infty$, $F_n \overset{\ d\ }{\longrightarrow} G$, where $G$ is a 
mean-zero Gaussian field in $D([0,T]^2)$ and 
\begin{equation*}
    F_n(\cdot) =\frac{
    \beta^{\mathrm{zz}}_{p}[\PP_n](\cdot)
    -
    \mathbb E[\beta^{\mathrm{zz}}_{p}[\PP_n](\cdot)]
    }{\sqrt{|W_n|}}.
\end{equation*}
First, since $\PP_n$ is almost surely finite, then by
\eqref{eq:zz_pers_betti_def} and Lemma~\ref{lem:uniform_mean_increment},
$F_n$ has sample paths in $D([0,T]^2)$ almost surely.
Furthermore, since the Borel $\sigma$-algebra on $D([0,T]^2)$
is generated by the point evaluations \cite[Section~5]{Janson2020},
measurability follows from the measurability of the particle event
times and the grain intersection events. By Proposition~\ref{prop:clt_finite_dim}, it remains to verify the bounds in Theorem~\ref{thm:davydos}(ii)--(iii).
We do this in the original coordinates and give the change of variables needed to apply the theorem at the end of Section~\ref{sec:variance_cumulants}.

We begin with verifying item (ii). Let $a_n = \vert W_n \vert^{-3/4}$, let $\Vert \mathbf{s} - \mathbf{t} \Vert \ge a_n $, and introduce $\mathbb{K}_{r,n} = \mathbb{K}_r[\beta^{\mathrm{zz}}_p[\PP_n](\mathbf{s})-\beta^{\mathrm{zz}}_p[\PP_n](\mathbf{t})]$. By Lemma~\ref{lem:eighth_moment_cumulants}
and the fact that the $r$-th cumulants are homogeneous of degree $r$,
\begin{align*}
\E\big[\vert F_n (\mathbf{s})- F_n(\mathbf{t}) \vert^8\big] 
 = \vert W_n \vert^{-4} \bigg(  105 \mathbb{K}_{2,n}^{4} & + 210 \mathbb{K}_{4,n}\mathbb{K}_{2,n}^{2} + 280 \mathbb{K}_{3,n}^{2}\mathbb{K}_{2,n} + \\
& \qquad 35 \mathbb{K}_{4,n}^{2} + 56 \mathbb{K}_{5,n}\mathbb{K}_{3,n} + 28 \mathbb{K}_{6,n}\mathbb{K}_{2,n} + \mathbb{K}_{8,n} \bigg).
\end{align*}
By Propositions~\ref{prop:variance-bound} and~\ref{prop:cumulant-bound},
there exists a constant $\widetilde C>0$ such that
$$
\E\big[|F_n(\mathbf s)-F_n(\mathbf t)|^8\big]
\le \widetilde C \bigg(
    \|\mathbf s-\mathbf t\|^4
    + \frac{\|\mathbf s-\mathbf t\|^2
            +\|\mathbf s-\mathbf t\|}{|W_n|}
    + \frac{1+\|\mathbf s-\mathbf t\|}{|W_n|^2}
    + \frac{1}{|W_n|^3}
    \bigg).
$$
Since $\|\mathbf s-\mathbf t\|\ge |W_n|^{-3/4}$, we have
$|W_n|^{-1}\le \|\mathbf s-\mathbf t\|^{4/3}$.
Using also $\|\mathbf s-\mathbf t\|\le T$,
$$
\E\big[|F_n(\mathbf s)-F_n(\mathbf t)|^8\big]
\le C' \big(
    \|\mathbf s-\mathbf t\|^4
    + \|\mathbf s-\mathbf t\|^{7/3}
    + \|\mathbf s-\mathbf t\|^{8/3}
    \big)
\le 3 C' (1+T)^{5/3} \|\mathbf s-\mathbf t\|^{7/3}
$$
for some constant $C'>0$.
Moreover, $F_n(0,0)=0$ almost surely, since almost surely no particle
has arrived at time zero. Thus, Theorem~\ref{thm:davydos}(ii) holds
with $\alpha=8$ and $\beta=7/3>2$.

It remains to verify (iii), so let
$$
U_n(\mathbf t)=\frac{\beta^{\mathrm{zz}}_p[\PP_n](\mathbf t)}{\sqrt{|W_n|}},\qquad
V_n(\mathbf t)=\frac{\E[\beta^{\mathrm{zz}}_p[\PP_n](\mathbf t)]}{\sqrt{|W_n|}},
$$
so that $F_n=U_n-V_n$. Note that both $U_n$ and $V_n$ are non-decreasing in the first coordinate and non-increasing in the second.
Let $a_n=|W_n|^{-3/4}$ and let
$k_n$, $s_{j,n}$ and $t_{j,n}$ be as in Theorem~\ref{thm:davydos}.
For every $(j_1,j_2,j_1^\pm,j_2^\pm)\in\mc J(k_n)$, exactly one
coordinate index changes by one, and the other stays fixed. Hence
\[
    |s_{j_1^\pm,n}-s_{j_1,n}|
    + |t_{j_2^\pm,n}-t_{j_2,n}|
    \le a_n.
\]
By the definition of $V_n$ and Lemma~\ref{lem:uniform_mean_increment},
\[
\max_{(j_1,j_2,j_1^\pm,j_2^\pm)\in\mc J(k_n)}
\big|V_n(s_{j_1^\pm,n},t_{j_2^\pm,n})
    -V_n(s_{j_1,n},t_{j_2,n})\big|
\le C\sqrt{|W_n|}\,a_n
= C|W_n|^{-1/4}\longrightarrow 0.
\]
The same bound holds for any two points at distance at most $a_n$ and hence also for the grid obtained by reversing the second coordinate.
This gives \eqref{eq:modulus-vanish} after the change of variables at the end of Section~\ref{sec:variance_cumulants} and completes the proof.
\end{proof}

\subsection{Convergence of finite-dimensional marginals}
\label{sec:finite_dimensional}
We now move on to proving Proposition~\ref{prop:clt_finite_dim}. For this, we rely on the CLT for independent lattice inputs in \cite[Theorem~2.1]{Penrose2005}.
Put $B_0=[-1,1]^d$ and $Q=[0,1)^d$.
Since $\PP$ is stationary and its restrictions to disjoint sets are independent, the particle configurations in the cubes $z+Q$, $z\in\Z^d$, translated back to $Q$, are independent and identically distributed. We want to apply this result to linear combinations of the persistent Betti numbers.
To be precise, for $\mathbf t_1,\ldots,\mathbf t_m\in[0,T]^2$, $\mathbf a=(a_1,\ldots,a_m)^\top\in\R^m$ and a finite particle configuration $D$, put
$$
H(D)=\sum_{i=1}^m a_i\beta^{\mathrm{zz}}_p[D](\mathbf t_i).
$$
As in Lemma~\ref{lem:pi-perturb-moment}, we now resample the particles with centers in $Q$ and consider the resulting change in $H$.
To that end, for $u\geq 1$, $A\in\mc R(B_0)$ and $B\in\mc R(\R^d)$, put
$$
H_u(A)=H(\PP\cap uA),\qquad
\Delta_QH(B)=H(\PP\cap B)-H(\PP^{(Q)}\cap B).
$$
Since the particle event times and the grain intersection events are measurable, so is $H$.
Note that $H_u(A)$ only depends on the configurations in the cubes intersecting $uB_0$.
Moreover, $H$ is translation-invariant since translating all particle centers by the same vector leaves the nerve complex unchanged at every time $t\in[0,T]$.
Thus, the increment in \cite[Eq.~(2.3)]{Penrose2005} is given by $\Delta_QH(y+uA)$ for $y\in\Z^d$, and it suffices to verify the following two conditions.
\begin{enumerate}[label=(\roman*)]
\item \emph{Moment condition.} We have
\begin{equation}
\label{eq:penrose_moment_condition}
\sup_{u\geq 1}\sup_{y\in\Z^d}\sup_{A\in\mc R(B_0)}
\E\big[\vert\Delta_QH(y+uA)\vert^4\big]<\infty.
\end{equation}
\item \emph{Stabilization condition.} There exists an almost surely finite random variable $\Delta_QH_\infty$ such that for every $A\in\mc R(B_0)$ and deterministic sequence $(u_k,y_k)_{k\geq 1}$ in $[1,\infty)\times\Z^d$,
\begin{equation}
\label{eq:penrose_stabilization_condition}
\Delta_QH(y_k+u_kA)\xrightarrow{\ P\ }
\begin{cases}
\Delta_QH_\infty & \text{if } \liminf_{k\to\infty}(y_k+u_kA)=\R^d,\\
0 & \text{if } \liminf_{k\to\infty}\big(y_k+u_k(B_0\setminus A)\big)=\R^d.
\end{cases}
\end{equation}
\end{enumerate}

\begin{proof}[Proof of Proposition~\ref{prop:clt_finite_dim}]
By the Cram\'er--Wold device, it suffices to show that for any $\mathbf a\in\R^m$, as $n\to\infty$,
\begin{equation}
\label{eq:cw-marginals}
\frac{H(\PP_n)-\E[H(\PP_n)]}{\sqrt{\vert W_n\vert}}
\xrightarrow{\ d\ }\mathcal N(0,\sigma^2),
\end{equation}
where $\sigma^2=\mathbf a^\top\Sigma\mathbf a$ for some positive semidefinite matrix $\Sigma$ independent of $\mathbf a$.

First, for $n\in\mathbb N$, let $z_{n,1},\ldots,z_{n,M_n}$ denote the points of $\Z^d\cap[-n,n)^d$ in lexicographic order, where $M_n=\vert W_n\vert=(2n)^d$.
Putting $Q_{n,j}=z_{n,j}+Q$, we have $\PP_n=\bigcup_{j=1}^{M_n}(\PP\cap Q_{n,j})$, since almost surely neither $\PP$ nor $\widetilde{\PP}$ has a particle center on the boundary of $W_n$.
For $j\in\{1,\ldots,M_n\}$, we now resample the particles with centers in $Q_{n,j}$, i.e., we put
\begin{equation}
\label{eq:lex_cube_resampling}
\PP_n^{(j)}=\PP^{(Q_{n,j})}\cap\mathbb W_n
=(\widetilde{\PP}_n\cap Q_{n,j})\cup\bigcup_{i\neq j}(\PP_n\cap Q_{n,i}),
\end{equation}
where $\widetilde{\PP}_n=\widetilde{\PP}\cap\mathbb W_n$.
By stationarity of $\PP$ and translation invariance of $H$, we have
$$
H(\PP_n)-H(\PP_n^{(j)})\overset{d}{=}\Delta_QH(W_n-z_{n,j}),
$$
which corresponds to choosing $u=n$, $A=B_0$ and $y=-z_{n,j}$ in \eqref{eq:penrose_moment_condition}.

\noindent\emph{Ad (i).} By the definition of $H$ and Lemma~\ref{lem:reality}, we have for any $B\in\mc R(\R^d)$,
\begin{align*}
\E\big[\vert\Delta_QH(B)\vert^4\big]
&\le m^3\sum_{i=1}^m\vert a_i\vert^4
\E\big[\big\vert\beta^{\mathrm{zz}}_p[\PP\cap B](\mathbf t_i)
-\beta^{\mathrm{zz}}_p[\PP^{(Q)}\cap B](\mathbf t_i)\big\vert^4\big].
\end{align*}
By applying Lemma~\ref{lem:pi-perturb-moment}(iii) with $q=4$ and $B=y+uA$ to the above display, we obtain
\[
\sup_{u\geq 1}\sup_{y\in\Z^d}\sup_{A\in\mc R(B_0)}
\E\big[\vert\Delta_QH(y+uA)\vert^4\big]
\leq C_4m^3\sum_{i=1}^m\vert a_i\vert^4<\infty,
\]
where we used that $y+uA\in\mc R(\R^d)$. This verifies \eqref{eq:penrose_moment_condition}.

\noindent\emph{Ad (ii).} First note that restricting the two configurations to $B$ cannot create any new paths to particles with centers in $Q$. Hence, as in the proof of Lemma~\ref{lem:pi-perturb-moment}(iii), the contributions from all components outside $\mc H_Q$ cancel.
Thus, by Lemma~\ref{lem:component_additivity}, we have for any $B\in\mc R(\R^d)$,
$$
\Delta_QH(B)=H(\PP\cap B\cap\mc H_Q)-H(\PP^{(Q)}\cap B\cap\mc H_Q).
$$
That is, once $B$ contains the centers of all particles in $\mc H_Q$, enlarging $B$ further does not change the resampling cost, see Figure~\ref{fig:cube-resampling}.
Since $\vert\mc H_Q\vert<\infty$ almost surely by Lemma~\ref{lem:pi-perturb-moment}(ii), we may thus put
$$
\Delta_QH_\infty=H(\PP\cap\mc H_Q)-H(\PP^{(Q)}\cap\mc H_Q).
$$
Now, if $\liminf_{k\to\infty}(y_k+u_kA)=\R^d$, then each of these finitely many centers eventually lies in $y_k+u_kA$. Hence, $\Delta_QH(y_k+u_kA)=\Delta_QH_\infty$ for all sufficiently large $k$.
Similarly, if $\liminf_{k\to\infty}\big(y_k+u_k(B_0\setminus A)\big)=\R^d$,
then eventually none of the centers belong to $y_k+u_kA$ and hence
$\Delta_QH(y_k+u_kA)=0$.
This verifies \eqref{eq:penrose_stabilization_condition} and completes the proof.
\end{proof}

\subsection{Variance and cumulant scaling}
\label{sec:variance_cumulants}
To control the variance, we apply the Poincaré inequality, which leaves us with bounding the integral of the squared add-one cost over the window $\mathbb W_n$.
Applying Mecke's formula will then amount to considering the point cloud $\PP_n^{xy}=\PP_n\cup\{x,y\}$ with two deterministic points $x,y\in\mathbb W_n$ added alongside the Poisson points.
For a particle configuration $D$ containing $x$, put
$$
L_T(x,D)=(1+\vert K_T^{\mathrm{zz}}(x,D)\vert)^{2(p+2)}.
$$

\begin{proof}[Proof of Proposition~\ref{prop:variance-bound}]
By Lemma~\ref{lem:relevant_events}, the Poincaré inequality and Lemma~\ref{lem:betti_change_bound},
\begin{align}
\V\big[\beta^{\mathrm{zz}}_p[\PP_n](\mathbf s)-\beta^{\mathrm{zz}}_p[\PP_n](\mathbf t)\big]
&\leq\int_{\mathbb W_n}
\E\big[
\big(D_x(\beta^{\mathrm{zz}}_p[\PP_n](\mathbf s)-\beta^{\mathrm{zz}}_p[\PP_n](\mathbf t))\big)^2
\big]\,\lambda( \mathrm d x)\notag\\
&\leq C\int_{\mathbb W_n}
\E\big[L_T(x,\PP_n^x)\mathbf 1_{E_x(\mathbf s,\mathbf t)}\big]
\,\lambda( \mathrm d x)
\label{eq:var_bound_poincare}
\end{align}
for some constant $C>0$.
Let $J_x(\mathbf s,\mathbf t)=\mathbf 1\{A_x\in I_{\mathbf s,\mathbf t}\}+\mathbf 1\{A_x+L_x\in I_{\mathbf s,\mathbf t}\}$. Then, by the union bound and Mecke's formula,
\begin{align}
\int_{\mathbb W_n}
& \E\big[L_T(x,\PP_n^x) \mathbf 1_{E_x(\mathbf s,\mathbf t)}\big]
\,\lambda( \mathrm d x)
\le
\int_{\mathbb W_n}\E[L_T(x,\PP_n^x)]
\,J_x(\mathbf s,\mathbf t)
\,\lambda( \mathrm d x)\notag\\
&\qquad \qquad +
\int_{\mathbb W_n}\int_{\mathbb W_n}
\E\big[L_T(x,\PP_n^{xy})\mathbf 1\{y\in K_T^{\mathrm{zz}}(x,\PP_n^{xy})\}\big]J_y(\mathbf s,\mathbf t)
\,\lambda( \mathrm d y) \lambda( \mathrm d x) .
\label{eq:var_bound_decomp}
\end{align}
Since $\mu_1$ has a bounded density, then by Lemma~\ref{lem:comp_size_bound}
we have for some $C'> 0$,
\[
\int_{\mathbb W_n} \E[L_T(x,\PP_n^x)] J_x(\mathbf s,\mathbf t)\,\lambda( \mathrm d x)
\le C'\|\mathbf s-\mathbf t\|\cdot \vert W_n \vert,
\]
where we also used that $\vert I_{\mathbf s,\mathbf t}\vert \le 2 \|\mathbf s-\mathbf t\|$.
For the second integral, first note that if
$y\in K_T^{\mathrm{zz}}(x,\PP_n^{xy})$,
then $K_T^{\mathrm{zz}}(x,\PP_n^{xy})=K_T^{\mathrm{zz}}(y,\PP_n^{xy})$
and hence also $L_T(x,\PP_n^{xy})=L_T(y,\PP_n^{xy})$.
Thus, by Fubini's theorem and another application of Mecke's formula,
\begin{align*}
&\int_{\mathbb W_n}\int_{\mathbb W_n}
\E\big[L_T(x,\PP_n^{xy})\mathbf 1\{y\in K_T^{\mathrm{zz}}(x,\PP_n^{xy})\}\big]J_y(\mathbf s,\mathbf t)
\,\lambda( \mathrm d y) \lambda( \mathrm d x)\\
&\quad =
\int_{\mathbb W_n}
\E\bigg[L_T(y,\PP_n^y)\sum_{X\in\PP_n}
\mathbf 1\{X\in K_T^{\mathrm{zz}}(y,\PP_n^y)\}\bigg]J_y(\mathbf s,\mathbf t)
\,\lambda( \mathrm d y)\\
&\quad =
\int_{\mathbb W_n}
\E\big[L_T(y,\PP_n^y)\big(\vert K_T^{\mathrm{zz}}(y,\PP_n^y)\vert-1\big)\big]J_y(\mathbf s,\mathbf t)
\,\lambda( \mathrm d y),
\end{align*}
where we used that $J_y(\mathbf s,\mathbf t)=0$ if $A_y>T$.
Using Lemma~\ref{lem:comp_size_bound}, we have for some constant $C''' > 0$,
\begin{align*}
&\int_{\mathbb W_n}\int_{\mathbb W_n}
\E\big[L_T(x,\PP_n^{xy})\mathbf 1\{y\in K_T^{\mathrm{zz}}(x,\PP_n^{xy})\}\big]J_y(\mathbf s,\mathbf t)
\,\lambda( \mathrm d y) \lambda( \mathrm d x)\\
&\quad \leq
\sup_{y\in\mathbb X}\E\big[(1+\vert K_T^{\mathrm{zz}}(y,\PP^y)\vert)^{2(p+2)+1}\big]
\int_{\mathbb W_n}J_y(\mathbf s,\mathbf t)\,\lambda( \mathrm d y)
\leq C'''\|\mathbf s-\mathbf t\|\cdot \vert W_n \vert.
\end{align*}
Combining this with \eqref{eq:var_bound_poincare} and \eqref{eq:var_bound_decomp} completes the proof.
\end{proof}

We now move on to bounding the $r$-th cumulant $\mathbb{K}_r[Y_n]$ of the persistent Betti number increment
$Y_n=\beta^{\mathrm{zz}}_p[\PP_n](\mathbf{s})-\beta^{\mathrm{zz}}_p[\PP_n](\mathbf{t})$
for $r \in \{3,4,5,6,7,8\}$. To accomplish this task, we
let $\mathbb{K}(X_1,\ldots,X_r)$ denote the joint cumulant of the random variables $X_1,\ldots,X_r$. Let $M>0$ and let $\mc J_r^{\neq}(M)$ denote the set of $r$-tuples $(j_1,\ldots,j_r)\in\{1,\ldots,M\}^r$ such that $j_i\neq j_k$ for some $i\neq k$, and let $\mathfrak D_r$ denote the set of all partitions of $\{1,\ldots,r\}$.
Then, by a general decomposition of joint cumulants in terms of moments \cite{Speed1983}, it follows for any random variables $X_1,\ldots,X_r$ with finite $r$-th moments that
\begin{equation*}
\mathbb{K}(X_1,\ldots,X_r) = \sum_{\mc D \in \mathfrak D_r} (\vert \mc D \vert - 1)! (-1)^{\vert \mc D \vert - 1} \prod_{B \in \mc D} \E\bigg[\prod_{i \in B} X_i\bigg].
\end{equation*}
That is, for each partition $\mc D$ of $\{1,\ldots,r\}$, we take the product over all blocks $B\in\mc D$ of the expectation of the product of the random variables $X_i$ with $i\in B$. Note that, by Hölder's inequality,
\begin{equation}
\vert\mathbb{K}(X_1,\ldots,X_r)\vert
\le \sum_{\mc D\in\mathfrak D_r}(\vert\mc D\vert-1)!
\prod_{i=1}^r \E[\vert X_i\vert^r]^{1/r}
\le r^r\prod_{i=1}^r \E[\vert X_i\vert^r]^{1/r},
\label{eq:joint-cumulant-bound}
\end{equation}
using that the number of partitions of $\{1,\ldots,r\}$ into $k$ blocks is bounded by $k^r/k!$.

\begin{proof}[Proof of Proposition~\ref{prop:cumulant-bound}]
First, recall the lexicographically ordered cubes $Q_{n,1},\ldots,Q_{n,M_n}$ from the proof of Proposition~\ref{prop:clt_finite_dim}.
For $j \in \{1,\ldots,M_n\}$, let
$$
\mathcal{F}_{n,j} = \sigma\left(\PP \cap \bigcup_{i=1}^j Q_{n,i} \right),
$$
i.e., the sigma-algebra generated by the points of the Poisson process in the first $j$ cubes, and let $\mathcal{F}_{n,0}$ denote the trivial sigma-algebra.
Then define the Doob martingale differences
$$
\Delta_{n,j} = \E\big[Y_n \mid \mathcal{F}_{n,j}\big] - \E\big[Y_n \mid \mathcal{F}_{n,j-1}\big].
$$
Since centering does not change the cumulants of order $r\geq 2$, then by multilinearity of the joint cumulant,
\begin{equation}\label{eq:efron-stein}
\mathbb{K}_r(Y_n) = \mathbb{K}_r(Y_n-\E[Y_n])
= \mathbb{K}_r\bigg(\sum_{j=1}^{M_n} \Delta_{n,j}\bigg)
= \sum_{j_1,\ldots,j_r=1}^{M_n} \mathbb{K}(\Delta_{n,j_1},\ldots,\Delta_{n,j_r}).
\end{equation}
The idea is that on the diagonal $j_1=\cdots=j_r$, it suffices to uniformly bound the moments of the martingale differences, whereas for the off-diagonal terms, we will also need to control the spatial dependence between the corresponding cubes.
Hence, we split into cases based on this.

\noindent\emph{On-diagonal part ($j_1=\cdots=j_r$).}
First, $\vert\mathbb{K}_r(X)\vert \le r^r \E[\vert X\vert^r]$ by \eqref{eq:joint-cumulant-bound}, so
$$
\sum_{j_1 = 1}^{M_n} \big\vert\mathbb{K}(\Delta_{n,j_1},\ldots,\Delta_{n,j_1})\big\vert
\le r^r \sum_{j_1 = 1}^{M_n} \E[\vert\Delta_{n,j_1}\vert^r].
$$
Recall from \eqref{eq:lex_cube_resampling} that $\PP_n^{(j)}$ is obtained by resampling the particles with centers in $Q_{n,j}$.
Since the restrictions of the Poisson process to disjoint cubes are independent, then
$$
\E\big[\beta^{\mathrm{zz}}_p[\PP_n^{(j)}](\mathbf{s})-\beta^{\mathrm{zz}}_p[\PP_n^{(j)}](\mathbf{t})
\mid \mathcal{F}_{n,j}\big]
=
\E\big[Y_n\mid \mathcal{F}_{n,j-1}\big].
$$
Hence, by putting
\begin{equation}
  \label{eq:resampling-cost}
D_{n,j}
=\beta^{\mathrm{zz}}_p[\PP_n](\mathbf{s})-\beta^{\mathrm{zz}}_p[\PP_n](\mathbf{t})
-\beta^{\mathrm{zz}}_p[\PP_n^{(j)}](\mathbf{s})+\beta^{\mathrm{zz}}_p[\PP_n^{(j)}](\mathbf{t}),
\end{equation}
we have $\Delta_{n,j}=\E[D_{n,j}\mid \mathcal{F}_{n,j}]$.
Thus, by Jensen's inequality and Lemma~\ref{lem:reality}, we have for any fixed $q\geq 1$,
\begin{align*}
\E[\vert\Delta_{n,j}\vert^q]
&\le \E[\vert D_{n,j}\vert^q]
\le 2^{q-1}\big(
\E\big[\vert\beta^{\mathrm{zz}}_p[\PP_n](\mathbf{s})-\beta^{\mathrm{zz}}_p[\PP_n^{(j)}](\mathbf{s})\vert^q\big]\\
&\qquad \qquad \qquad \qquad \qquad +
\E\big[\vert\beta^{\mathrm{zz}}_p[\PP_n](\mathbf{t})-\beta^{\mathrm{zz}}_p[\PP_n^{(j)}](\mathbf{t})\vert^q\big]\big),
\end{align*}
where we also used that Lemma~\ref{lem:reality} holds for any real exponent $q\geq 1$ by convexity.
By applying Lemma~\ref{lem:pi-perturb-moment}(iii) with $Q=Q_{n,j}$ and $B=W_n$ to the above display, we conclude that for some constant $C_q>0$,
\[
\sup_{n\geq 1}\sup_{1\leq j\leq M_n}\E[\vert\Delta_{n,j}\vert^q]
\leq \sup_{n\geq 1}\sup_{1\leq j\leq M_n}\E[\vert D_{n,j}\vert^q]
\leq C_q.
\]
In particular, choosing $q=r$, we have
\begin{equation}
\label{eq:diagonal-cumulant-bound}
\sum_{j_1 = 1}^{M_n} \big\vert\mathbb{K}(\Delta_{n,j_1},\ldots,\Delta_{n,j_1})\big\vert
\le r^r \sum_{j_1 = 1}^{M_n} \E[\vert\Delta_{n,j_1}\vert^r]
\le r^r C_r \vert W_n\vert,
\end{equation}
which suffices for the on-diagonal part.

\noindent\emph{Off-diagonal part ($j_i\neq j_k$ for some $i\neq k$).}
Let $d_\infty$ denote the distance function between two indices that measures the sup-norm distance between the centers of the corresponding unit cubes.
Then, let $j_*=j_*(j_1,\ldots,j_r)\in\{j_2,\ldots,j_r\}$ denote an index which satisfies that
$$
d_\infty(j_1,j_*)=\max_{2\le i\le r} d_\infty(j_1,j_i).
$$
Since
\begin{align*}
\sum_{(j_1,\ldots,j_r)\in \mc J_r^{\neq}(M_n)}
\big\vert\mathbb{K}(\Delta_{n,j_1},\ldots,\Delta_{n,j_r})\big\vert
=
\sum_{j_1=1}^{M_n}
\sum_{s=1}^\infty
\sum_{(j_2,\ldots,j_r): d_\infty(j_1,j_*)=s}
\big\vert\mathbb{K}(\Delta_{n,j_1},\ldots,\Delta_{n,j_r})\big\vert,
\end{align*}
it suffices to show that the inner sum can be bounded by an exponential term in $s$, uniformly in $n$ and $j_1$.
To that end, we define a radius of stabilization $R_{n,j}$ for the resampling cost $D_{n,j}$ introduced in \eqref{eq:resampling-cost}.
For every $\ell\in\mathbb N_0$, let
$$
\mc N_{n,j}^{(\ell)}=\bigcup_{m: d_\infty(m,j)\le \ell} Q_{n,m}
$$
denote the $\ell$-neighborhood of $Q_{n,j}$.
For a fixed realization of $\PP_n$ and of the resampled configuration $\PP_n^{(j)}$, let $R_{n,j}$ denote the smallest $\ell\in\mathbb N_0$ such that every space-time component containing a particle with center in $Q_{n,j}$ has all its particle centers in $\mc N_{n,j}^{(\ell)}$ in both configurations.
To be precise, we put
\begin{align*}
R_{n,j}
=\min\Big\{\ell\in\mathbb N_0:
&\text{ for every } D\in\{\PP_n,\PP_n^{(j)}\}
\text{ and every } K\in\mc K(\mc G_T^{\mathrm{zz}}(D)),\\
&\text{ if } Z_X\in Q_{n,j} \text{ for some } X\in K,
\text{ then } Z_Y\in\mc N_{n,j}^{(\ell)}
\text{ for all } Y\in K\Big\}.
\end{align*}
Since restricting the Poisson process to $W_n$ can only remove edges from the space-time intersection graph, then by Lemma~\ref{lem:pi-perturb-moment}(i), there exist constants $C,c>0$ such that
\begin{equation}
\label{eq:stab-tail-cumulant-proof}
\sup_{n\geq 1}\sup_{1\leq j\leq M_n}P(R_{n,j}>\ell)\leq C\e^{-c\ell}.
\end{equation}
Both $\mc N_{n,j}^{(\ell)}$ and $R_{n,j}$ are depicted in Figure~\ref{fig:localized-cumulant}. Let $D_{n,j}^{(\ell)}$ denote the resampling cost $D_{n,j}$ obtained by restricting both $\PP_n$ and $\PP_n^{(j)}$ to the cubes in $\mc N_{n,j}^{(\ell)}$. To be precise,
{\small
$$
D_{n,j}^{(\ell)} = \beta^{\mathrm{zz}}_p[\PP_n \cap \mc N_{n,j}^{(\ell)}](\mathbf{s})
- \beta^{\mathrm{zz}}_p[\PP_n \cap \mc N_{n,j}^{(\ell)}](\mathbf{t})
- \beta^{\mathrm{zz}}_p[\PP_n^{(j)} \cap \mc N_{n,j}^{(\ell)}](\mathbf{s})
+ \beta^{\mathrm{zz}}_p[\PP_n^{(j)} \cap \mc N_{n,j}^{(\ell)}](\mathbf{t}).
$$
}
Thus, by definition of $R_{n,j}$ and Lemma~\ref{lem:component_additivity}, we have
$$
D_{n,j}^{(\ell)}=D_{n,j}
\qquad\text{on } \{R_{n,j}\le \ell\}.
$$
Now define the localized martingale differences by
$$
\Delta_{n,j}^{(\ell)} = \E[D_{n,j}^{(\ell)}\mid \mathcal{F}_{n,j}].
$$
Then, by Jensen's inequality, we have for any fixed $q\geq 1$,
\begin{align}
\E\big[\vert\Delta_{n,j}-\Delta_{n,j}^{(\ell)}\vert^q\big]
=\E\big[\big\vert\E[D_{n,j}-D_{n,j}^{(\ell)}\mid \mathcal F_{n,j}]\big\vert^q\big]
\le \E\big[\vert D_{n,j}-D_{n,j}^{(\ell)}\vert^q
\mathbf 1\{R_{n,j}>\ell\}\big].
\label{eq:localized-delta-error}
\end{align}
Since Lemma~\ref{lem:pi-perturb-moment}(iii) also applies with $Q=Q_{n,j}$ and $B=\mc N_{n,j}^{(\ell)}$, then by the same argument as for the on-diagonal part, we have for some constant $C_q>0$,
\[
\sup_{n\geq 1}\sup_{1\le j\le M_n}\sup_{\ell\in\mathbb N_0}
\E[\vert\Delta_{n,j}^{(\ell)}\vert^q]
\le \sup_{n\geq 1}\sup_{1\le j\le M_n}\sup_{\ell\in\mathbb N_0}
\E[\vert D_{n,j}^{(\ell)}\vert^q]\le C_q.
\]
Thus, by \eqref{eq:localized-delta-error}, the Cauchy--Schwarz inequality, the above moment bounds with $q$ replaced by $2q$, and \eqref{eq:stab-tail-cumulant-proof},
\begin{align}
\E\big[\vert\Delta_{n,j}-\Delta_{n,j}^{(\ell)}\vert^q\big]
\le \E\big[\vert D_{n,j}-D_{n,j}^{(\ell)}\vert^{2q}\big]^{1/2}
P(R_{n,j}>\ell)^{1/2}
\le C_q'\e^{-c'\ell}
\label{eq:localized-delta-error-exp}
\end{align}
for constants $C_q',c'>0$ independent of $n,j,\ell,\mathbf{s}$ and $\mathbf{t}$.
Thus, we have shown that the $L^q$-norm of the error in using the approximation $\Delta_{n,j}^{(\ell)}$ for $\Delta_{n,j}$ is bounded by a term decaying exponentially in $\ell$.

Now fix $(j_1,\ldots,j_r)\in\mc J_r^{\neq}(M_n)$ and put $s=d_\infty(j_1,j_*)$. Choose
$$
\rho=\rho(s)=\left\lfloor\frac{s}{4r}\right\rfloor.
$$
The purpose of this choice is that the $\rho$-localized martingale differences can be split into two independent groups.
Indeed, define a graph on $\{1,\ldots,r\}$ by connecting distinct indices $i$ and $k$ whenever $d_\infty(j_i,j_k)\le 2\rho$.
If this graph were connected, then there would be a path with at most $r-1$ edges from $1$ to an index $i$ with $j_i=j_*$, and hence
$$
s=d_\infty(j_1,j_*)\le 2\rho(r-1)<s,
$$
which is impossible. Hence, the graph is disconnected. Therefore, there exists a partition
$$
\{1,\ldots,r\}=I\cup I^c,
\qquad I\neq\emptyset,\quad I^c\neq\emptyset,
$$
such that
$$
d_\infty(j_i,j_k)>2\rho
\qquad\text{for all } i\in I,\ k\in I^c.
$$
Consequently, we see that
$$
\left( \bigcup_{i\in I}\mc N_{n,j_i}^{(\rho)} \right) \cap
\left( \bigcup_{i\in I^c}\mc N_{n,j_i}^{(\rho)} \right) = \emptyset,
$$
i.e., the two regions are disjoint, see Figure~\ref{fig:localized-cumulant}.

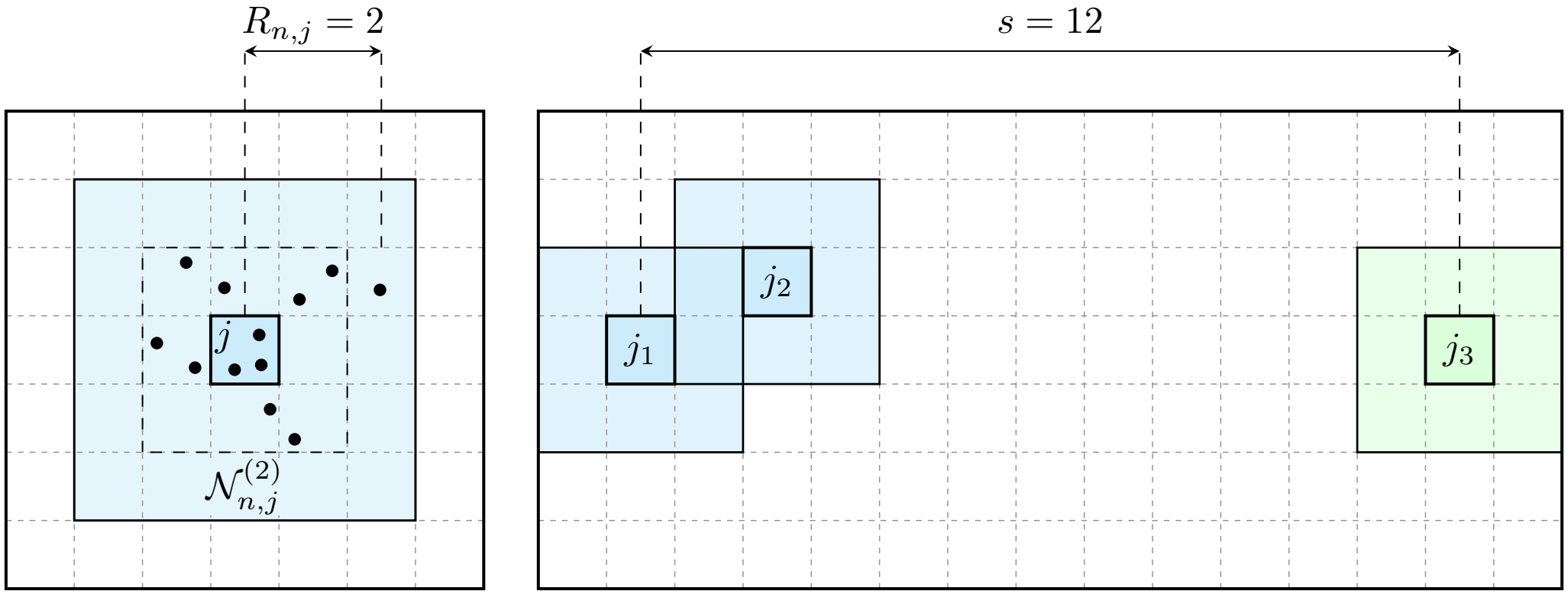
\begin{figure}[!htbp]
\centering
\resizebox{.9\linewidth}{!}{%
\begin{tikzpicture}[x=.63cm,y=.63cm,font=\small,
  mesh/.style={step=1,dash pattern=on 1.5pt off 1.6pt,
               black!42,line width=.3pt}]
  % The smallest neighborhood containing all relevant centers.
  \fill[cyan!9] (1,1) rectangle (6,6);
  \draw[mesh] (0,0) grid (7,7);
  \draw[thick] (0,0) rectangle (7,7);
  \draw[line width=.6pt] (1,1) rectangle (6,6);
  \draw[dashed] (2,2) rectangle (5,5);
  \draw[thick,fill=cyan!18] (3,3) rectangle (4,4);
  \node[anchor=north west,inner sep=1pt] at (3,4) {$j$};
  \foreach \xx/\yy in {2.21/3.60,2.77/3.24,3.35/3.21,
    3.74/3.28,3.71/3.72,3.20/4.41,2.64/4.78,
    4.30/4.24,4.78/4.66,5.48/4.38,3.87/2.63,4.23/2.19}
    \fill (\xx,\yy) circle[radius=1.65pt];
  \node[fill=cyan!9,inner sep=.2pt] at (3.5,1.5) {$\mc N_{n,j}^{(2)}$};
  \draw[dashed] (3.5,4)--(3.5,8.00) (5.5,5)--(5.5,8.00);
  \draw[<->,>=stealth] (3.5,7.88)--node[above,inner sep=2pt,text depth=2.6pt]
    {$R_{n,j}=2$} (5.5,7.88);

  % The shaded squares are the actual neighborhoods for rho=1.
  \begin{scope}[shift={(7.8,0)}]
    \def\selectedcubes{1/1/3/cyan!18,2/3/4/cyan!18,3/13/3/green!14}
    \foreach \i/\xx/\yy/\col in \selectedcubes{
      \fill[\col,fill opacity=.60] (\xx-1,\yy-1) rectangle (\xx+2,\yy+2);
    }
    \draw[mesh] (0,0) grid (15,7);
    \draw[thick] (0,0) rectangle (15,7);
    \foreach \i/\xx/\yy/\col in \selectedcubes{
      \draw[line width=.55pt] (\xx-1,\yy-1) rectangle (\xx+2,\yy+2);
    }
    \foreach \i/\xx/\yy/\col in \selectedcubes{
      \draw[fill=\col,thick] (\xx,\yy) rectangle ++(1,1);
      \node[inner sep=0pt] at (\xx+.5,\yy+.5) {$j_{\i}$};
    }
    \draw[dashed] (1.5,4)--(1.5,8) (13.5,4)--(13.5,8);
    \draw[<->,>=stealth] (1.5,7.88)--node[above,inner sep=2pt,text depth=2.6pt]
      {$s=12$} (13.5,7.88);
  \end{scope}
\end{tikzpicture}%
}
\caption{On the left, the cube $Q_{n,j}$ being resampled. All centers
lie in $\mc N_{n,j}^{(2)}$, but one lies outside the dashed square
$\mc N_{n,j}^{(1)}$. Hence $R_{n,j}=2$. On the right,
$s=d_\infty(j_1,j_3)=12$ and $r=3$, so $\rho=1$. Taking $I=\{1,2\}$,
we see that the two blue $\rho$-neighborhoods overlap, whereas
neither intersects the green one.}
\label{fig:localized-cumulant}
\end{figure}

Next, note that $D_{n,j}^{(\rho)}$ depends only on the restrictions of $\PP_n$ and $\widetilde{\PP}_n$ to $\mc N_{n,j}^{(\rho)}$.
Since the restrictions of the Poisson process to disjoint cubes are independent, then
\begin{align*}
\Delta_{n,j}^{(\rho)}
&=\E[D_{n,j}^{(\rho)}\mid\mathcal F_{n,j}] =\E\bigg[D_{n,j}^{(\rho)}
\mathrel{\bigg|}
\sigma\bigg(\PP\cap\bigcup_{\substack{m\leq j\\d_\infty(m,j)\leq\rho}}Q_{n,m}\bigg)\bigg].
\end{align*}
Hence, the family $\{\Delta_{n,j_i}^{(\rho)}:i\in I\}$ is independent of
$\{\Delta_{n,j_i}^{(\rho)}:i\in I^c\}$.
Thus, by the basic property of joint cumulants that they vanish whenever the arguments can be split into two independent non-empty subfamilies,
\begin{equation}
\label{eq:localized-cumulant-vanishes}
\mathbb{K}(\Delta_{n,j_1}^{(\rho)},\ldots,\Delta_{n,j_r}^{(\rho)})=0.
\end{equation}
Finally, by multilinearity of the joint cumulant,
\begin{align*}
\mathbb{K}(\Delta_{n,j_1},\ldots,\Delta_{n,j_r})
&=
\sum_{(\delta_1,\ldots,\delta_r)\in\{0,1\}^r}
\mathbb{K}(Y_{1,\delta_1},\ldots,Y_{r,\delta_r}),
\end{align*}
where $Y_{i,0}=\Delta_{n,j_i}^{(\rho)}$ and $Y_{i,1}=\Delta_{n,j_i}-\Delta_{n,j_i}^{(\rho)}$.
The term corresponding to $(\delta_1,\ldots,\delta_r)=(0,\ldots,0)$ is zero by \eqref{eq:localized-cumulant-vanishes}.
For any of the remaining terms, we have $\delta_k=1$ for some $k\in\{1,\ldots,r\}$.
Hence, by \eqref{eq:joint-cumulant-bound} and \eqref{eq:localized-delta-error-exp} with $q=r$, we have for some constants $C_r,c_r>0$,
\begin{align*}
\big\vert\mathbb{K}(Y_{1,\delta_1},\ldots,Y_{r,\delta_r})\big\vert
\leq r^r \E\big[\vert\Delta_{n,j_k}-\Delta_{n,j_k}^{(\rho)}\vert^r\big]^{1/r}
\prod_{i\neq k}\E\big[\vert Y_{i,\delta_i}\vert^r\big]^{1/r}
\leq C_r\e^{-c_r\rho},
\end{align*}
using that the $r$-th moments of both $Y_{i,0}$ and $Y_{i,1}$ are uniformly bounded.
Summing over the $2^r-1$ remaining choices of $(\delta_1,\ldots,\delta_r)$ and using that $\rho=\lfloor s/(4r)\rfloor\ge s/(4r)-1$,
\begin{equation}
\label{eq:single-off-diagonal-cumulant-decay}
\big\vert\mathbb{K}(\Delta_{n,j_1},\ldots,\Delta_{n,j_r})\big\vert
\leq C_r'\e^{-c_r's}
\end{equation}
for some constants $C_r',c_r'>0$. For fixed $j_1$ and $s$, the number of choices of $(j_2,\ldots,j_r)$ satisfying $d_\infty(j_1,j_*)=s$ is bounded by $(2s+1)^{d(r-1)}$.
Thus, by \eqref{eq:single-off-diagonal-cumulant-decay},
\begin{align*}
\sum_{(j_1,\ldots,j_r)\in\mc J_r^{\neq}(M_n)}
\big\vert\mathbb{K}(\Delta_{n,j_1},\ldots,\Delta_{n,j_r})\big\vert
\quad \leq
C_r'\sum_{j_1=1}^{M_n}\sum_{s=1}^{\infty}
(2s+1)^{d(r-1)}\e^{-c_r's}
\leq C_r''\vert W_n\vert
\end{align*}
for some constant $C_r''>0$.
Combining this with \eqref{eq:efron-stein} and \eqref{eq:diagonal-cumulant-bound} completes the proof.
\end{proof}

\noindent\emph{Application of Theorem~\ref{thm:davydos}.}
We now return to the proof of Theorem~\ref{thm:clt_zz_pers_betti} in Section~\ref{sec:proof_clt_pers_betti}.
In order to obtain a process which is non-decreasing in both coordinates, put
$$
\widetilde\beta^{\mathrm{zz}}_p[\PP_n](s,t)
=\#\{(b,d)\in\operatorname{PD}^{\mathrm{zz}}_p[\PP_n]:b\le s,\ d\ge T-t\}
$$
and let $\widetilde F_n$ denote the corresponding centered and rescaled process.
Here, we include $d=T-t$ to ensure right-continuity in $t$.
As in Section~\ref{sec:proof_clt_pers_betti}, $\widetilde F_n$ is a random element of $D([0,T]^2)$.
For every fixed $(s,t)$, almost surely no particle arrives or departs at $T-t$, and hence
$$
\widetilde\beta^{\mathrm{zz}}_p[\PP_n](s,t)=\beta^{\mathrm{zz}}_p[\PP_n](s,T-t).
$$
Thus, the finite-dimensional convergence in Proposition~\ref{prop:clt_finite_dim} carries over to $\widetilde F_n$.
Since reversing the second coordinate preserves distances, the bounds in Section~\ref{sec:proof_clt_pers_betti} apply unchanged.
In particular, $\widetilde F_n(0,0)=0$ almost surely. Hence, by Theorem~\ref{thm:davydos}, $\widetilde F_n$ converges in $D([0,T]^2)$ to a mean-zero Gaussian field $\widetilde G$ with almost surely continuous sample paths.

To return to the original coordinates, let $f\in D([0,T]^2)$ and put
$$
(\Phi f)(s,t)=\lim_{\varepsilon\downarrow0}f\big(s,(T-t-\varepsilon)\vee0\big).
$$
For $t<T$, taking the left limit excludes precisely the bars dying at $t$. Since almost surely no particle event occurs at $T$, then by continuity of the mean we have $F_n=\Phi\widetilde F_n$ almost surely.
The quadrant limits give $\Phi f\in D([0,T]^2)$. Moreover, $d_S(\Phi f,\Phi g)\le d_S(f,g)$, as is seen by replacing $\lambda_2(t)$ by $T-\lambda_2(T-t)$ in the definition of $d_S$ and taking left limits.
Hence, by the continuous mapping theorem, we obtain the desired convergence with $G(s,t)=\widetilde G(s,T-t)$.

\subsection{The monotone case and ordinary Betti numbers}
\label{sec:ordinary_betti}
We first prove Theorem~\ref{thm:clt_pers_betti}. The idea is to couple the original Poisson point process $\PP$ with a modified process $\widehat\PP$ with finite lifetimes such that up to time $T_0$, the persistent Betti numbers on $\PP$ and $\widehat\PP$ coincide, so we can transfer the CLT from $\widehat\PP_n$ to $\PP_n$.

\begin{proof}[Proof of Theorem~\ref{thm:clt_pers_betti}]
Choose a subcritical value $T_0 \in (T,T_*(\PP))$. Consider the modified Poisson point process 
$\widehat\PP$ defined as
\begin{equation}
  \label{eq:poisson_coupling}
\widehat\PP=\{(Z_X,A_X,\widehat L_X,S_X):X\in\PP\},
\end{equation}
where $\{\widehat L_X \colon X\in\PP\}$ are independent and identically distributed random variables with $\widehat L_X \sim\operatorname{Uniform}([T_0+1,T_0+2])$ and all independent of $\PP$ as well.
Thus, the process $\widehat\PP$ has a bounded lifetime density.
Let $t \in [0,T_0]$. If $A_X \le t$, then $A_X + \widehat L_X > t$ almost surely,
and hence $\mathcal C_t(\widehat\PP_n)=\mathcal C_t(\PP_n)$ almost surely for all $0 \le t\le T_0$.
As the complexes agree throughout $[0,T]$ and all arrows point forward, we
conclude that for any $\mathbf t\in[0,T]^2$,
\[
\beta_p[\PP_n](\mathbf t) = \beta^{\mathrm{zz}}_p[\widehat\PP_n](\mathbf t) \quad \text{almost surely}.
\]
Moreover, since $A_X+\widehat L_X>T_0$ for every particle $X$,
then $\mc G_{T_0}^{\mathrm{zz}}(\widehat\PP) = \mc G_{T_0}(\PP)$ almost surely.
Thus, by the choice of $T_0$, we have for every $r>0$,
$$
P\big(0\overset{\mc G_{T_0}^{\mathrm{zz}}(\widehat\PP)}
{\longleftrightarrow}\partial B(0,r)\big)
=P\big(0\overset{\mc G_{T_0}(\PP)}
{\longleftrightarrow}\partial B(0,r)\big)
\le C\e^{-\gamma r}.
$$
Hence, $T < T_0 \le T_*^{\mathrm{zz}}(\widehat\PP)$, so applying Theorem~\ref{thm:clt_zz_pers_betti} to $\beta^{\mathrm{zz}}_p[\widehat\PP_n]$ completes the proof.
\end{proof}

\begin{proof}[Proof of Corollary~\ref{cor:clt_ordinary_betti}]
By \eqref{eq:poisson_coupling}, it suffices to consider the non-monotone model. Let
\[
\begin{aligned}
Z_n(u)&=\frac{B_p[\PP_n](u)-\E[B_p[\PP_n](u)]}{\sqrt{|W_n|}},
&&u\in[0,T],\\
F_n(\mathbf t)&=\frac{\beta^{\mathrm{zz}}_p[\PP_n](\mathbf t)-\E[\beta^{\mathrm{zz}}_p[\PP_n](\mathbf t)]}{\sqrt{|W_n|}},
&&\mathbf t\in[0,T]^2.
\end{aligned}
\]
By \eqref{eq:zz_pers_betti_def}, we have almost surely for every $u\in[0,T]$,
\[
Z_n(u)=F_n(u,u).
\]
Thus, by Proposition~\ref{prop:clt_finite_dim}, the finite-dimensional distributions of $Z_n$ converge to those of the Gaussian limit restricted to $(u,u)$.
It remains to verify tightness. Recall from Section~\ref{sec:variance_cumulants} that $F_n=\Phi\widetilde F_n$ almost surely. Thus, for $u\in[0,T)$,
\[
Z_n(u)=\lim_{\varepsilon\downarrow0}\widetilde F_n(u,T-u-\varepsilon),
\]
while $Z_n(T)=\widetilde F_n(T,0)$. Consequently, for every $\delta>0$,
\[
\sup_{\substack{u,v\in[0,T]\\|u-v|\le\delta}}
|Z_n(u)-Z_n(v)|
\le
\sup_{\substack{\mathbf s,\mathbf t\in[0,T]^2\\
\|\mathbf s-\mathbf t\|\le2\delta}}
|\widetilde F_n(\mathbf s)-\widetilde F_n(\mathbf t)|.
\]
Since $\widetilde F_n$ converges in distribution in the Skorokhod topology to a
Gaussian field with continuous sample paths, the supremum on the
right-hand side becomes arbitrarily small in probability as we first
let $n\to\infty$ and then $\delta\downarrow 0$. Hence, for every $\gamma>0$,
\[
\lim_{\delta\downarrow0}\limsup_{n\to\infty}
P\left(
\sup_{u,v\in[0,T] \colon |u-v|\le\delta}
|Z_n(u)-Z_n(v)|>\gamma
\right)=0.
\]
Moreover, $Z_n\in D([0,T])$ and $Z_n(0)=0$ almost surely. Together with the finite-dimensional convergence, the corollary following Theorem~13.4 in \cite[p.~142]{billingsley}, applied after rescaling $[0,T]$ to $[0,1]$, completes the proof.
\end{proof}

\section{Proof of auxiliary results}
\label{sec:auxiliary_proofs}

% Proofs of Lemmas 4.3--4.12 for the section on proofs of auxiliary results.

% \begin{proof}[Proof of Lemma~\ref{lem:betti_change_bound_simplex}]
% It suffices to consider the insertion of $\sigma$. Since $\sigma$ is the only simplex in $C'$ which does not belong to $C$, we have $\dim H_k(C',C)=\mathbf 1\{k=q\}$.
% Let $f_p$ denote the map induced by the inclusion of $C$ into $C'$. The long exact sequence of the pair $(C',C)$ contains
% $$
% H_{p+1}(C',C)\longrightarrow H_p(C)\xrightarrow{f_p}H_p(C')\longrightarrow H_p(C',C).
% $$
% Hence, by exactness,
% \[
% 0\le \dim H_p(C)-\operatorname{rank} f_p\le \mathbf 1\{q=p+1\},\qquad 0\le \dim H_p(C')-\operatorname{rank} f_p\le \mathbf 1\{q=p\}.
% \]
% By the interval decomposition, $\operatorname{rank} f_p$ is the number of intervals present on both sides of the arrow. Thus, the two differences count the number of intervals ending and starting at this step, respectively. Their sum is bounded by $\mathbf 1\{q\in\{p,p+1\}\}$, which also gives \eqref{eq:betti_change_bound_simplex}.
% For a removal, the same inclusion is traversed in the opposite direction, interchanging births and deaths.
% \end{proof}

\begin{proof}[Proof of Lemma~\ref{lem:component_additivity}]
Every simplex present at any time has all its vertices in the same space-time component, and the inclusion maps act separately on these components. Thus, letting $\mathsf V_p(D)$ and $\mathsf V_p(K)$ denote the zigzag persistence modules of $D$ and $K$ on the event grid of $D$, we have
$$
\mathsf V_p(D)=\bigoplus_{K\in\mc K(\mc G_T^{\mathrm{zz}}(D))}\mathsf V_p(K),\qquad \operatorname{PD}_p^{\mathrm{zz}}[D]=\biguplus_{K\in\mc K(\mc G_T^{\mathrm{zz}}(D))}\operatorname{PD}_p^{\mathrm{zz}}[K],
$$
where the second equality follows by uniqueness of the interval decomposition and $\biguplus$ denotes union with multiplicities. Thus, by \eqref{eq:zz_pers_betti_def},
\[
\beta^{\mathrm{zz}}_p[D](s,t)=\sum_{K\in\mc K(\mc G_T^{\mathrm{zz}}(D))}\sum_{(b,d)\in\operatorname{PD}_p^{\mathrm{zz}}[K]}\mathbf 1\{b\le s,\ t<d\}=\sum_{K\in\mc K(\mc G_T^{\mathrm{zz}}(D))}\beta^{\mathrm{zz}}_p[K](s,t),
\]
which proves the claim.
\end{proof}

\begin{proof}[Proof of Lemma~\ref{lem:total_bar_bound}]
Let $0=\tau_0<\cdots<\tau_M=T$ denote the grid of particle event times
and observation boundaries. Since each particle arrives and departs at most once,
we have $M+1\le 2\vert D\vert+2$.
By the Interval Decomposition Theorem \cite[Theorem 2.5]{CarlssonDeSilva2010},
each interval module contributes one to the dimension of the homology group
at each event time in its support. Thus, for every $i\in\{0,\ldots,M\}$,
$$
\dim H_p(\mathcal C_{\tau_i}(D))
=\sum_{(b,d)\in\operatorname{PD}_p^{\mathrm{zz}}[D]}
\mathbf 1\{b\le \tau_i<d\}.
$$
Since every interval module has non-empty support, then
\begin{equation}
  \label{eq:sum_homology_bound}
\sum_{i=0}^M\dim H_p(\mathcal C_{\tau_i}(D))
=\sum_{(b,d)\in\operatorname{PD}_p^{\mathrm{zz}}[D]}
\sum_{i=0}^M\mathbf 1\{b\le \tau_i<d\} \ge N(D).
\end{equation}
Moreover, since the $p$-th homology group is a quotient of a subspace
of the vector space of $p$-chains, and each $p$-simplex consists of
$p+1$ vertices, we have
\begin{equation}
  \label{eq:sum_homology_bound_2}
\dim H_p(\mathcal C_{\tau_i}(D))
\le \#\{p\text{-simplices in }\mathcal C_{\tau_i}(D)\}
\le \binom{\vert D\vert}{p+1}.
\end{equation}
Combining \eqref{eq:sum_homology_bound} and \eqref{eq:sum_homology_bound_2} gives
$$
N(D)\le \sum_{i=0}^M\dim H_p(\mathcal C_{\tau_i}(D))
\le (2\vert D\vert+2)\binom{\vert D\vert}{p+1}
\le C_p(1+\vert D\vert)^{p+2},
$$
which proves the claim.
\end{proof}

\begin{proof}[Proof of Lemma~\ref{lem:betti_event_grid}]
The proof is by contraposition. Assume that 
$\beta_p^{\mathrm{zz}}[D](\mathbf s) \neq \beta_p^{\mathrm{zz}}[D](\mathbf t)$.
Then, for some barcode interval with endpoints $(b,d)$,
$$
\mathbf 1\{b\le s_1\}\mathbf 1\{s_2<d\} \neq \mathbf 1\{b\le t_1\}\mathbf 1\{t_2<d\},
$$
which implies that
\[
    b\in[s_1\wedge t_1,s_1\vee t_1]
    \quad\text{or}\quad
    d\in[s_2\wedge t_2,s_2\vee t_2].
\]
A birth endpoint at $0$ and a terminal death endpoint at $\infty$ have constant indicators on $[0,T]^2$. Thus, at least one endpoint whose indicator changes is a finite particle arrival or departure time belonging to $I_{\mathbf s,\mathbf t}$. This proves the claim.
\end{proof}

\begin{figure}[!htbp]
\centering
\resizebox{.85\linewidth}{!}{%
\begin{tikzpicture}[font=\small,line width=.5pt]
  \foreach \panel in {1,2}{
    \begin{scope}[xshift={(\panel-1)*8.62cm}]
      \draw[thick] (0,0) circle[radius=3.6];
      \draw (0,0) circle[radius=1.8];
      \draw (0,0) circle[radius=.56];
      \fill (0,0) circle[radius=1.2pt];
      \draw[->,>=stealth] (0,0)--(142:3.60)
        node[pos=.76,above right,inner sep=2pt] {$r$};
      \draw[->,>=stealth] (0,0)--(214:1.80);
      \node at (-1.32,-.41) {$r/2$};
      \draw[->,>=stealth] (0,0)--(95:.56);
      \node at (-.15,.84) {$a$};
      \ifnum\panel=1
        \node at (0,-3.98) {\emph{Case I}};
        \def\chain{1/.24/.15/.24,2/.68/.37/.29,3/1.24/.36/.36,
                   4/1.81/.18/.30,5/2.31/-.11/.32,6/2.90/-.16/.32,
                   7/3.43/.04/.32,8/3.90/.32/.28}
        \def\lastvertex{8}\def\markedvertex{3}
        \draw[dashed] (1.36,.52) circle[radius=1.2];
      \else
        \node at (0,-3.98) {\emph{Case II}};
        \def\chain{1/.24/.15/.25,2/.68/.345/.25,3/1.10/.19/.25,
                   4/1.53/.39/.25,5/1.98/.28/.25,6/2.39/.045/.25,
                   7/2.83/-.13/.25,8/3.30/-.10/.25,9/3.76/.06/.25}
        \def\lastvertex{9}\def\markedvertex{4}
        \draw[dashed] (0,0) circle[radius=1.08];
        \draw[->,>=stealth] (0,0)--(290:1.08);
        \node at (0,-1.40) {$r/2-2R$};
      \fi
      \foreach \i/\xx/\yy/\rad in \chain{
        \coordinate (V\i) at (\xx,\yy);
        \colorlet{shadegrain}{white}
        \ifnum\i=\markedvertex \colorlet{shadegrain}{cyan!27}\fi
        \draw[fill=shadegrain,fill opacity=.80] (V\i) circle[radius=\rad];
        \ifnum\i>1
          \pgfmathtruncatemacro{\previndex}{\i-1}
          \draw[thick] (V\previndex)--(V\i);
        \fi
        \fill (V\i) circle[radius=1.28pt];
      }
      \node[above right=5pt,inner sep=1pt] at (V\lastvertex) {$Z_Y$};
      \ifnum\panel=1
        \draw[->,>=stealth] (1.36,.52)--++(55:1.2);
        \node at (2.30,1.77) {$r/3$};
        \fill (1.36,.52) circle[radius=1.25pt];
        \draw (1.36,.52)--(1.17,.82);
        \node at (1.08,.975) {$u$};
      \fi
    \end{scope}
  }
\end{tikzpicture}%
}
\caption{A path from $X$ to $Y$ with $Z_X\in B(0,a)$ and $Z_Y\notin B(0,r)$.
In \emph{Case I}, the shaded grain has volume at least $v$ and
$Z_Y\notin B(u,r/3)$ for every $u$ in this grain.
In \emph{Case II}, all grains before the first exit from $B(0,r/2)$
have volume less than $v$. The last one (shaded) has its center outside
$B(0,r/2-2R)$.}
\label{fig:local-component-path}
\end{figure}
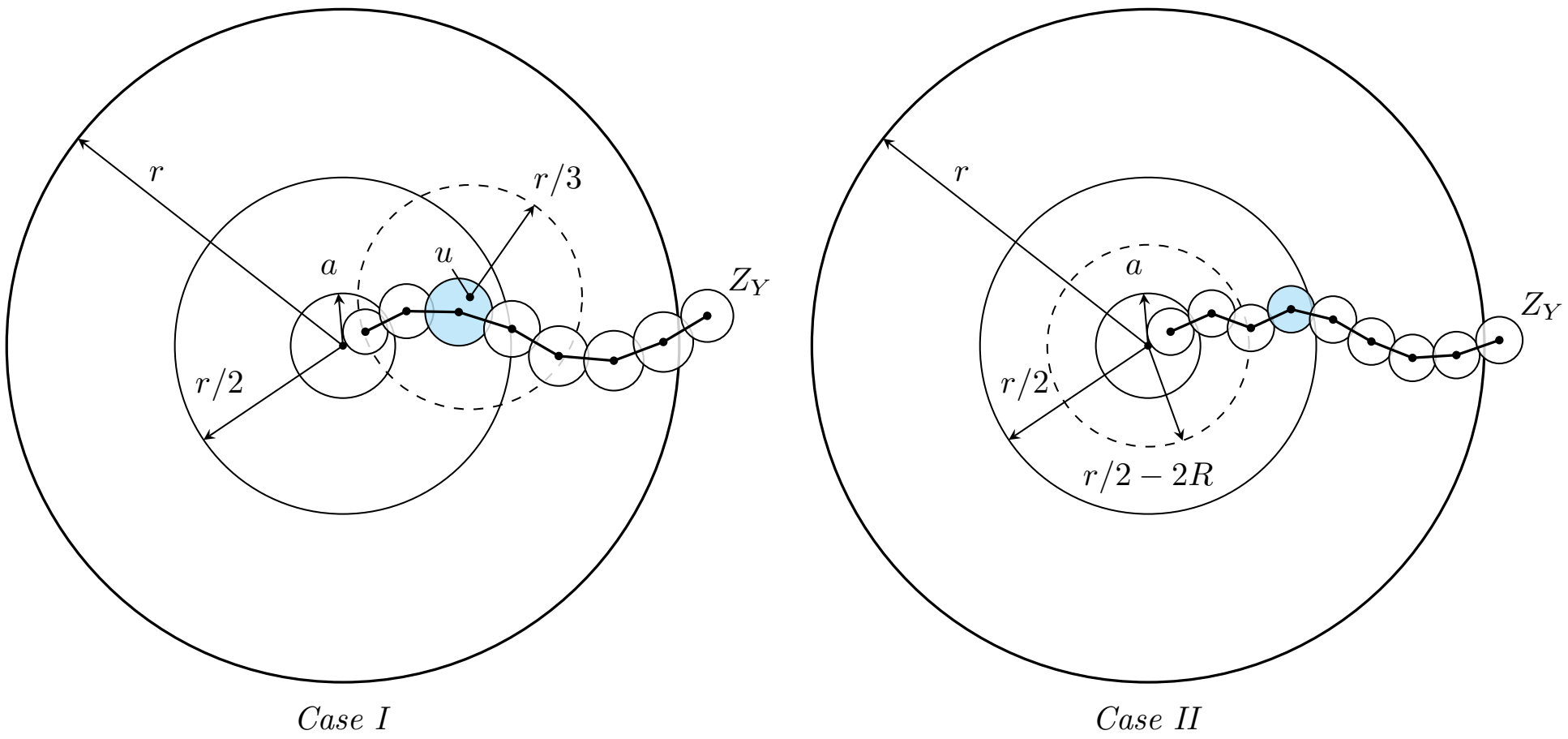

\begin{proof}[Proof of Lemma~\ref{lem:betti_change_bound}]
First, if $A_x>T$, then the add-one cost is zero. Otherwise, put $D=K_T^{\mathrm{zz}}(x,\PP_n^x)$.
Since $\PP_n^x$ and $\PP_n$ agree outside $D$, then by Lemmas~\ref{lem:component_additivity} and~\ref{lem:total_bar_bound}, we have for any $\mathbf t\in[0,T]^2$,
\begin{align*}
\big\vert D_x\beta^{\mathrm{zz}}_p[\PP_n](\mathbf t)\big\vert
&=\big\vert\beta^{\mathrm{zz}}_p[D](\mathbf t)-\beta^{\mathrm{zz}}_p[D\cap\PP_n](\mathbf t)\big\vert\\
&\le N(D)+N(D\cap\PP_n)\le 2C_p(1+\vert D\vert)^{p+2}.
\end{align*}
Since the bound is independent of $\mathbf t$, this completes the proof.
\end{proof}
\begin{proof}[Proof of Lemma~\ref{lem:comp_size_bound}]
We first show that for any fixed $a>0$, there exist constants $C_a,c_a>0$ such that for every $z\in\R^d$ and $r>0$,
\begin{equation}
\label{eq:local_component_bound}
P\big(\exists K\in\mc K(\mc G_T^{\mathrm{zz}}(\PP)),\ X,Y\in K: Z_X\in B(z,a),\ Z_Y\notin B(z,r)\big)\le C_a\e^{-c_ar}.
\end{equation}
By stationarity, it suffices to consider $z=0$. The idea is to apply
\eqref{eq:zz_subcrit_def} by integrating over a sufficiently large grain
or, failing this, to bound the probability of a long path of small grains.
To that end, put $q_v=\nu(\{S:\vert S\vert<v\})$. Since the grains have
non-empty interiors almost surely, $q_v\to 0$ as $v\downarrow 0$, and we
may thus choose $v>0$ such that $q_v\vert B(0,2R)\vert\le 1/2$.

Now suppose the event in \eqref{eq:local_component_bound} occurs for $z=0$ and $r$ sufficiently large. Fix a corresponding component $K$ and a simple path from $X$ to $Y$ in $K$. We consider the particles on this path up to, but excluding, the first one with center outside $B(0,r/2)$. We distinguish between the two cases illustrated in Figure~\ref{fig:local-component-path}.

\noindent\emph{Case I.} Some particle $X'$ before the first exit satisfies $\vert S_{X'}\vert\ge v$.
Let $E_T(u,s)$ denote the event that a space-time component covers $u$ and extends outside $B(u,s)$. For every $u\in\widetilde S_{X'}$, we have $\|u-Z_Y\|_2>r/2-R>r/3$ for $r>6R$. Since $Z_Y\in\widetilde S_Y$, the event $E_T(u,r/3)$ occurs for every such $u$. Hence,
$$
v\le\vert\widetilde S_{X'}\vert\le
\int_{B(0,r/2+R)}\mathbf 1\{E_T(u,r/3)\}\,\mathrm d u.
$$
Thus, by Markov's inequality, Fubini's theorem, stationarity, and \eqref{eq:zz_subcrit_def}, the probability of \emph{Case I} is bounded by
$$
\frac{1}{v}\int_{B(0,r/2+R)}P(E_T(u,r/3))\,\mathrm d u
\le \frac{C}{v}\vert B(0,r/2+R)\vert\e^{-\gamma r/3}.
$$

\noindent\emph{Case II.} All particles before the first exit have grain volume less than $v$.
Since consecutive centers are at distance at most $2R$, the last center before the exit lies outside $B(0,r/2-2R)$. Hence, we have a path of small grains from $B(0,a)$ to outside $B(0,r/2-2R)$.

By independent thinning, the centers of all particles with grain volume less than $v$ form a Poisson process of intensity $q_v$. Connecting any two such centers at distance at most $2R$ gives a graph containing the above path. Let $N_m$ denote the number of ordered paths in this graph with $m$ edges and distinct vertices starting in $B(0,a)$. By the multivariate Mecke formula and our choice of $v$,
$$
\E[N_m]=q_v\vert B(0,a)\vert\big(q_v\vert B(0,2R)\vert\big)^m
\le q_v\vert B(0,a)\vert 2^{-m}.
$$
Now the path before the first exit has at least $m=\lfloor(r/2-2R-a)/(2R)\rfloor$ edges. Hence, the probability of \emph{Case II} is bounded by
$$
P(N_m\ge 1)\le \E[N_m]\le C_a\e^{-c_ar}.
$$
Combining the two cases and absorbing the polynomial factor in \emph{Case I} into the exponential bound proves \eqref{eq:local_component_bound} for all $r$ by also choosing $C_a$ large enough.

Next, note that every component joined by the inserted particle $x$ has a particle center in $B(Z_x,2R)$. If $R_T(x)\ge r$ and $r>2R+2$, then at least one of these components has a center outside $B(Z_x,r/2)$. Indeed, otherwise $R_T(x)\le\lceil r/2+R\rceil<r$. Thus, by \eqref{eq:local_component_bound} with $a=2R$, we have for some constants $C,c>0$,
\begin{equation}
\label{eq:comp_size_bound_proof}
\sup_{x\in\mathbb X}P(R_T(x)\ge r)\le C\e^{-cr},\qquad r\ge 0,
\end{equation}
where we have again increased the constant to cover the remaining values of $r$.

Finally, let $N_r(x)$ denote the number of Poisson points with centers in $B(Z_x,r)$. Since every grain contains its center, on $\{m\le R_T(x)<m+1\}$ we have $\vert K_T^{\mathrm{zz}}(x,\PP^x)\vert\le 1+N_{m+1}(x)$. Thus, by the Cauchy--Schwarz inequality and \eqref{eq:comp_size_bound_proof}, we have for any fixed $q\ge 1$,
\[
\begin{aligned}
\E[\vert K_T^{\mathrm{zz}}(x,\PP^x)\vert^q]& \le C_q\sum_{m=0}^\infty (1+m)^{dq}\e^{-cm/2}<\infty,
\end{aligned}
\]
where we also used that $N_{m+1}(x)$ is Poisson distributed with mean $\vert B(0,m+1)\vert$. For non-integer $2q$, the moment bound follows by applying Jensen's inequality to the moment of order $\lceil 2q\rceil$. Since the bound is independent of $x$, this proves \eqref{eq:comp_size_bound}.
\end{proof}

% The two cases use the same concentric balls, with r=3.6 and R=.36
% in drawing units. Only the grains on a path from X to Y are shown.

\begin{proof}[Proof of Lemma~\ref{lem:stab_rad_bound}]
Note that if $0\le s\le t\le T$, then every vertex and edge of $\mc G_s^{\mathrm{zz}}(\PP^x)$ also belongs to $\mc G_t^{\mathrm{zz}}(\PP^x)$. Hence, $K_s^{\mathrm{zz}}(x,\PP^x)\subseteq K_t^{\mathrm{zz}}(x,\PP^x)$ and thus, by \eqref{eq:stab_rad_def} and \eqref{eq:comp_size_bound_proof},
$$
\sup_{t\in[0,T]}R_t(x)=R_T(x)<\infty\qquad\text{$P$-a.s.,}
$$
which completes the proof.
\end{proof}

\begin{proof}[Proof of Lemma~\ref{lem:relevant_events}]
By Lemma~\ref{lem:component_additivity}, all components common to $\PP_n$ and $\PP_n^x$ cancel in the add-one cost. Thus, for any $\mathbf u\in[0,T]^2$,
$$
D_x\beta^{\mathrm{zz}}_p[\PP_n](\mathbf u)=\beta^{\mathrm{zz}}_p[K_T^{\mathrm{zz}}(x,\PP_n^x)](\mathbf u)-\beta^{\mathrm{zz}}_p[\PP_n\cap K_T^{\mathrm{zz}}(x,\PP_n^x)](\mathbf u).
$$
If $E_x(\mathbf s,\mathbf t)$ does not occur, then neither of the two configurations on the right-hand side has a particle arriving or departing in $I_{\mathbf s,\mathbf t}$. Thus, by applying Lemma~\ref{lem:betti_event_grid} to both configurations, we have
$$
D_x\beta^{\mathrm{zz}}_p[\PP_n](\mathbf s)=D_x\beta^{\mathrm{zz}}_p[\PP_n](\mathbf t),
$$
which proves the claim.
\end{proof}

\begin{proof}[Proof of Lemma~\ref{lem:pi-perturb-moment}]
\emph{Ad (i).} By definition of $\mc H_Q$, if some particle in $\mc H_Q$ has its center outside $B(z_Q,r)$, then either in $\PP$ or in $\PP^{(Q)}$ there is a space-time component with a particle center in $Q$ and another one outside $B(z_Q,r)$.
Since $\PP^{(Q)}$ has the same distribution as $\PP$, then by the union bound,
\begin{align*}
P\big(\exists X\in\mc H_Q:Z_X\notin B(z_Q,r)\big)
&\le 2P\big(\exists X\in\PP\cap Q,\ Y\in K_T^{\mathrm{zz}}(X,\PP):Z_Y\notin B(z_Q,r)\big)\\
&\le C\e^{-cr},
\end{align*}
where the last step follows from \eqref{eq:local_component_bound} with $a=\sqrt d$.
This proves \eqref{eq:cube_component_tail}.

\noindent\emph{Ad (ii).} First note that each component contributing to $\mc H_Q$ contains at least one particle with center in $Q$. Hence,
$$
\vert\mc H_Q\vert\le \sum_{X\in\PP\cap Q}\vert K_T^{\mathrm{zz}}(X,\PP)\vert+\sum_{X\in\PP^{(Q)}\cap Q}\vert K_T^{\mathrm{zz}}(X,\PP^{(Q)})\vert.
$$
Applying Lemma~\ref{lem:reality} with $m=q$, first with $M=2$ and subsequently with $M=\vert\PP\cap Q\vert$ when $\PP\cap Q\neq\emptyset$, and using that the two sums have the same distribution, we obtain by Mecke's formula that
\begin{align*}
\E[\vert\mc H_Q\vert^q]
&\le 2^q\E\bigg[\sum_{X\in\PP\cap Q}\vert\PP\cap Q\vert^{q-1}\vert K_T^{\mathrm{zz}}(X,\PP)\vert^q\bigg]\\
&=2^q\int_{\{x\in\mathbb X:Z_x\in Q\}}\E\big[(1+\vert\PP\cap Q\vert)^{q-1}\vert K_T^{\mathrm{zz}}(x,\PP^x)\vert^q\big]\,\lambda(\mathrm d x)
\end{align*}
for any $q\geq 1$. Thus, by the Cauchy--Schwarz inequality and Lemma~\ref{lem:comp_size_bound},
\[
\E[\vert\mc H_Q\vert^q]\leq 2^q\E\big[(1+\vert\PP\cap Q\vert)^{2(q-1)}\big]^{1/2}\sup_{x\in\mathbb X}\E\big[\vert K_T^{\mathrm{zz}}(x,\PP^x)\vert^{2q}\big]^{1/2}\leq C_q,
\]
using also that $\vert\PP\cap Q\vert$ is Poisson distributed with mean $\vert Q\vert=1$.
This proves \eqref{eq:cube_component_moment}.

\noindent\emph{Ad (iii).} Let $B\in\mc R(\R^d)$ and $\mathbf s\in[0,T]^2$. If a particle $X$ arriving by time $T$ satisfies $X\notin\mc H_Q$ and $Z_X\in B$, then its component is the same in both restricted configurations, since no path starting at this particle reaches a particle with center in $Q$.
Thus, by Lemma~\ref{lem:component_additivity}, the contributions from all components outside $\mc H_Q$ cancel. Bounding the remaining contributions by the total number of bars and applying Lemma~\ref{lem:total_bar_bound}, we obtain
\begin{align*}
\big\vert\beta^{\mathrm{zz}}_p[\PP\cap B](\mathbf s)-\beta^{\mathrm{zz}}_p[\PP^{(Q)}\cap B](\mathbf s)\big\vert
&\le N(\PP\cap B\cap\mc H_Q)+N(\PP^{(Q)}\cap B\cap\mc H_Q)\\
&\le 2C_p(1+\vert\mc H_Q\vert)^{p+2}.
\end{align*}
Applying (ii) with $q$ replaced by $q(p+2)$ yields \eqref{eq:cube_component_increment} and completes the proof.
\end{proof}

\begin{proof}[Proof of Lemma~\ref{lem:uniform_mean_increment}]
Like in the proof of Proposition~\ref{prop:variance-bound}, we define for $x\in\mathbb X$,
$$
J_x(\mathbf s,\mathbf t)=\mathbf 1\{A_x\in I_{\mathbf s,\mathbf t}\}+\mathbf 1\{A_x+L_x\in I_{\mathbf s,\mathbf t}\}, \qquad
L_T(x,\PP_n)=(1+\vert K_T^{\mathrm{zz}}(x,\PP_n)\vert)^{2(p+2)}.
$$
By Lemma~\ref{lem:betti_event_grid}, only components containing a particle arriving or departing in $I_{\mathbf s,\mathbf t}$ can contribute to the increment.
Thus, by Lemmas~\ref{lem:component_additivity} and~\ref{lem:total_bar_bound},
$$
\big\vert\beta^{\mathrm{zz}}_p[\PP_n](\mathbf s)-\beta^{\mathrm{zz}}_p[\PP_n](\mathbf t)\big\vert
\le \sum_K N(K)\sum_{X\in K}J_X(\mathbf s,\mathbf t)
\le C_p\sum_{X\in\PP_n}L_T(X,\PP_n)J_X(\mathbf s,\mathbf t),
$$
where $K$ runs through the components of $\mc G_T^{\mathrm{zz}}(\PP_n)$.
Taking expectations and applying Mecke's formula, we obtain
$$
\E\big[\big\vert\beta^{\mathrm{zz}}_p[\PP_n](\mathbf s)-\beta^{\mathrm{zz}}_p[\PP_n](\mathbf t)\big\vert\big]
\le C_p\int_{\mathbb W_n}\E[L_T(x,\PP_n^x)]J_x(\mathbf s,\mathbf t)\,\lambda(\mathrm d x)
\le C\vert W_n\vert\|\mathbf s-\mathbf t\|,
$$
where the last inequality follows from the bound on the first integral
on the right-hand side of \eqref{eq:var_bound_decomp}. This completes the proof.
\end{proof}

\section{Empirical analysis}
\label{sec:dat}
We now turn to the question of whether persistent Betti numbers distinguish a spatially random arrangement from clustering or regular spacing, 
and when the Normal approximation is accurate enough to calibrate such a test. After specifying the statistics of interest in Section~\ref{sec:setup}, in Section~\ref{sec:simulations} we address these questions in simulations,
 where the data-generating model and all arrival and departure times are known.
 Afterward, in Section~\ref{sec:data_analysis}, we study microscopy images of black silicon, where only the final spatial pattern is observed. 
In that case, the statistical question is whether the topology of each image agrees with an explicitly specified spatial reference model. All code for the empirical analysis is available \href{https://github.com/Statolaj/clt-dynamic-boolean/tree/main}{\emph{here}}.

\subsection{Test statistics}
\label{sec:setup}
Throughout, let $T=1.5$. For each realization, we evaluate
\begin{equation}
 \label{eq:empirical-intervals}
 Y^{(p)}=\begin{cases}
\bigl(\beta_p[\mathcal C](0.2,0.6),\beta_p[\mathcal C](0.6,1.0),\beta_p[\mathcal C](1.0,1.4)\bigr), &\text{monotone},\\
\bigl(\beta^{\mathrm{zz}}_p[\mathcal C](0.2,0.6),\beta^{\mathrm{zz}}_p[\mathcal C](0.6,1.0),\beta^{\mathrm{zz}}_p[\mathcal C](1.0,1.4)\bigr), &\text{non-monotone}.
\end{cases}
\end{equation}
Thus, the three entries count features that persist across $[0.2,0.6]$, $[0.6,1.0]$, and $[1.0,1.4]$, including features still present at $T$.
The synthetic tests use $Y=Y^{(0)}$. For the images, we use both dimensions, $Y=(Y^{(0)},Y^{(1)})$, and supplement these six counts with ordinary Betti curves.
As in \eqref{eq:pers_betti_def} and \eqref{eq:zz_pers_betti_def}, for an interval $[a,u]$, we use the complex after the events at $u$ and hence count bars with $b\le a$ and $d>u$. In the simulations, the probability of a death at a fixed time is zero, and none of the 30 image grids contains $0.6$, $1.0$, or $1.4$. For the ordinary Betti curves, we likewise use the complex after each event.

To see how we compute $Y^{(0)}$ in the simulations, consider, e.g., the first interval $[0.2,0.6]$. We keep all particles active at some point in this interval and join two of them if their grains intersect while both are active in the interval. We then count the connected components of this graph containing a particle active at time $0.2$ and a particle active at time $0.6$. Note that these may well be two different particles.
Since successive particles along a path between them have overlapping activity intervals, each component we count is represented at every time in $[0.2,0.6]$.
By \cite[Propositions~3.17 and~4.9]{KimMemoliPosets2021}, the number of these \emph{full components} equals the number of bars in dimension zero containing $[0.2,0.6]$.

Let $\widehat\mu$ and $\widehat\Sigma$ denote the sample mean and unbiased covariance of $Y$ from an independent pilot sample. We use the quadratic statistic
\begin{equation}
 \label{eq:empirical-Q}
 Q(y)=(y-\widehat\mu)^\top\widehat\Sigma^+(y-\widehat\mu).
\end{equation}
Here, $\widehat\Sigma^+$ inverts the covariance on its retained eigenspace of dimension $r$. We retain eigenvalues greater than $\max\{10^{-10},10^{-8}\lambda_{\max}(\widehat\Sigma)\}$.
If all eigenvalues are retained, then $\widehat\Sigma^+$ reduces to the usual inverse $\widehat\Sigma^{-1}$. We use two tests based on \eqref{eq:empirical-Q}. \emph{The Gaussian test} rejects when $Q(Y)>\chi^2_{r,0.95}$. To deduce a $\chi^2_r$ limit from the CLT, it suffices that the pilot sample grows, the mean and covariance are estimated consistently on the CLT scale, and the limiting eigenvalues are separated from the relative cutoff. Here, we use 512 pilot realizations throughout. Hence, increasing the window alone does not remove the estimation error, and the $\chi^2_r$ law is an approximation.
For \emph{the Monte Carlo test}, we compare the same value of $Q$ with those obtained from $B$ further null simulations, using
\begin{equation}
 \label{eq:empirical-pmc}
 p_{\rm MC}^{Q}(y)=
 \frac{1+\sum_{b=1}^B\mathbf{1}\{Q(Y^{(b)})\ge Q(y)\}}{B+1}.
\end{equation}
Both tests reject for a large discrepancy from the null mean. Conditional on the pilot, the Monte Carlo rank is valid when the observed and calibration statistics are exchangeable under the stated null and is conservative in the presence of ties. It provides a finite-sample reference for assessing the Normal approximation.

\subsection{Simulations}
\label{sec:simulations}
We keep three simulation samples separate: a \emph{pilot} estimates the centering and covariance, a \emph{calibration sample} supplies Monte Carlo critical values,
 and an \emph{evaluation sample} estimates rejection probabilities. Unless stated otherwise, the significance level is $5\%$.
The null model is a homogeneous Poisson process of grain centers with unit intensity and independent marks. Specifically, let $d=2$ and $W_n=[-n,n]^2$ with $n\in\{10,25,50,100\}$,
and in the null model, let $X=(Z_X,A_X,L_X,S_X)$ denote a point of the marked Poisson process with
$$
Z_X\sim\operatorname{Uniform}(W_n),\qquad
 A_X\sim\operatorname{Uniform}(0,10),\qquad
 L_X\sim\operatorname{Exp}(1),\qquad S_X=B(0,R_X),
$$
where $R_X=\max(0.5,\min(1.5,G_X))$ and $G_X \sim N(1,0.1^2)$. Since $T=1.5$, then on average $15\%$ of the grains arrive by $T$.
 Replacing all radii by $1.5$ and retaining every such grain gives a fixed-radius Boolean model of reduced density $0.15\pi(1.5)^2\simeq1.060$.
  This lies below the numerical threshold $1.12809$ for equal planar disks reported by Mertens and Moore~\cite{MertensMoore2012}. 
  This motivates the radius and filtration time choices in the simulation experiment.
For the monotone model, we put $L_X=\infty$, retaining the same centers, radii, and arrivals in each realization.
We call this null model the complete spatial randomness (CSR) model. Based on these laws, we then consider the Boolean model in \eqref{eq:dyn_bool_model}.
We now examine three statistical questions: 
\begin{enumerate}[label=(\roman*)]
  \item Is the Normal approximation appropriate for finite-size windows?
  \item Does approximate Normal behavior remain beyond the subcritical intensity?
  \item Which spatial alternatives can the persistent counts $Y$ detect?
\end{enumerate}
We begin with the examination of the Normal approximation in finite windows.
\subsubsection*{Normal approximation in finite windows}
Recall that for the simulations, the statistic of interest is $Y=Y^{(0)}$, i.e., the number of persistent connected components across each of the three time intervals in \eqref{eq:empirical-intervals}. In order to examine how well the Normal approximation works for finite windows, we first investigate how often the two tests reject the null hypothesis when the underlying model is indeed the CSR model.
For each $n\in\{10,25,50,100\}$ and in each of the two regimes, we use 512 realizations for the pilot, $B=1999$ realizations for the calibration sample, and 2000 realizations for the evaluation sample.
Recall that these three samples are independent, whereas for each realization we use the same centers, radii, and arrival times in the two regimes. This allows us to directly compare the effect of introducing finite lifetimes. Furthermore, we retain all three eigenvalues of $\widehat\Sigma$, so that the Gaussian test amounts to comparing the test statistic $Q(Y)$ with the $95\%$ quantile of a $\chi^2_3$ distribution.

\begin{table}[!ht]\centering\small
\caption{Percentage of realizations under the CSR model for which the Gaussian and Monte Carlo tests reject the null hypothesis at a significance level of $5\%$.}
\label{tab:empirical-synthetic-size}
\begin{tabular}{r rr rr}\toprule
 &\multicolumn{2}{c}{Monotone}&\multicolumn{2}{c}{Non-monotone}\\
\cmidrule(lr){2-3}\cmidrule(lr){4-5}
$n$&Gaussian&Monte Carlo&Gaussian&Monte Carlo\\\midrule
10 & 4.60 & 5.10 & 4.80 & 4.60 \\
25 & 5.35 & 5.40 & 4.95 & 5.60 \\
50 & 5.30 & 3.55 & 5.25 & 4.40 \\
100 & 6.15 & 4.90 & 6.30 & 4.90 \\
\bottomrule\end{tabular}
\end{table}

\begin{figure}[!ht]\centering
\includegraphics[width=.85\textwidth]{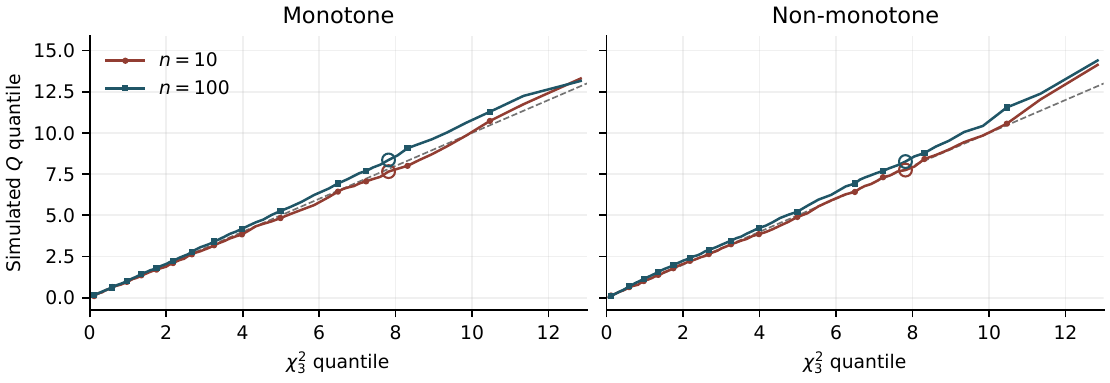}
\caption{Empirical quantiles of $Q(Y)$ under the CSR model plotted against the corresponding quantiles of the $\chi^2_3$ distribution. The circles indicate the $95\%$ quantiles.}
\label{fig:empirical-null-qq}
\end{figure}

From Table~\ref{tab:empirical-synthetic-size}, we see that the rejection probabilities for the Gaussian test are quite close to the chosen significance level of $5\%$, ranging from $4.60\%$ to $6.30\%$.
Interestingly, in both regimes, it is for the largest observation window that we see the largest deviation from the significance level for the Gaussian test.
To investigate this a bit further, in Figure~\ref{fig:empirical-null-qq} we compare the empirical quantiles of the test statistic $Q(Y)$ with the corresponding quantiles of the $\chi^2_3$ distribution.
For instance, in the non-monotone regime, the empirical $95\%$ quantile is $7.75$ for $n=10$ and $8.26$ for $n=100$, whereas the corresponding quantile of the $\chi^2_3$ distribution is approximately $7.81$.

\begin{figure}[!ht]\centering
\includegraphics[width=.975\textwidth]{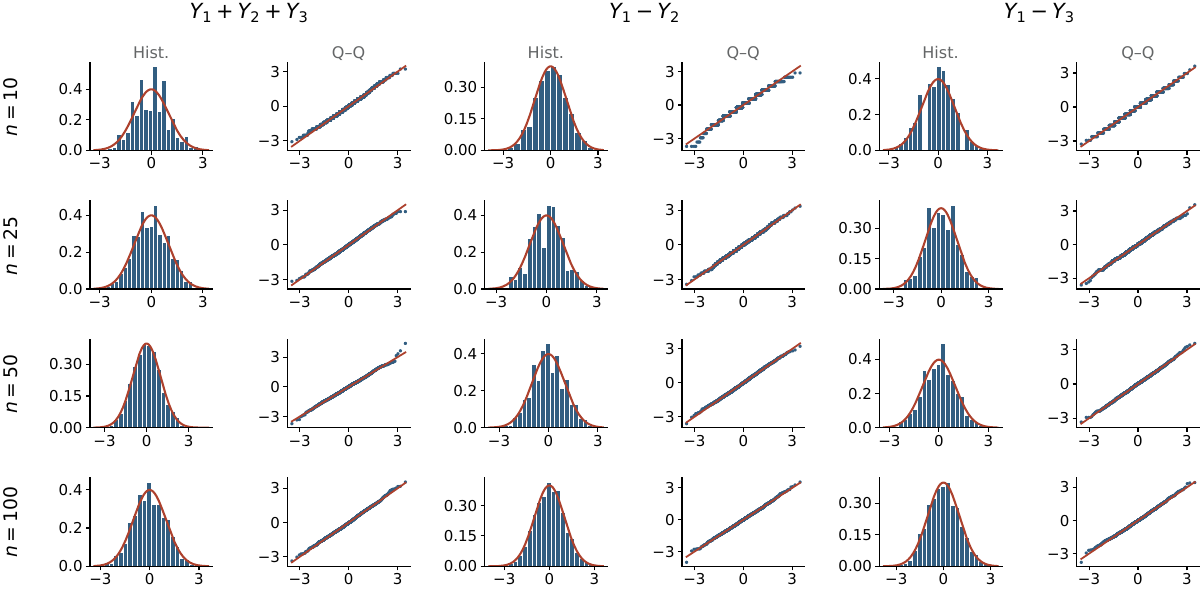}
\caption{Histograms and Normal Q--Q plots of the standardized statistics $Y_1+Y_2+Y_3$, $Y_1-Y_2$, and $Y_1-Y_3$ in the non-monotone regime. Each row is based on 2000 realizations.}
\label{fig:simulation-projections-new}
\end{figure}

We may also ask how well the individual entries of $Y$ and their linear combinations are approximated by a Normal distribution as the observation window grows.
For this, we consider the three entries $Y_1,Y_2,Y_3$ as well as the three statistics
$$
 Y_1+Y_2+Y_3,\qquad Y_1-Y_2,\qquad Y_1-Y_3.
$$
The first statistic gives equal weight to the number of persistent connected components across each of the three time intervals, whereas the latter two compare the number of persistent connected components in the first time interval with that of the second and third, respectively.
In Figure~\ref{fig:simulation-projections-new}, we display the histograms and Normal Q--Q plots of these three statistics after standardization in the non-monotone regime.

As expected, the discrete nature of the persistent Betti numbers is quite apparent in the Q--Q plots for $n=10$ but becomes less apparent as we increase $n$.
To quantify this, for each of the six statistics above, we compute the Kolmogorov distance between its empirical distribution and a Normal distribution with the corresponding sample mean and standard deviation.
In the non-monotone regime, the largest of these six distances decreases from $0.118$ for $n=10$ to $0.022$ for $n=100$.
Similarly, in the monotone regime, the largest distance decreases from $0.102$ to $0.023$.
Thus, even though we see an improvement in the Normal approximation of the individual statistics as $n$ increases, this does not necessarily mean that the rejection probabilities in Table~\ref{tab:empirical-synthetic-size} get successively closer to $5\%$.
Here, one should also keep in mind that with 2000 independent realizations and a rejection probability of $5\%$, the standard error of the estimated rejection probability is approximately $0.49$ percentage points, conditioned on the pilot and calibration samples.

\subsubsection*{Beyond the monotone percolation threshold}
\label{subsec:simulation-supercritical-new}
We now turn to the second question of whether we still see Gaussian behavior of the persistent Betti numbers when we increase the intensity of the Poisson process beyond the percolation threshold of the monotone model.
For this, we keep $T=1.5$ and the three time intervals in \eqref{eq:empirical-intervals} fixed, but increase the intensity $\lambda$ of the underlying Poisson process.

In order to determine which intensities to consider, recall that $R_X\ge 0.5$ for every grain.
Thus, in the monotone regime, the Boolean model at time $T$ contains the Boolean model obtained by replacing all radii by $0.5$ and retaining all grains that have arrived by time $T$.
Since $A_X\sim\operatorname{Uniform}(0,10)$, the intensity of the latter process of grain centers is $\lambda T/10$.
Hence, again using the numerical value of the critical reduced density $\eta_{\rm c}\simeq 1.12809$ for disks of equal radii reported by Mertens and Moore~\cite{MertensMoore2012}, we obtain that the critical intensity of the underlying Poisson process for this smaller Boolean model is approximately
$$
 \frac{\eta_{\rm c}}{(T/10)\pi(0.5)^2}\simeq 9.576.
$$
We therefore consider $\lambda\in\{9.6,10,11\}$.
Here, we emphasize that the above argument concerns percolation in the monotone regime at time $T$, and hence does not tell us whether the space-time intersection graph in the non-monotone regime percolates at these intensities.
For each of the three intensities, we generate 200 independent realizations in $W_{100}$ and again compute the statistic $Y$ in both regimes.

\begin{figure}[!ht]\centering
\includegraphics[width=.975\textwidth]{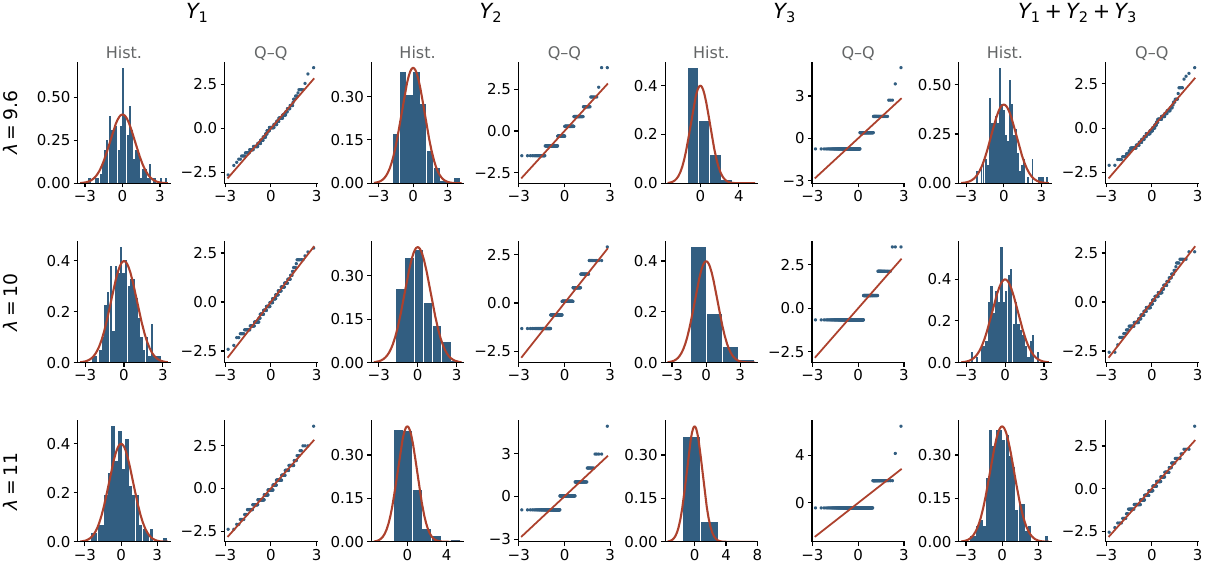}
\caption{Histograms and Normal Q--Q plots of the three entries of $Y$ and their sum after standardization in the non-monotone regime for $n=100$ and $\lambda\in\{9.6,10,11\}$.}
\label{fig:simulation-supercritical-new}
\end{figure}

From Figure~\ref{fig:simulation-supercritical-new}, we see that there is quite a substantial difference between the distributions of the three entries of $Y$.
For $\lambda=9.6$ and $\lambda=10$, the points in the Normal Q--Q plots for $Y_1$ and $Y_1+Y_2+Y_3$ lie quite close to the straight line, whereas the discrete nature of $Y_2$ and $Y_3$ is still quite apparent.
For instance, for $\lambda=9.6$, the number of persistent connected components across the first time interval $[0.2,0.6]$ ranges from 15 to 49, whereas across the last time interval $[1.0,1.4]$ we only observe between one and six such components.
To illustrate this, in Table~\ref{tab:simulation-supercritical-new} we report the average number of persistent connected components across $[1.0,1.4]$ as well as the number of realizations for which there is precisely one such component.
Already for $\lambda=9.6$, we have $Y_3=1$ in 109 out of the 200 realizations in the non-monotone regime, whereas in the monotone regime this is the case for 197 out of the 200 realizations.
Of course, we would hardly expect a good Gaussian approximation when $Y_3$ is typically one or two.
Still, for the same intensity and observation window, the approximation works quite well for $Y_1$.

\begin{table}[!ht]\centering\small
\caption{Sample mean of $Y_3$, number of realizations with $Y_3=1$ out of 200, and Kolmogorov distances to the fitted Normal distributions. In parentheses, we give half the largest empirical point mass.}
\label{tab:simulation-supercritical-new}
\setlength{\tabcolsep}{3pt}
\begin{tabular}{rrrcccc}\toprule
$\lambda$ & Mean & $Y_3=1$ & $Y_1$ & $Y_2$ & $Y_3$ & $Y_1+Y_2+Y_3$\\\midrule
\multicolumn{7}{l}{\emph{Monotone}}\\
9.6 & 1.015 & 197 & 0.0970 (0.0525) & 0.2496 (0.2150) & 0.5340 (0.4925) & 0.0830 (0.0500)\\
10 & 1.040 & 192 & 0.0765 (0.0550) & 0.2665 (0.2250) & 0.5407 (0.4800) & 0.0770 (0.0600)\\
11 & 1.015 & 197 & 0.0971 (0.0700) & 0.4511 (0.3800) & 0.5340 (0.4925) & 0.0954 (0.0750)\\
\midrule
\multicolumn{7}{l}{\emph{Non-monotone}}\\
9.6 & 1.655 & 109 & 0.0625 (0.0600) & 0.1404 (0.1125) & 0.3203 (0.2725) & 0.0757 (0.0475)\\
10 & 1.480 & 127 & 0.0653 (0.0450) & 0.1762 (0.1375) & 0.3838 (0.3175) & 0.0727 (0.0525)\\
11 & 1.185 & 166 & 0.0922 (0.0675) & 0.2433 (0.1900) & 0.4937 (0.4150) & 0.0767 (0.0525)\\
\bottomrule\end{tabular}
\end{table}

For the three entries of $Y$ and their sum, we again compute the Kolmogorov distance to a fitted Normal distribution. Here, one should keep in mind that at a jump of size $h$ of the empirical distribution function, the Kolmogorov distance to any continuous distribution is at least $h/2$, since the latter has the same limit on either side of the jump. For instance, for $\lambda=9.6$ in the non-monotone regime, the most frequent value of $Y_1$ occurs 24 times. Thus, the distance is at least $24/400=0.060$, compared to the observed $0.062$, see Table~\ref{tab:simulation-supercritical-new}.

We also compare these distances with those obtained for samples from a Normal distribution.
For this, we generate $19{,}999$ independent samples of 200 standard Normal random variables and compute the corresponding Kolmogorov distance for each sample, again estimating the mean and standard deviation from the sample in question.
For $Y_1$ in the non-monotone regime, increasing $\lambda$ from $9.6$ to $10$ changes the Monte Carlo $p$-value from $0.05555$ to $0.03645$, although the distance only increases from $0.062$ to $0.065$.
For the sum $Y_1+Y_2+Y_3$, we obtain $p$-values of $0.00735$ and $0.01145$ for $\lambda=9.6$ and $\lambda=10$, respectively.
Thus, crossing the $5\%$ level need not indicate much of a change in the quality of the approximation. Of course, the experiment at $n=100$ alone cannot settle whether we obtain a Gaussian limit at these intensities.

\FloatBarrier

\FloatBarrier
\subsubsection*{Power against spatial alternatives}
\label{subsec:simulation-power-new}
Finally, we wish to investigate which deviations from the CSR model we are able to detect using the statistic $Y$. In particular, can we distinguish a spatially random arrangement of the grain centers from one where the centers tend to cluster or are more regularly spaced?

In order to investigate this, we keep the distributions of the arrival times, lifetimes, and radii fixed and only change the spatial distribution of the grain centers.
For the clustered alternatives, we consider a Thomas process and a Mat\'ern cluster process, whereas for the more regularly spaced alternatives, we consider a Mat\'ern type-II hard-core process and a perturbed square lattice.
In all four cases, we choose the parameters such that the expected number of grain centers per unit area is one, as was the case for the CSR model before thinning by arrival time.
Furthermore, for each of the four alternatives, we consider two different degrees of clustering or repulsion. The precise choice of parameters is given in Appendix~\ref{app:empirical}. For each choice of $n$ and each of the spatial alternatives, we now generate 400 independent realizations and estimate the probability of rejecting the CSR model at a significance level of $5\%$.
Here, we use the same pilot and calibration samples from the CSR model as in the first simulation experiment for the choices of $n$ and lifetime regime.

\begin{figure}[!ht]
\centering
\definecolor{powerblue}{RGB}{50,94,129}
\definecolor{powerred}{RGB}{173,65,45}
% For each model we give the original Monte Carlo rejection proportions
% in the order non-monotone (two parameters), monotone (same order).
\newcommand{\powerpanel}[8]{%
  \begin{scope}[x=1.81pt,y=91pt]
    \node[font=\small] at (55,1.35) {#1};
    \ifnum#4=10
      \def\powerlevels{0/0,0.25/0.025,0.5/0.05,0.75/0.075,1/0.10}
      \def\levelheight{.5}
    \else
      \def\powerlevels{0/0,0.25/0.25,0.5/0.50,0.75/0.75,1/1}
      \def\levelheight{.05}
    \fi
    \draw[thin] (5,1.05)--(5,0)--(105,0);
    \foreach \yy/\ticktext in \powerlevels
      \draw[thin] (5,\yy)--(3.6,\yy) node[left] {$\ticktext$};
    \foreach \nn in {10,25,50,100}
      \draw[thin] (\nn,0)--(\nn,-.025) node[below] {$\nn$};
    \draw[powerlevel] (5,\levelheight)--(105,\levelheight);
    \node[inkA,right] at (30,1.17) {$#2$};
    \node[inkB,right] at (78,1.17) {$#3$};
    \draw[inkA,thick] (19,1.17)--(29,1.17);
    \draw[inkB,thick] (67,1.17)--(77,1.17);
    \fill[inkA] (24,1.17) circle[radius=1.65pt];
    \fill[inkB] (72,1.17) ++(-1.5pt,-1.5pt) rectangle ++(3pt,3pt);
    \begin{scope}[y={#4*91pt}]
      \draw[inkA,powerline] plot coordinates {#5};
      \draw[inkB,powerline] plot coordinates {#6};
      \draw[inkA,powerline,monopower] plot coordinates {#7};
      \draw[inkB,powerline,monopower,dash phase=4.4pt] plot coordinates {#8};
      \draw[inkB] plot[only marks,mark=square*,mark size=1.45pt] coordinates {#6};
      \draw[inkA] plot[only marks,mark=*,mark size=1.5pt] coordinates {#5};
      \draw[inkB] plot[only marks,mark=square*,mark size=2pt,
        mark options={fill=white,thick}] coordinates {#8};
      \draw[inkA] plot[only marks,mark=*,mark size=2pt,
        mark options={fill=white,thick}] coordinates {#7};
    \end{scope}
  \end{scope}%
}
\resizebox{.95\linewidth}{!}{%
\begin{tikzpicture}[x=1pt,y=1pt,font=\footnotesize,inner sep=1.6pt,
  inkA/.style={color=powerblue},inkB/.style={color=powerred},
  powerline/.style={line width=.95pt,line join=round},
  monopower/.style={dash pattern=on 3.9pt off 4.9pt},
  powerlevel/.style={densely dotted,black!75,line width=.65pt}]
  \begin{scope}[xshift=0pt,yshift=151pt,inkA/.style={color=powerred},inkB/.style={color=powerblue}]
    \powerpanel{Thomas}{\sigma=0.40}{\sigma=0.75}{1}
      {(10,0.0325) (25,0.12) (50,0.45) (100,0.9875)}
      {(10,0.04) (25,0.16) (50,0.655) (100,1.0)}
      {(10,0.0575) (25,0.465) (50,0.99) (100,1.0)}
      {(10,0.0675) (25,0.7275) (50,1.0) (100,1.0)}
  \end{scope}
  \begin{scope}[xshift=226pt,yshift=151pt]
    \powerpanel{Mat\'ern cluster}{R_c=0.80}{R_c=1.50}{1}
      {(10,0.0475) (25,0.1075) (50,0.5075) (100,0.9975)}
      {(10,0.0325) (25,0.14) (50,0.62) (100,1.0)}
      {(10,0.05) (25,0.42) (50,0.9925) (100,1.0)}
      {(10,0.0975) (25,0.67) (50,1.0) (100,1.0)}
  \end{scope}
  \begin{scope}[xshift=0pt,yshift=0pt]
    \powerpanel{Mat\'ern II}{h=0.30}{h=0.50}{10}
      {(10,0.0425) (25,0.045) (50,0.035) (100,0.0475)}
      {(10,0.06) (25,0.06) (50,0.0625) (100,0.0725)}
      {(10,0.055) (25,0.0525) (50,0.0375) (100,0.055)}
      {(10,0.055) (25,0.065) (50,0.0425) (100,0.06)}
  \end{scope}
  \begin{scope}[xshift=226pt,yshift=0pt]
    \powerpanel{Perturbed square lattice}{j=0.15}{j=0.55}{1}
      {(10,0.05) (25,0.065) (50,0.1375) (100,0.535)}
      {(10,0.06) (25,0.075) (50,0.0725) (100,0.16)}
      {(10,0.0675) (25,0.1725) (50,0.65) (100,1.0)}
      {(10,0.07) (25,0.115) (50,0.135) (100,0.33)}
  \end{scope}
  \node[rotate=90,font=\small] at (-27,121) {Rejection probability};
  \node[font=\small] at (213,-26) {Window parameter $n$};
  \draw[powerline] (47,-45)--(73,-45) node[right=2pt] {Non-monotone};
  \draw[powerline,monopower] (176,-45)--(202,-45) node[right=2pt] {Monotone};
  \draw[powerlevel] (285,-45)--(311,-45) node[black,right=2pt] {$5\%$ level};
\end{tikzpicture}%
}
\caption{Estimated power of the Monte Carlo test against the four spatial alternatives
as a function of $n$. The solid and dashed lines correspond to the non-monotone and
monotone regimes, respectively. Each point is based on 400 realizations.
Note the different scale on the vertical axis for the Mat\'ern type-II hard-core process.}
\label{fig:simulation-power}
\end{figure}
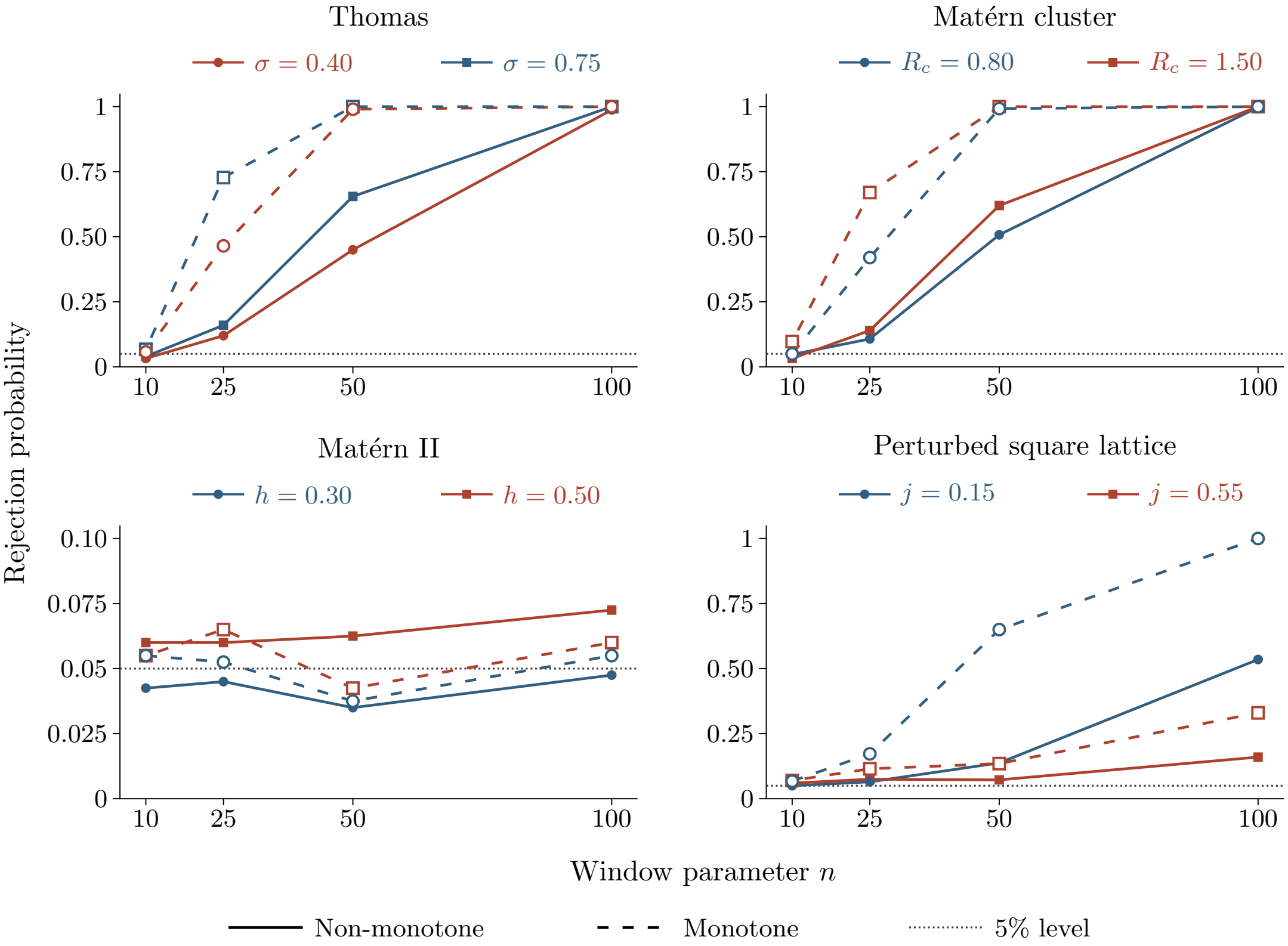

\FloatBarrier
From Figure~\ref{fig:simulation-power}, we see that for sufficiently large observation windows, the Monte Carlo test is quite successful in detecting clustering of the grain centers.
Indeed, for $n=100$ in the monotone regime, we reject the CSR model in all 400 realizations for both cluster processes and for both choices of parameters.
Similarly, in the non-monotone regime, for $n=100$ we reject the CSR model in 395 out of 400 realizations for the Thomas process with $\sigma=0.40$ and in 399 out of 400 realizations for the Mat\'ern cluster process with $R_c=0.80$. For the two remaining alternatives, however, we see quite a substantial difference in the power of the test.
For instance, for the perturbed square lattice with $j=0.15$ and $n=100$, we reject the CSR model in $100\%$ of the realizations in the monotone regime and in $53.5\%$ of the realizations in the non-monotone regime.
For the Mat\'ern type-II hard-core process with $h=0.50$, the corresponding rejection probabilities are only $6.0\%$ and $7.3\%$, respectively, which are quite close to the significance level of $5\%$.
Here, it is worth keeping in mind that, on average, only $15\%$ of the grains have arrived by time $T$, and hence much of the regularity in the original spatial arrangement of the centers may be lost when thinning by arrival time.
\FloatBarrier
\subsection{Black silicon data}
\label{sec:data_analysis}
We now turn to the analysis of the black silicon images.
Black silicon is a type of silicon where the surface has been modified in such a way that very little of the incident light is reflected, making it particularly interesting for applications in, e.g., solar cells.
One way of obtaining such a surface is through a process called maskless reactive ion etching (RIE), where fluorine ions, often from the reactant gas $\mathrm{SF}_6$, react with silicon to form volatile $\mathrm{SiF}_x$ compounds, while ions (typically sulfur, fluorine, and oxygen) are simultaneously accelerated toward the silicon surface, thereby physically removing silicon atoms.
Interestingly, while the chemical component of the etching is isotropic, the physical component is anisotropic.
The combination of these two processes, together with, e.g., the applied bias voltage, gas composition, chamber pressure, temperature, and etching time, determines the shape, size, and spatial arrangement of the resulting nanostructures.
We refer to Jansen et al.~\cite{Jansen1995BlackSilicon} for a more detailed description of this process.

\begin{figure}[!ht]\centering
\includegraphics[width=.60\textwidth]{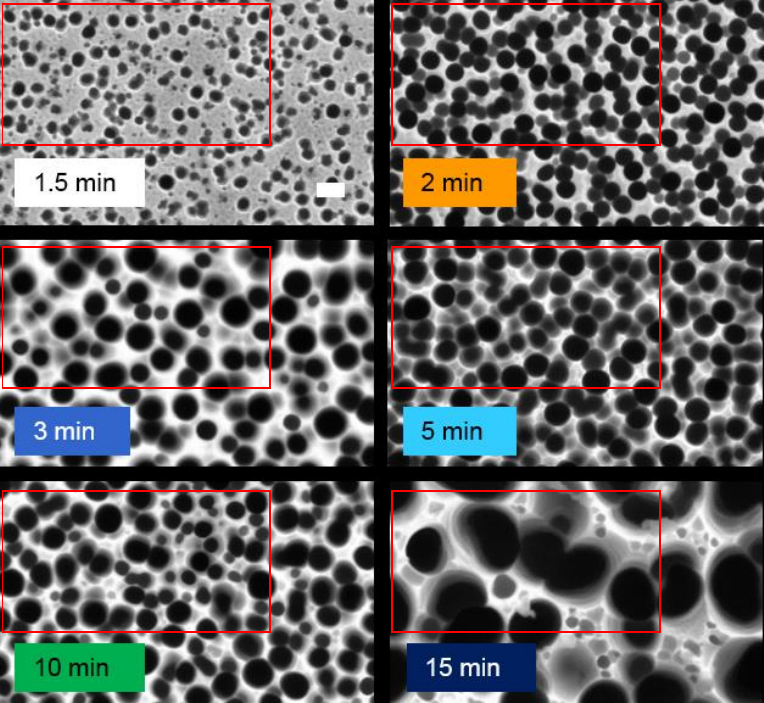}
\caption{SEM images of black silicon after $1.5$, $2$, $3$, $5$,
$10$, and $15$ minutes of etching. The red rectangles indicate
the regions used in the analysis. The white scale bar in the
top-left image corresponds to $200$ nm.
The images are adapted from Figure~1 in \cite{Iandolo2019BlackSilicon}
with permission from Wiley-VCH. The images have been cropped
and the red rectangles added for the present analysis.
Copyright \copyright~2018 Wiley-VCH.}
\label{fig:black-silicon-source}
\end{figure}

While much of the interest in black silicon has been in the properties of the resulting surface and its applications, we are here particularly interested in the formation and evolution of the individual structures on the surface.
For this, we consider six images from Iandolo et al.~\cite{Iandolo2019BlackSilicon} obtained using scanning electron microscopy (SEM) after $1.5$, $2$, $3$, $5$, $10$, and $15$ minutes of etching, respectively.
The six images are displayed in Figure~\ref{fig:black-silicon-source}, where the red rectangles indicate the regions used in the subsequent analysis.
These regions were chosen prior to carrying out any of the statistical tests, and each measures approximately $1.91\,\mu\mathrm m\times1.01\,\mu\mathrm m$, as estimated from the scale bar in the original figure.
Here, however, we are limited by the number and resolution of the available images.
In particular, since the six images are taken of six different silicon substrates, we cannot follow the formation and evolution of the individual structures from one image to the next.
It is therefore of interest to investigate to what extent we can describe their spatial arrangement using the Boolean model introduced in the present work.

In order to make use of the persistent Betti numbers in this setting, we therefore have to construct a filtration from each of the six images individually.
For this, we make use of the grayscale intensities of the images, the idea being that darker regions of the image enter the filtration before lighter regions.
We consider two different ways of constructing such a filtration and subsequently address the following two statistical questions.
\begin{enumerate}[label=(\roman*)]
    \item If we approximate the individual dark regions of the image by disks, is the spatial arrangement of these disks consistent with the CSR model or any of the four spatial alternatives considered in Section~\ref{sec:simulations}?
    \item If we instead work directly with the pixels of the image, can we distinguish the observed spatial arrangement of the block arrival times from a random permutation of these times?
\end{enumerate}

Before going into the details of the two approaches, we first describe how we assign arrival times in the two models.
For a pixel with center $v$, let $g(v)\in[0,1]$ denote its grayscale intensity, where $0$ corresponds to black and $1$ to white.
We partition each of the six regions into $m=110\cdot58=6380$ blocks of $2\times2$ pixels and, for each such block $z$, let
$$
 q_z=\min_{v\in z}g(v),\qquad
 \widehat F(q)=\frac{1}{m}\sum_z\mathbf{1}\{q_z\le q\},\qquad
 A_z=\widehat F(q_z) T.
$$
That is, we assign to each block the grayscale intensity of its darkest pixel and let the arrival time of the block be given by its empirical rank rescaled to the interval $[0,T]$, where we recall that $T=1.5$.
In particular, two blocks with the same minimum grayscale intensity are assigned the same arrival time.
The motivation for taking the minimum is that we wish to retain also the smaller dark regions of the image, although in doing so we may slightly enlarge these regions.
We emphasize that the time parameter $u\in[0,T]$ introduced in this way has no direct interpretation in terms of the physical etching time.
Throughout the following analysis, we work in the monotone regime, i.e., once a grain has arrived, it remains present for the remainder of the filtration.

As in Section~\ref{sec:simulations}, we are interested in the statistic $Y$ introduced in \eqref{eq:empirical-intervals}.
However, since we are now also interested in the number of loops formed on the silicon surface, we consider both $p=0$ and $p=1$, so that $Y=(Y^{(0)},Y^{(1)})$ is a six-dimensional statistic.
Furthermore, since the three time intervals in \eqref{eq:empirical-intervals} only cover part of the filtration, we also consider the ordinary Betti numbers at all arrival times.
More precisely, writing
$$
 B_p(u)=\dim H_p(\mathcal C_u),
$$
we let $V$ denote the vector consisting of the six entries of $Y$ together with the values of $B_0(u)$ and $B_1(u)$ for $u=0$, $u=T$, and all distinct arrival times of the grains in the model in question.
For each of the null models considered below, we first generate a pilot sample of 512 independent realizations and let $\widehat\mu_j$ and $\widehat\sigma_j$ denote the sample mean and standard deviation of the $j$-th entry of $V$, respectively.
We then consider the test statistic
$$
 D(V)=\max_j\frac{|V_j-\widehat\mu_j|}{\max(1,\widehat\sigma_j)}.
$$
Thus, we are interested in the largest standardized deviation from what we would expect to see under the null model, allowing for deviations in both the ordinary and persistent Betti numbers.
Here, we take the maximum of $1$ and $\widehat\sigma_j$ in the denominator to avoid having entries with very small sample variance dominate the test statistic.
In order to determine whether the observed value of $D(V)$ is sufficiently large to reject the null hypothesis, we generate a further $9999$ independent realizations under the null model and compute the Monte Carlo $p$-value
$$
 p_{\rm MC}=
 \frac{1+\sum_{b=1}^{9999}\mathbf{1}\{D(V^{(b)})\ge D(V_{\rm obs})\}}{10000}.
$$
In the following, we refer to this test as the \emph{global test}.
An advantage of computing the $p$-value in this way is that we automatically take into account the dependence between the different entries of $V$.
As before, the Monte Carlo test is conservative in the presence of ties, provided that the observed and simulated statistics are exchangeable under the null hypothesis.
Note also that the smallest $p$-value we can obtain with this choice of calibration sample is $0.0001$.
Finally, we also consider the quadratic test statistic $Q$ introduced in \eqref{eq:empirical-Q} in order to investigate how well the Gaussian approximation works for the six persistent Betti numbers in this setting.
For the images, we take the Monte Carlo test based on $D(V)$ as our primary test. For each statistic, we apply the Holm correction separately to the six CSR tests and the six pixel permutation tests. For comparison, we also consider all 30 disk tests together. The conditional models used here are outside the scope of our Poisson CLT.
\subsubsection*{Analysis using the disk model}
\begin{figure}[!ht]\centering
\includegraphics[width=.975\textwidth]{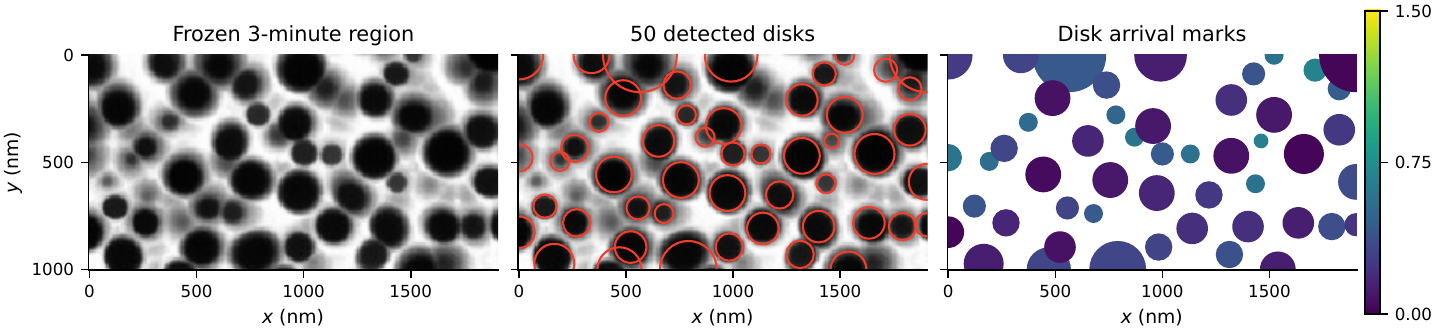}
\caption{The region of the image corresponding to 3 minutes of etching,
the 50 detected disks outlined in red at their estimated radii,
and the arrival times assigned to the disks.
The first two panels show a cropped image from Figure~1 in
\cite{Iandolo2019BlackSilicon}, adapted with permission from Wiley-VCH.
The red circles were added for the present analysis.
Copyright \copyright~2018 Wiley-VCH.}
\label{fig:black-silicon-disk-construction}
\end{figure}

We begin by approximating the dark regions of the images by disks.
For this, we use a scale-normalized Laplacian-of-Gaussian detector \cite{Lindeberg1998} to estimate the centers $x_i$ and radii $r_i$ of approximately circular dark regions, as described in Appendix~\ref{app:image-construction}.
Applying this procedure to the six images in Figure~\ref{fig:black-silicon-source}, we obtain $93$, $82$, $50$, $69$, $70$, and $26$ disks, respectively, in increasing order of etching time.
We assign to the $i$-th disk the arrival time $A_i=A_{z(i)}$ of the block $z(i)$ containing its center $x_i$.
Letting $W$ denote the rectangular region of the image under consideration, we thus obtain the following Boolean model
$$
 U_{\rm disk}(u)=\bigcup_{i:A_i\le u}\bigl(B(x_i,r_i)\cap W\bigr),
 \qquad 0\le u\le T.
$$
Since we are only interested in the number of connected components and loops, it suffices to construct the nerve complex up to dimension two.
For this, we check geometrically whether any two or three of the disks intersect inside $W$.
An illustration of the entire procedure for the image corresponding to 3 minutes of etching is given in Figure~\ref{fig:black-silicon-disk-construction}.

We now wish to investigate whether the spatial arrangement of the detected disks is consistent with the CSR model.
Here, however, there is a slight difference compared to the simulation experiment in Section~\ref{sec:simulations}.
Since we have already estimated the radii and assigned arrival times to the disks in each image, we condition on the observed number of disks $N$ and the collection of pairs $(r_i,A_i)$, $i\in\{1,\ldots,N\}$.

More precisely, under the CSR model, we generate $N$ independent uniformly distributed centers in $W$ and randomly assign the observed pairs $(r_i,A_i)$ to these centers.
Recall that this is precisely the distribution of the centers of a homogeneous Poisson process in $W$ conditional on having $N$ points in $W$.
Furthermore, by assigning the radius and arrival time jointly, we retain any dependence between the two marks present in the observed data.
In particular, we do not recompute the arrival time from the grayscale intensity at the newly generated center.

In addition to the CSR model, we again consider the Thomas process, the Mat\'ern cluster process, the Mat\'ern type-II hard-core process, and the perturbed square lattice.
As before, we condition on $N$ and randomly assign the pairs $(r_i,A_i)$ to the generated centers.
We refer to Appendix~\ref{app:image-references} for the conditioning procedure and the particular parameter values for which we test each model.

Here, it is worth keeping in mind that we test the spatial arrangement of the \emph{detected} disks. Indeed, if two centers are too close to one another, we discard one of the disks. Thus, for any two retained disks,
$$
\|x_i-x_j\|_2\ge 0.75\min(r_i,r_j)\ge 0.75r_{\min}\simeq 2.97\text{ pixels},
$$
where $r_{\min}=\min_{1\le i\le N}r_i=2.8\sqrt{2}$ pixels. Consider, e.g., the image corresponding to $1.5$ minutes of etching, where we detect $93$ disks. When generating $93$ centers under CSR, we find at least one pair closer than $0.75r_{\min}$ in $9896$ out of $9999$ realizations, see Table~\ref{tab:disk-separation}. No matter how we assign the radii, the detector would discard at least one of the two disks. Hence, some of the apparent regularity may well be due to the detection procedure itself.

\begin{figure}[!ht]\centering
\includegraphics[width=.975\textwidth]{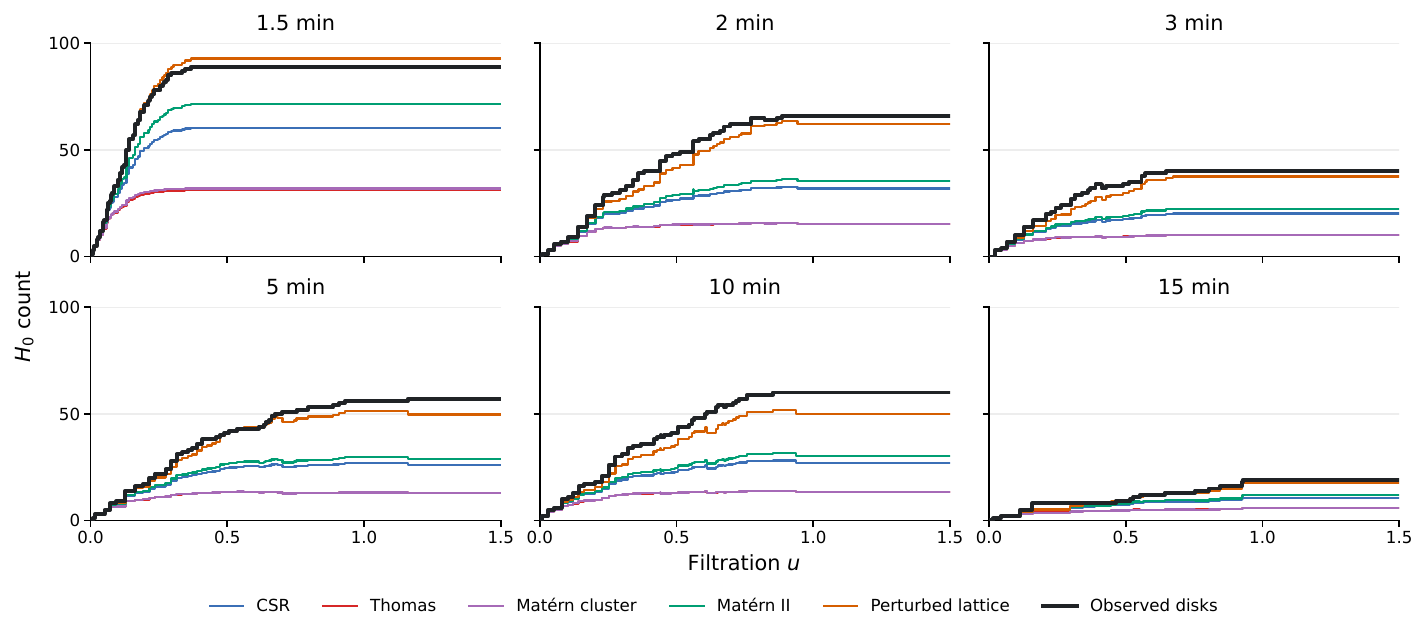}
\caption{Number of connected components as a function of $u$ for the six etching times. The black curves correspond to the observed disks, whereas the colored curves correspond to the average number of connected components under each of the five spatial models.}
\label{fig:black-silicon-H0}
\end{figure}

From Figure~\ref{fig:black-silicon-H0}, we see that the observed number of connected components differs quite substantially from what we would expect under the CSR model.
For instance, consider again the image corresponding to 3 minutes of etching.
Here, the 50 detected disks form 40 connected components at time $T$, whereas under the CSR model we obtain on average only $20.1$ connected components.
Similarly, for both the Thomas and Mat\'ern cluster processes, we obtain on average $10.0$ connected components, whereas for the Mat\'ern type-II hard-core process and the perturbed square lattice, the corresponding numbers are $22.4$ and $37.5$, respectively.
Thus, for this particular image, the detected disks appear to be considerably more separated than what we would expect under the CSR model, with the perturbed square lattice giving the closest agreement at time $T$.

Another observation from Figure~\ref{fig:black-silicon-H0} is that all six observed curves become constant well before time $T$.
Indeed, the arrival time of the last detected disk ranges from $0.368$ to $1.160$ across the six images.
For instance, for the image corresponding to 3 minutes of etching, we already have 40 connected components at $u=0.648$.
The last disk arrives at $u=0.674$ but intersects an existing component, leaving the count unchanged. Interestingly, for none of the six images do we observe a single loop at any point in the filtration, i.e., $B_1(u)=0$ for all $u\in[0,T]$.
Of course, we still include $B_1$ in the test statistic $D(V)$, since loops may very well be formed when we change the spatial arrangement of the disks.

\begin{table}[!ht]\centering\small
\caption{Monte Carlo $p$-values for the global test based on the statistic $D(V)$ for the disk and pixel models. The last column gives the corresponding $p$-values for the CSR model when restricting the analysis to a smaller observation window. In the order given below, we remove $10$, $26$, $28$, $26$, $28$, and $28$ pixels from each side of the images. All $p$-values are reported before applying the Holm correction.}
\label{tab:black-silicon-primary}
\begin{tabular}{rccc}\toprule
Etching time (min) & Disk CSR & Pixel permutation & Disk CSR (inner window)\\\midrule
1.5 & 0.0001 & 0.0001 & 0.0001\\
2 & 0.0001 & 0.0001 & 0.0001\\
3 & 0.0001 & 0.0001 & 0.0002\\
5 & 0.0001 & 0.0001 & 0.0005\\
10 & 0.0001 & 0.0001 & 0.0001\\
15 & 0.0004 & 0.0001 & 0.3181\\\bottomrule
\end{tabular}
\end{table}

From Table~\ref{tab:black-silicon-primary}, we see that we reject the CSR model for all six images at a significance level of $5\%$, with Monte Carlo $p$-values ranging from $0.0001$ to $0.0004$.
After applying the Holm correction to the six CSR tests based on $D(V)$, all six $p$-values equal $0.0006$. Even when correcting for all 30 disk tests, we reject CSR, both cluster processes, and the Mat\'ern type-II hard-core process for all six images.

For the perturbed square lattice, however, we obtain somewhat different results.
Indeed, for the images corresponding to 5 and 15 minutes of etching, we obtain $p$-values of $0.0667$ and $0.0761$, respectively, and hence we cannot reject the perturbed square lattice at a significance level of $5\%$.
After applying the Holm correction to all 30 tests, we cannot reject the perturbed square lattice for the images corresponding to 2 and 3 minutes of etching either.
We refer to Table~\ref{tab:black-silicon-global-pvalues} in Appendix~\ref{app:image-results} for the $p$-values corresponding to all five spatial models.
Interestingly, for all six images, the smallest distance between two detected centers is below the lower bound $0.6\sqrt{\vert W\vert/N}$ for the perturbed square lattice, see Table~\ref{tab:disk-separation}.

Finally, we repeat the CSR test in a smaller window, see Table~\ref{tab:black-silicon-primary}. We still generate the centers in $W$ and keep the parts of all simulated and detected disks falling inside the smaller window. Only for 15 minutes of etching does the conclusion change. Here, the $p$-value increases from $0.0004$ to $0.3181$, so we can no longer reject CSR. However, we also retain only $38.6\%$ of the original area, which may reduce the power of the test.

\FloatBarrier
\subsubsection*{Analysis using the pixel model}
A natural question arising from the above analysis is how much information we lose by approximating the dark regions of the images by disks.
For instance, is the fact that we do not observe a single loop in any of the six images a consequence of this approximation?
In order to investigate this, we now work directly with the grayscale intensities of the images.

Recall that we have already partitioned each image into $6380$ blocks of $2\times2$ pixels and assigned an arrival time $A_z$ to each such block $z$.
Letting $Q_z$ denote the closed square corresponding to the block $z$, we now consider the model
$$
 U_{\rm pix}(u)=\bigcup_{z:A_z\le u}Q_z,\qquad 0\le u\le T.
$$
We compute the persistent Betti numbers using the cubical complex consisting of the occupied squares and all their faces.
This corresponds to the $T$-construction in \cite{BleileEtAl2022}, with each $2\times2$ block playing the role of a pixel.
In particular, two occupied squares are connected whether they share an edge or only a corner.

\begin{figure}[!ht]\centering
\includegraphics[width=.85\textwidth]{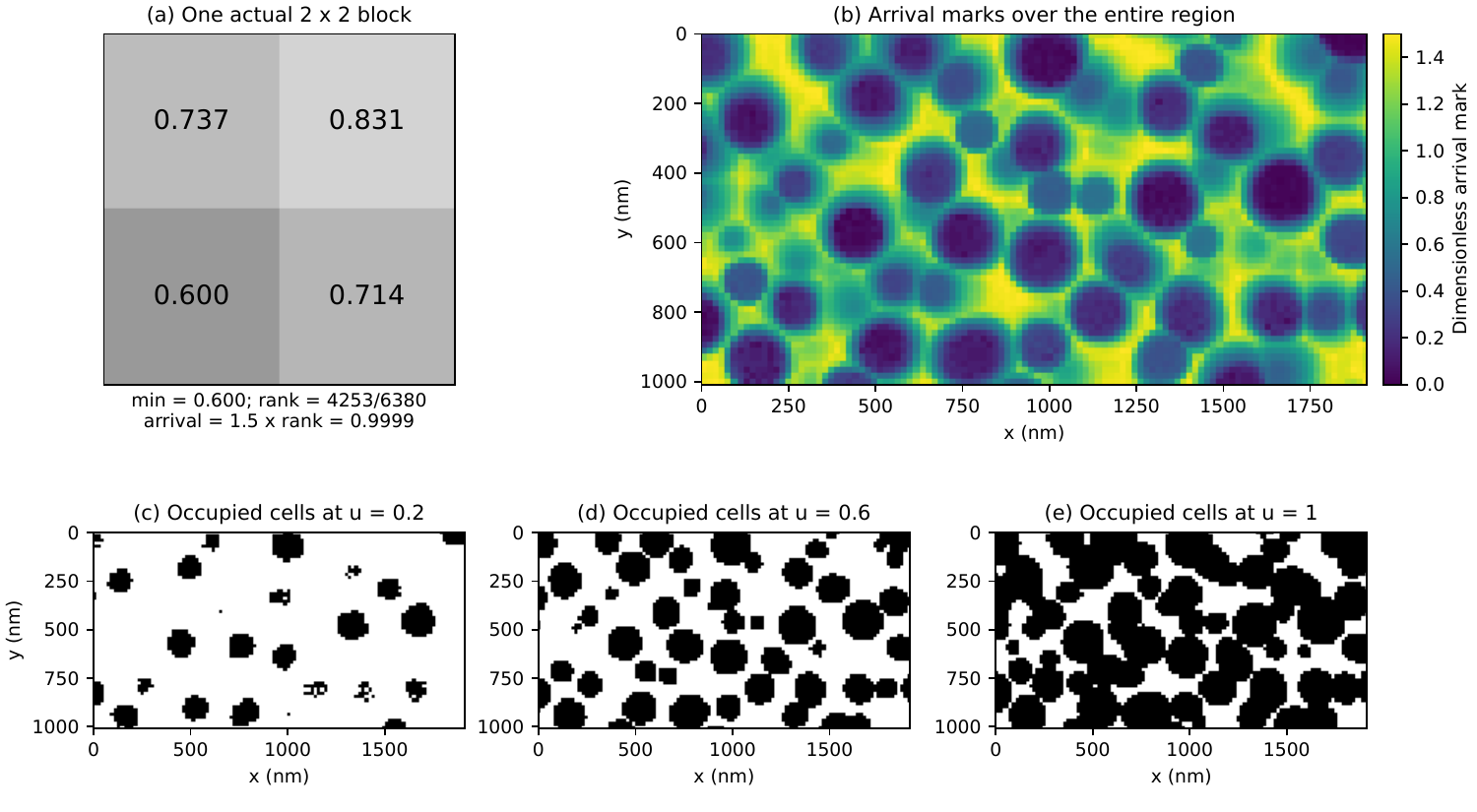}
\caption{Construction of the pixel model. In (a), we illustrate how the minimum grayscale intensity and its empirical rank determine the arrival time of the $2\times2$ block shown. In (b), we display the arrival times of all blocks and in (c)--(e), the occupied sets at three different values of $u$, with black indicating occupied blocks.}
\label{fig:black-silicon-pixel-arrivals}
\end{figure}

In this setting, the zeroth Betti number counts the number of connected dark regions of the image, whereas the first Betti number counts the number of holes enclosed by these regions.
Here, one should be a bit careful with the interpretation of a hole, since a dark pit on the physical silicon surface may itself give rise to a connected component of the occupied set.
Furthermore, since every block has arrived by time $T$, we necessarily have $B_0(T)=1$ and $B_1(T)=0$ for all six images.
An illustration of the resulting filtration is given in Figure~\ref{fig:black-silicon-pixel-arrivals}.

\begin{figure}[!ht]\centering
\includegraphics[width=.95\textwidth]{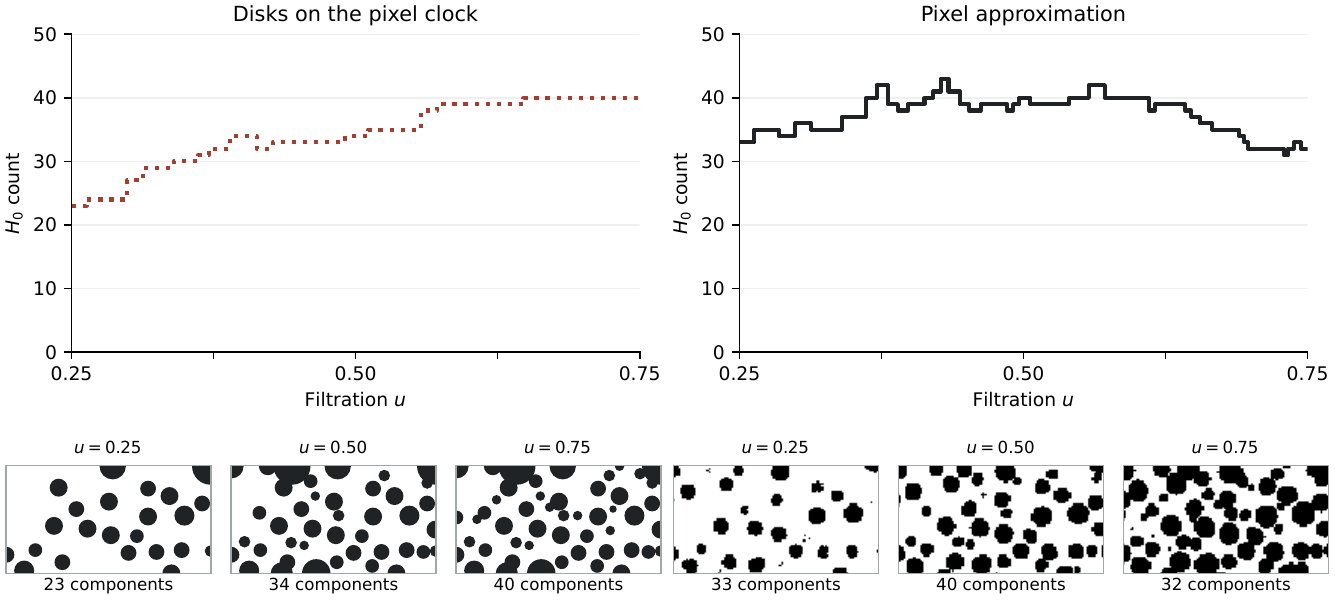}
\caption{Number of connected components in the disk model (dotted curve) and the pixel model (solid curve) for the image corresponding to 3 minutes of etching. Below, we display the occupied sets for $u=0.25$, $0.50$, and $0.75$.}
\label{fig:black-silicon-three-min-compare}
\end{figure}

Even though we use the same arrival times for the underlying blocks in the two models, the resulting filtrations may be quite different.
To illustrate this, in Figure~\ref{fig:black-silicon-three-min-compare} we consider again the image corresponding to 3 minutes of etching.
At $u=0.25$, we have 23 connected components in the disk model and 33 in the pixel model.
By $u=0.50$, 41 of the 50 disks have arrived, and the corresponding numbers are 34 and 40, respectively.
Interestingly, when increasing $u$ to $0.75$, the number of connected components increases to 40 in the disk model, whereas it decreases to 32 in the pixel model.
Indeed, even after the last disk has arrived, we may still add blocks in the pixel model which join several connected components together.

If we instead consider the number of connected components persisting across $[0.25,0.75]$, we obtain quite similar results for the two models.
Indeed, of the 40 connected components in the disk model at $u=0.75$, 23 contain a component already present at $u=0.25$.
For the pixel model, this is the case for 21 of the 32 connected components.

We now wish to investigate whether the spatial arrangement of the block arrival times in the images can be distinguished from a random permutation of these times.
Since the centers of the blocks are fixed on a regular grid, it is no longer natural to consider the CSR model for the spatial locations of the grains.
Instead, under the null hypothesis, we randomly permute the observed arrival times among the $6380$ blocks of the image.
An advantage of doing this is that for every $u\in[0,T]$, the area of the occupied set is precisely the same for the observed image and for each of the simulated images.
Thus, any difference in the Betti numbers must arise from the spatial arrangement of the occupied blocks.

\begin{figure}[!ht]\centering
\makebox[.975\textwidth][s]{%
\includegraphics[width=.477\textwidth]{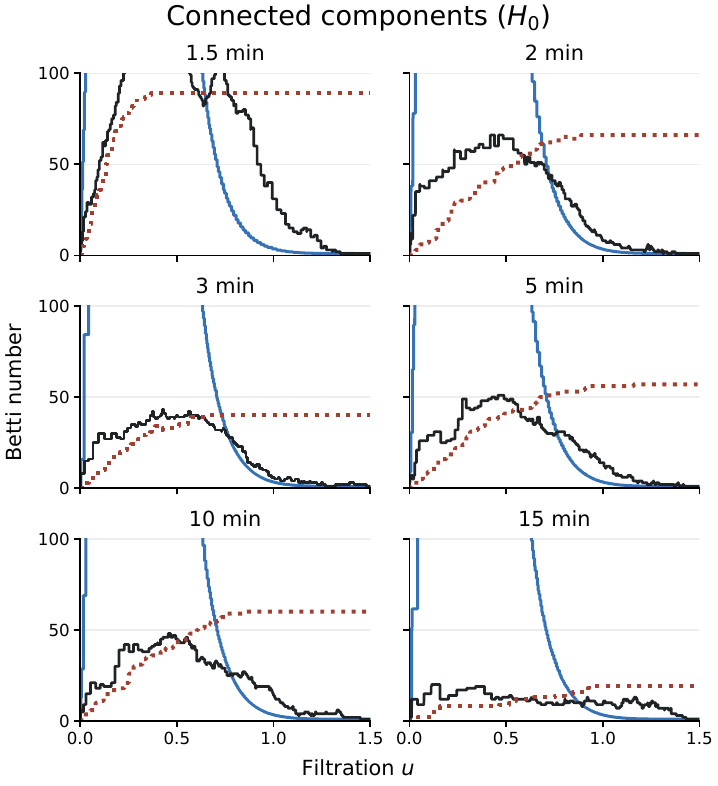}\hfill
\includegraphics[width=.477\textwidth]{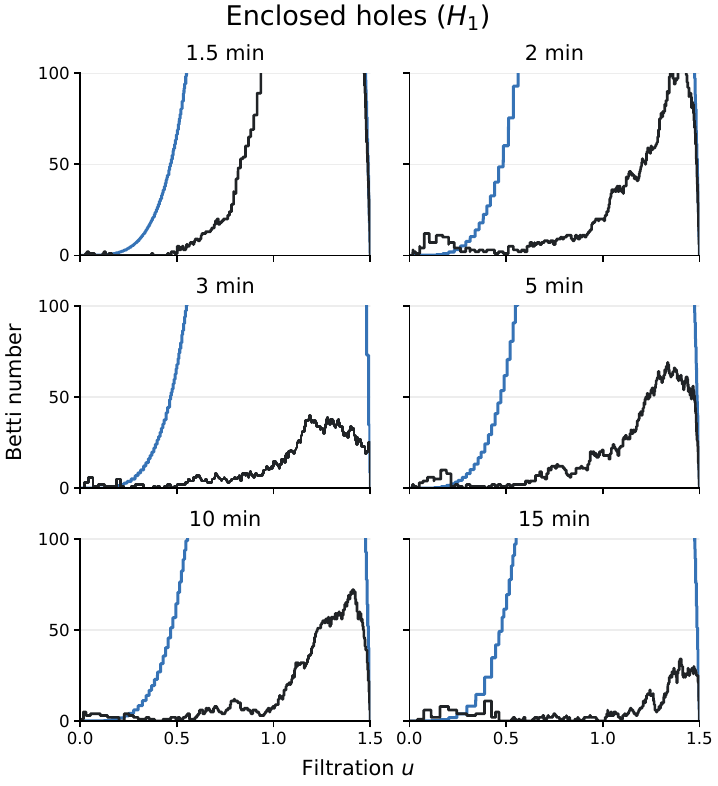}}
\par\vspace{2pt}
\includegraphics[width=.70\textwidth]{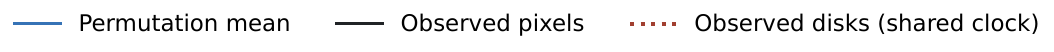}
\caption{Observed number of connected components (left) and loops (right) in the pixel model together with the corresponding average numbers obtained by randomly permuting the arrival times. For comparison, the dotted curves on the left give the observed number of connected components in the disk model. For ease of visualization, we only display Betti numbers up to 100.}
\label{fig:black-silicon-pixel-curves}
\end{figure}

From Figure~\ref{fig:black-silicon-pixel-curves}, we see that there is quite a substantial difference between the observed Betti numbers and those obtained by randomly permuting the arrival times.
Furthermore, we now observe loops in all six images.
For instance, for the image corresponding to 3 minutes of etching, the largest values of $B_0(u)$ and $B_1(u)$ over the entire filtration are 43 and 40, respectively.
For comparison, the corresponding maxima of the average Betti curves obtained by randomly permuting the arrival times are approximately 483 and 774, respectively.
Indeed, by randomly permuting the arrival times, we obtain a large number of small isolated regions in the earlier stages of the filtration, whereas later on we obtain a large number of small holes enclosed by the occupied blocks.
For ease of visualization, we have restricted the vertical axes in Figure~\ref{fig:black-silicon-pixel-curves} to 100, although we use the entire curves in the computation of the test statistic $D(V)$.
In view of the above observations, it is perhaps not too surprising that we obtain a Monte Carlo $p$-value of $0.0001$ for each of the six images, as seen in Table~\ref{tab:black-silicon-primary}.
After applying the Holm correction to the six pixel permutation tests based on $D(V)$, the corresponding $p$-values are all $0.0006$.
Thus, for all six images, we reject the hypothesis that the arrival times are exchangeable over the pixel grid.
Repeating the analysis in the smaller rectangles, we again obtain an unadjusted $p$-value of $0.0001$ for each image. Here, we first permute the arrival times over the entire grid and then restrict ourselves to the smaller rectangle.
Finally, one might wonder whether the choice of blocks of $2\times2$ pixels affects the results.
Repeating the analysis with blocks of $4\times4$ pixels and recomputing the minimum grayscale intensities and their empirical ranks, we again obtain a $p$-value of $0.0001$ for each image.

\FloatBarrier
\subsubsection*{Accuracy of the Gaussian approximation}
We now return to one of the main questions of the simulation study in Section~\ref{sec:simulations}, namely how well the Gaussian approximation works when using the persistent Betti numbers for statistical inference.
For this, we again consider the quadratic test statistic $Q$ in \eqref{eq:empirical-Q}, where $Y=(Y^{(0)},Y^{(1)})$ now consists of the three persistent component counts and the three persistent loop counts.
Thus, we leave out the ordinary Betti curves entering into the computation of $D(V)$.

As in Section~\ref{sec:setup}, we let $r$ denote the number of retained eigenvalues of the estimated covariance matrix $\widehat\Sigma$ and compute the Gaussian $p$-value
$$
 p_{\rm G}= P(\chi^2_r\ge Q(Y_{\rm obs})),
$$
whereas the Monte Carlo $p$-value $p_{\rm MC}^{Q}$ is computed according to \eqref{eq:empirical-pmc} with $B=9999$.
Here, the use of the pseudoinverse of $\widehat\Sigma$ becomes particularly relevant, since for some of the images the estimated covariance matrix does not have full rank.
For instance, for the image corresponding to $1.5$ minutes of etching, we only retain four of the six eigenvalues under the CSR model.
In order to estimate the rejection probabilities under the null hypothesis at a significance level of $5\%$, we generate a further 1000 independent realizations under each spatial model for each image.
We use the same pilot and calibration samples as before, again conditioning on the number of disks and the pairs $(r_i,A_i)$ for the disk models and on the collection of arrival times for the pixel model.
For the CSR model, the estimated rejection probabilities range from $5.9\%$ to $14.8\%$ for the Gaussian test and from $4.5\%$ to $6.7\%$ for the Monte Carlo test.
For $1.5$ minutes of etching, the Gaussian test rejects in 148 out of 1000 realizations, including all 117 realizations with a loop persisting across $[0.2,0.6]$. Repeating the test with only $Y^{(0)}$ and the same pilot and evaluation samples, we obtain 58 rejections.
For the pixel model, on the other hand, the estimated rejection probabilities range from $4.1\%$ to $6.0\%$ for the Gaussian test and from $3.9\%$ to $6.0\%$ for the Monte Carlo test, both quite close to the chosen significance level of $5\%$.
We refer to Tables~\ref{tab:black-silicon-gaussian-mc} and~\ref{tab:black-silicon-pixel-gaussian-mc} in Appendix~\ref{app:image-results} for the estimated rejection probabilities for each image.

To see how sensitive the Gaussian test is to the choice of pilot, we consider 20 pilot samples of size 512 for each image under disk CSR and pixel permutation. In addition to the original pilot, we use 19 disjoint samples from the first $19\cdot512=9728$ calibration realizations. For each pilot, we estimate $\widehat\mu$, $\widehat\Sigma$, and $r$ anew, keeping the 1000 evaluation realizations fixed.

For the disks corresponding to $1.5$ minutes of etching, the estimated rejection probability ranges from $6.1\%$ to $21.2\%$, although $r=4$ throughout. For the pixels corresponding to 15 minutes of etching, it ranges from $4.0\%$ to $8.2\%$. Interestingly, $Y^{(0)}_3=1$ in $9985$ of the $9999$ permutations. In nine of the 20 pilots, this count is constant, and hence we retain only five eigenvalues instead of six. We refer to Table~\ref{tab:pilot-sensitivity} in Appendix~\ref{app:image-results} for the results for all six images.

We may now ask whether we arrive at the same conclusions for the observed images when using the quadratic test statistic $Q$ as when using the global test statistic $D(V)$.
For the disks, the Monte Carlo $p$-values based on $Q$ range from $0.0017$ to $0.0309$ under CSR. After applying the Holm correction to the six CSR tests, we reject CSR for all six images. When correcting for all 30 disk tests, we only reject CSR for $1.5$ minutes of etching, whereas for $D(V)$ we reject it for all six images in either case.

Even for the same statistic $Q$, the Gaussian and Monte Carlo $p$-values may differ considerably.
For instance, for the image corresponding to 10 minutes of etching, we obtain
$$
 p_{\rm G}\simeq 3.2\times10^{-16},\qquad
 p_{\rm MC}^{Q}=0.0153,
$$
even though we use precisely the same observed value of $Q$ in both cases.
In view of the estimated rejection probabilities under the CSR model, we would therefore be somewhat careful in drawing conclusions based on the magnitude of the Gaussian $p$-values.
Furthermore, even if the estimated rejection probability is close to $5\%$, this alone tells us very little about how well we approximate considerably smaller tail probabilities.
For the six pixel permutation tests based on $Q$, the Monte Carlo $p$-values all equal $0.0001$ before and $0.0006$ after the Holm correction.
We refer to Table~\ref{tab:black-silicon-joint-pvalues} in Appendix~\ref{app:image-results} for the Gaussian and Monte Carlo $p$-values for all spatial models considered above.

\FloatBarrier

\subsection{Conclusion}
\label{sec:empirical-conclusion}

We conclude the empirical analysis by returning to the statistical questions posed at the beginning of Sections~\ref{sec:simulations} and \ref{sec:data_analysis}.

First, for the CSR model considered in the simulation study, we see that the Gaussian test is reasonably well calibrated even for small windows. Indeed, for a significance level of $5\%$, the estimated rejection probabilities of the Gaussian test range from $4.60\%$ to $6.30\%$ across all four observation windows and both lifetime regimes. Furthermore, as we increase the size of the observation window, we see a considerable improvement in the Normal approximation of the persistent Betti numbers in both regimes as well. 

Secondly, when increasing the intensity of the Poisson process beyond the percolation threshold of the monotone model, the answer depends quite substantially on which persistent Betti numbers we consider. Indeed, for $\lambda=9.6$ and $\lambda=10$, the Kolmogorov distances for $Y_1$ in the non-monotone regime are only $0.062$ and $0.065$, respectively, whereas for $[1.0,1.4]$ we often observe only a single persistent connected component. It would therefore be interesting to investigate whether we would see Gaussian behavior for the latter statistic by increasing the observation window further.

Thirdly, we see that already by considering three persistent Betti numbers, we are quite successful in distinguishing the CSR model from both cluster processes and the sufficiently regular perturbed square lattice, whereas we have considerably more difficulty detecting the repulsion in the Mat\'ern type-II hard-core process. Furthermore, while introducing finite lifetimes appears to have little effect on the quality of the Gaussian approximation in the first simulation experiment, it may have quite a substantial effect on the power of the test. For instance, for the perturbed square lattice with $j=0.15$ and $n=100$, the estimated power of the Monte Carlo test decreases from $100\%$ to $53.5\%$. 

Turning to the black silicon images, we summarize some of the main findings of Section~\ref{sec:data_analysis} in Table~\ref{tab:black-silicon-overview}. Recall that for the disk model, we are interested in the spatial arrangement of the detected disks, whereas for the pixel model we are interested in the spatial arrangement of the grayscale intensities themselves.

\begin{table}[!ht]\centering\small
\caption{Overview of the results for the six black silicon images. Here, $N$ denotes the number of detected disks and $p_{\rm lattice}$ the unadjusted Monte Carlo $p$-value of the global test for the perturbed square lattice. The fourth column gives the number of spatial models rejected out of the five considered for the disks after applying the Holm correction to all 30 tests. The last two columns give the estimated rejection percentages of the Gaussian test under the disk CSR and pixel permutation models at a significance level of $5\%$.}
\label{tab:black-silicon-overview}
\begin{tabular}{r r c c rr}
\toprule
& & & & \multicolumn{2}{c}{Gaussian test (\%)}\\
\cmidrule(lr){5-6}
Etching time (min) & $N$ & $p_{\rm lattice}$ & Models rejected & Disk & Pixel\\
\midrule
1.5 & 93 & 0.0001 & 5/5 & 14.8 & 5.0\\
2   & 82 & 0.0131 & 4/5 & 5.9  & 4.3\\
3   & 50 & 0.0283 & 4/5 & 6.7  & 5.7\\
5   & 69 & 0.0667 & 4/5 & 8.2  & 6.0\\
10  & 70 & 0.0019 & 5/5 & 7.4  & 4.1\\
15  & 26 & 0.0761 & 4/5 & 10.7 & 5.3\\
\bottomrule
\end{tabular}
\end{table}

For the detected disks, we reject CSR, both cluster processes, and the Mat\'ern type-II hard-core process for all six images using $D(V)$. After applying the Holm correction to all 30 disk tests, the perturbed square lattice gives the fewest rejections, namely two. However, in all six images, we observe centers closer to one another than the lattice allows, and the detection procedure itself affects the spacing of the centers.

Interestingly, the image corresponding to $1.5$ minutes of etching stands out in several respects. Here, we detect the largest number of disks, reject all five spatial models, and obtain the highest Gaussian rejection rate under CSR with the original pilot. For the image corresponding to 10 minutes of etching, we likewise reject all five models, whereas for 15 minutes of etching, we can no longer reject even the CSR model when restricting the analysis to the smaller observation window. Thus, although we observe differences between the six images, there is no clear trend as etching time increases.

As for which of the two approaches appears most promising, an advantage of the disk model is that we obtain a natural interpretation of the individual grains and can directly compare their spatial arrangement with that of a number of well-established spatial point processes. On the other hand, the disk approximation misses the loops in the pixel filtrations. Indeed, while we do not observe a single loop in any of the six disk filtrations, we observe both connected components and loops in all six pixel filtrations. Furthermore, for the pixel model, our conclusions remain unchanged when varying the observation window and the resolution of the grid. Thus, for describing the topology of the silicon surface as represented in the images, the pixel model appears to be the preferred of the two approaches.

Finally, with the original pilots, the Gaussian test is better calibrated at the $5\%$ level for the pixels than for the disks. As seen for 15 minutes of etching, this may well be the case even when an individual count is almost constant. In view of Table~\ref{tab:pilot-sensitivity}, we give greater weight to the Monte Carlo tests for both models.

A natural next step would be to consider several independently obtained images for each etching duration, allowing us to compare the variation in the persistent Betti numbers between etching times with that observed for a fixed etching time. Furthermore, if one were able to obtain a sequence of images of the same region throughout the etching process, we could construct a filtration based on the actual appearance and evolution of the individual structures and investigate whether the monotone or non-monotone Boolean model provides a reasonable description of this evolution.

\FloatBarrier
\section*{Declaration of AI use}
The original idea for this paper dates back roughly one and a half years, and active work
on the paper began roughly a year ago.

In the initial phase, several computations were carried out without AI assistance.
This included the main approach of verifying the conditions of Theorem~\ref{thm:davydos} through
Propositions~\ref{prop:clt_finite_dim} to~\ref{prop:cumulant-bound} as well as relying on the eighth moment--cumulant identity.

In the intermediate phase, ChatGPT (GPT-6) was used to draft preliminary versions
of several of the lemmas in Section~\ref{sec:auxiliary_results} which support the main approach. In particular,
Lemma~\ref{lem:pi-perturb-moment} and its subsequent use in the exposition of the proof of Proposition~\ref{prop:clt_finite_dim} are
credited to ChatGPT (GPT-6). The same applies to proving Lemma~\ref{lem:comp_size_bound} by first proving
the intermediate step in \eqref{eq:local_component_bound}. All preliminary drafts have been carefully reviewed and
revised by the authors to suit the overall structure, style, and story of the paper.

In the data analysis phase, ChatGPT (GPT-6) was used to assist with tasks such
as generating code for simulations as well as creating tables and visualizations, which
have been carefully reviewed by the authors. The statistical questions addressed and the
conclusions drawn have all been the work of the authors alone.

During the final phase, ChatGPT (GPT-6) was used to assist with various aspects of
the paper, including identifying relevant literature, suggesting smaller improvements to
proofs, and providing language editing.

\section*{Acknowledgments}
RSD and CH gratefully acknowledge the Aarhus Institute of Advanced Studies (AIAS),
where they were Associate Fellows when this project was initiated.

%%%%%%%%%%%%%%%%%%%%%%%%%

%\newpage
%\input{krbound}

\appendix
\section{Supplementary material for the empirical analysis}
\label{app:empirical}

\subsection*{Spatial alternatives and additional simulation results}
\label{app:synthetic-design}
We first give the precise choice of parameters for the four spatial alternatives considered in Section~\ref{sec:simulations}.
Recall that in all four cases, the expected number of centers per unit area is one before thinning by arrival time.

For both the Thomas and Mat\'ern cluster processes, we generate the parent points according to a homogeneous Poisson process of intensity $1/6$ and let each parent have an independent Poisson number of offspring with mean six.
For the Thomas process, the displacement of each offspring from its parent is distributed according to $N_2(0,\sigma^2 I_2)$, whereas for the Mat\'ern cluster process it is uniformly distributed in $B(0,R_c)$.
In order to account for offspring in $W_n$ whose parents lie outside $W_n$, we extend the window in which we generate the parents by $6\sigma$ and $R_c$, respectively.

For the Mat\'ern type-II hard-core process, we first generate a homogeneous Poisson process of intensity $-\log(1-\pi h^2)/(\pi h^2)$ in $W_n$ extended by $h$ in each direction.
We assign to each point an independent mark uniformly distributed on $[0,1]$ and retain a point in $W_n$ if it has the smallest mark among all points within distance $h$.

Finally, for the perturbed square lattice, we draw $N\sim\operatorname{Poisson}(|W_n|)$.
For $N>0$, we put $k=\lceil\sqrt N\rceil$ and partition $W_n$ into $k^2$ squares of side length $\ell=2n/k$.
We choose $N$ of these squares uniformly without replacement and independently displace each coordinate of their centers by an amount uniformly distributed on $[-j\ell/2,j\ell/2]$.

For the rejection probabilities under the CSR model, we refer to Table~\ref{tab:empirical-synthetic-size} in Section~\ref{sec:simulations}.

\begin{table}[!ht]\centering\small
\caption{Estimated power of the two CSR tests at a significance level of $5\%$, based on 400 realizations for each choice of parameters. In each entry, we give the power of the Gaussian test followed by that of the Monte Carlo test.}
\label{tab:empirical-supp-power}
\setlength{\tabcolsep}{3pt}
\begin{tabular}{llcccc}\toprule
Model & Parameter & $n=10$ & $n=25$ & $n=50$ & $n=100$\\\midrule
\multicolumn{6}{l}{\emph{Monotone}}\\
Thomas & $\sigma=0.75$ & 0.060 / 0.068 & 0.720 / 0.728 & 1.000 / 1.000 & 1.000 / 1.000 \\
Thomas & $\sigma=0.40$ & 0.053 / 0.058 & 0.463 / 0.465 & 0.993 / 0.990 & 1.000 / 1.000 \\
Mat\'ern cluster & $R_c=1.50$ & 0.090 / 0.098 & 0.665 / 0.670 & 1.000 / 1.000 & 1.000 / 1.000 \\
Mat\'ern cluster & $R_c=0.80$ & 0.048 / 0.050 & 0.420 / 0.420 & 0.995 / 0.993 & 1.000 / 1.000 \\
Mat\'ern II & $h=0.30$ & 0.050 / 0.055 & 0.050 / 0.053 & 0.043 / 0.038 & 0.065 / 0.055 \\
Mat\'ern II & $h=0.50$ & 0.050 / 0.055 & 0.065 / 0.065 & 0.050 / 0.043 & 0.085 / 0.060 \\
Lattice & $j=0.55$ & 0.068 / 0.070 & 0.110 / 0.115 & 0.160 / 0.135 & 0.380 / 0.330 \\
Lattice & $j=0.15$ & 0.063 / 0.068 & 0.170 / 0.173 & 0.670 / 0.650 & 1.000 / 1.000 \\
\midrule
\multicolumn{6}{l}{\emph{Non-monotone}}\\
Thomas & $\sigma=0.75$ & 0.043 / 0.040 & 0.148 / 0.160 & 0.710 / 0.655 & 1.000 / 1.000 \\
Thomas & $\sigma=0.40$ & 0.033 / 0.033 & 0.108 / 0.120 & 0.483 / 0.450 & 0.990 / 0.988 \\
Mat\'ern cluster & $R_c=1.50$ & 0.038 / 0.033 & 0.135 / 0.140 & 0.650 / 0.620 & 1.000 / 1.000 \\
Mat\'ern cluster & $R_c=0.80$ & 0.050 / 0.048 & 0.100 / 0.108 & 0.535 / 0.508 & 0.998 / 0.998 \\
Mat\'ern II & $h=0.30$ & 0.045 / 0.043 & 0.043 / 0.045 & 0.048 / 0.035 & 0.068 / 0.048 \\
Mat\'ern II & $h=0.50$ & 0.060 / 0.060 & 0.055 / 0.060 & 0.068 / 0.063 & 0.083 / 0.073 \\
Lattice & $j=0.55$ & 0.060 / 0.060 & 0.073 / 0.075 & 0.093 / 0.073 & 0.180 / 0.160 \\
Lattice & $j=0.15$ & 0.053 / 0.050 & 0.058 / 0.065 & 0.168 / 0.138 & 0.585 / 0.535 \\
\bottomrule\end{tabular}
\end{table}

\begin{table}[!ht]\centering\small
\caption{Estimated variances of the three entries of $Y^{(0)}$ divided by $|W_n|$ and the largest Kolmogorov distance to a fitted Normal distribution among the six statistics considered in Section~\ref{sec:simulations}. For each $n$ and regime, we use 2000 realizations under the CSR model.}
\label{tab:empirical-supp-variance}
\begin{tabular}{lrrrrr}\toprule
Regime &$n$&$Y_1$&$Y_2$&$Y_3$&Max.\ distance\\\midrule
Monotone & 10 & 0.0136 & 0.0202 & 0.0223 & 0.102 \\
 & 25 & 0.0125 & 0.0180 & 0.0213 & 0.045 \\
 & 50 & 0.0126 & 0.0174 & 0.0198 & 0.033 \\
 & 100 & 0.0128 & 0.0187 & 0.0211 & 0.023 \\
Non-monotone & 10 & 0.0100 & 0.0164 & 0.0171 & 0.118 \\
 & 25 & 0.0092 & 0.0154 & 0.0175 & 0.056 \\
 & 50 & 0.0094 & 0.0154 & 0.0167 & 0.031 \\
 & 100 & 0.0101 & 0.0159 & 0.0166 & 0.022 \\
\bottomrule\end{tabular}
\end{table}

\FloatBarrier
\subsection*{From the black silicon images to disks}
\label{app:image-construction}
\begingroup
\setlength{\abovedisplayskip}{5pt plus 1pt minus 2pt}
\setlength{\belowdisplayskip}{5pt plus 1pt minus 2pt}
\setlength{\abovedisplayshortskip}{2pt}
\setlength{\belowdisplayshortskip}{4pt}
We now describe how we obtain the centers and radii of the disks used in Section~\ref{sec:data_analysis}.
Recall that $g(x)\in[0,1]$ denotes the grayscale intensity at the center $x$ of a pixel.
Since we are interested in the dark regions of the image, we first smooth $1-g$ by putting $J=G_1*(1-g)$, where $G_\sigma$ denotes the planar Gaussian kernel with standard deviation $\sigma$.
For $\sigma_k=2+0.8k$, $k\in\{0,\ldots,15\}$, we then compute
$$
 R(x,k)=-\sigma_k^2\Delta(G_{\sigma_k}*J)(x).
$$
Here, we measure all distances in pixels of the original image and use discrete Gaussian derivatives with reflection at the boundary.

The idea is that for an approximately circular dark region, $R(x,k)$ takes a large value near its center for a suitable choice of $\sigma_k$.
Following \cite{Lindeberg1998}, we look for local maxima of $R$ in both space and scale.
We therefore consider all pairs $(x_i,k_i)$ satisfying
$$
 R(x_i,k_i)=\max_{\substack{\|y-x_i\|_\infty\le 1\\|j-k_i|\le 1}}R(y,j)>0.065
$$
and assign to $x_i$ the radius $r_i=\sqrt{2}\,\sigma_{k_i}$.
Here, $y$ ranges over the pixel centers and $j$ over $\{0,\ldots,15\}$.

Since we may detect the same dark region several times, we first discard the smaller of two disks whenever their area of intersection exceeds $45\%$ of the area of the smaller disk.
To each remaining disk, we assign a score by taking the mean of $1-g$ within distance $\max(1.5,0.55r_i)$ of $x_i$ and subtracting one quarter of the mean of $1-g$ in the surrounding annulus extending to radius $1.2r_i$.
We consider the disks scoring above the empirical 12th percentile in decreasing order of their scores and discard a disk if its center lies within distance $0.75\min(r_i,r_j)$ of a previously retained center $x_j$.
Finally, we require $3\le r_i\le22$ and a mean of $1-g$ of at least $0.42$ within distance $\max(2,0.45r_i)$ of $x_i$.

\FloatBarrier
\subsection*{Spatial models for the detected disks}
\label{app:image-references}
Recall that for each image, we condition on the number of detected disks $N$ and randomly assign the observed pairs $(r_i,A_i)$ to the simulated centers.
Under the CSR model, we simply generate $N$ independent uniformly distributed centers in $W$.
For the four remaining models, we put $\lambda=N/|W|$ and $\ell=\lambda^{-1/2}$ and choose the parameters as follows.
\begin{enumerate}[label=(\roman*),nosep]
    \item For both cluster processes, we generate the parents according to a homogeneous Poisson process of intensity $\lambda/4$ and let each parent have an independent Poisson number of offspring with mean four.
    For the Thomas process, we put $\sigma=0.35\ell$, whereas for the Mat\'ern cluster process we put $R_c=0.7\ell$.
    \item For the Mat\'ern type-II hard-core process, we put $h=0.35\ell$ and use a Poisson process of intensity $-\log(1-\lambda\pi h^2)/(\pi h^2)$ before thinning.
    \item For the perturbed square lattice, we translate the lattice $\ell\Z^2$ by a vector uniformly distributed on $[0,\ell)^2$ and rotate it by an independent angle uniformly distributed on $[0,\pi/2)$. We then independently displace each point by a vector uniformly distributed in $B(0,0.2\ell)$.
\end{enumerate}
We extend $W$ by $8\sigma$ and $R_c$ when generating the parents for the Thomas and Mat\'ern cluster processes, respectively, and by $h$ when generating the points for the Mat\'ern type-II process.
For each of the four models, we repeat the simulation until precisely $N$ centers lie in $W$.

\endgroup
\clearpage
\subsection*{Additional results for the black silicon images}
\label{app:image-results}
\begingroup
\setlength{\tabcolsep}{2pt}
\setlength{\intextsep}{6pt}
\setlength{\floatsep}{6pt}
\setlength{\aboverulesep}{1.5pt}
\setlength{\belowrulesep}{1.5pt}
\renewcommand{\arraystretch}{.97}
\captionsetup[table]{font=small,skip=4pt,position=top}
\captionsetup[subtable]{font=small,skip=3pt,position=top}

\begin{table}[!ht]
\centering\footnotesize
\caption{Monte Carlo (MC) and Gaussian (G) $p$-values before the Holm correction.
We use the global statistic $D(V)$ and the quadratic statistic $Q$ based on the
six persistent Betti numbers. Etching times are given in minutes throughout.}
\label{tab:black-silicon-global-pvalues}
\label{tab:black-silicon-joint-pvalues}
\begin{tabular*}{\linewidth}{@{\extracolsep{\fill}}rc*{6}{c}@{}}
\toprule
Time & & \multicolumn{5}{c}{Disk model} & Pixel model\\
\cmidrule(lr){3-7}\cmidrule(l){8-8}
(min) & Test & CSR & Thomas & Mat\'ern cluster & Mat\'ern II & Lattice & Permutation\\
\midrule
\multirow{3}{*}{1.5} & $D(V)$ (MC) & 0.0001 & 0.0001 & 0.0001 & 0.0010 & 0.0001 & 0.0001 \\
 & $Q$ (MC) & 0.0017 & 0.0001 & 0.0001 & 0.0239 & 0.0001 & 0.0001 \\
 & $Q$ (G) & $2.9\cdot 10^{-10}$ & $6.6\cdot 10^{-38}$ & $5.4\cdot 10^{-35}$ & $6.5\cdot 10^{-4}$ & $5.5\cdot 10^{-172}$ & $1.2\cdot 10^{-140}$ \\
\midrule
\multirow{3}{*}{2} & $D(V)$ (MC) & 0.0001 & 0.0001 & 0.0001 & 0.0002 & 0.0131 & 0.0001 \\
 & $Q$ (MC) & 0.0091 & 0.0001 & 0.0001 & 0.0130 & 0.2689 & 0.0001 \\
 & $Q$ (G) & $6.6\cdot 10^{-16}$ & $8.0\cdot 10^{-58}$ & $3.2\cdot 10^{-59}$ & $3.8\cdot 10^{-11}$ & 0.2693 & $1.2\cdot 10^{-182}$ \\
\midrule
\multirow{3}{*}{3} & $D(V)$ (MC) & 0.0001 & 0.0001 & 0.0001 & 0.0001 & 0.0283 & 0.0001 \\
 & $Q$ (MC) & 0.0032 & 0.0018 & 0.0020 & 0.0053 & 0.1120 & 0.0001 \\
 & $Q$ (G) & $1.0\cdot 10^{-8}$ & $3.6\cdot 10^{-26}$ & $1.3\cdot 10^{-30}$ & $1.0\cdot 10^{-6}$ & 0.2546 & $7.8\cdot 10^{-211}$ \\
\midrule
\multirow{3}{*}{5} & $D(V)$ (MC) & 0.0001 & 0.0001 & 0.0001 & 0.0001 & 0.0667 & 0.0001 \\
 & $Q$ (MC) & 0.0046 & 0.0001 & 0.0001 & 0.0233 & 0.1118 & 0.0001 \\
 & $Q$ (G) & $1.3\cdot 10^{-17}$ & $1.5\cdot 10^{-55}$ & $3.7\cdot 10^{-55}$ & $6.8\cdot 10^{-12}$ & 0.0873 & $3.1\cdot 10^{-230}$ \\
\midrule
\multirow{3}{*}{10} & $D(V)$ (MC) & 0.0001 & 0.0001 & 0.0001 & 0.0001 & 0.0019 & 0.0001 \\
 & $Q$ (MC) & 0.0153 & 0.0001 & 0.0002 & 0.0009 & 0.0423 & 0.0001 \\
 & $Q$ (G) & $3.2\cdot 10^{-16}$ & $5.7\cdot 10^{-56}$ & $6.3\cdot 10^{-53}$ & $2.0\cdot 10^{-13}$ & 0.0262 & $8.8\cdot 10^{-188}$ \\
\midrule
\multirow{3}{*}{15} & $D(V)$ (MC) & 0.0004 & 0.0001 & 0.0001 & 0.0023 & 0.0761 & 0.0001 \\
 & $Q$ (MC) & 0.0309 & 0.0131 & 0.0151 & 0.0386 & 0.1318 & 0.0001 \\
 & $Q$ (G) & $2.0\cdot 10^{-4}$ & $6.0\cdot 10^{-13}$ & $3.3\cdot 10^{-12}$ & 0.0032 & 0.0304 & $1.1\cdot 10^{-226}$ \\
\bottomrule
\end{tabular*}
\end{table}

\begin{table}[!ht]
\centering
\caption{Rejection percentages for $Q$ at the $5\%$ level. We use $1000$ independent
realizations per image and model, keeping the original pilot and calibration samples
fixed for both tests. For the $19$ additional pilots, we reuse these realizations and
report the Gaussian rejection percentages and the number of pilots retaining
$r=4,5,6$ eigenvalues of $\widehat\Sigma$. The ranges describe pilot sensitivity
and are not confidence intervals.}
\label{tab:pilot-sensitivity}
\begin{subtable}[t]{.488\linewidth}
\centering\footnotesize
\caption{Disks under CSR}
\label{tab:black-silicon-gaussian-mc}
\setlength{\tabcolsep}{1.65pt}
\begin{tabular*}{\linewidth}{@{\extracolsep{\fill}}rrrrrrrrrr@{}}
\toprule
& \multicolumn{3}{c}{Original} & \multicolumn{3}{c}{19 pilots (G)} & \multicolumn{3}{@{}c@{}}{Pilots by $r$}\\
\cmidrule(lr){2-4}\cmidrule(lr){5-7}\cmidrule(l){8-10}
Time & $r$ & G & MC & Min. & Med. & Max. &
\makebox[13pt][r]{4} & \makebox[13pt][r]{5} & \makebox[13pt][r]{6}\\
\midrule
1.5 & 4 & 14.8 & 6.7 & 6.1 & 10.9 & 21.2 & 19 & 0 & 0 \\
2 & 6 & 5.9 & 6.0 & 5.2 & 6.5 & 8.6 & 0 & 0 & 19 \\
3 & 6 & 6.7 & 4.5 & 6.3 & 6.7 & 8.2 & 0 & 0 & 19 \\
5 & 6 & 8.2 & 6.3 & 7.4 & 9.2 & 11.2 & 0 & 0 & 19 \\
10 & 6 & 7.4 & 5.6 & 6.0 & 7.0 & 11.0 & 0 & 0 & 19 \\
15 & 6 & 10.7 & 4.8 & 6.0 & 8.4 & 11.3 & 0 & 0 & 19 \\
\bottomrule
\end{tabular*}
\end{subtable}%
\hfill
\begin{subtable}[t]{.488\linewidth}
\centering\footnotesize
\caption{Permutation of pixel arrival times}
\label{tab:black-silicon-pixel-gaussian-mc}
\setlength{\tabcolsep}{1.65pt}
\begin{tabular*}{\linewidth}{@{\extracolsep{\fill}}rrrrrrrrrr@{}}
\toprule
& \multicolumn{3}{c}{Original} & \multicolumn{3}{c}{19 pilots (G)} & \multicolumn{3}{@{}c@{}}{Pilots by $r$}\\
\cmidrule(lr){2-4}\cmidrule(lr){5-7}\cmidrule(l){8-10}
Time & $r$ & G & MC & Min. & Med. & Max. &
\makebox[13pt][r]{4} & \makebox[13pt][r]{5} & \makebox[13pt][r]{6}\\
\midrule
1.5 & 5 & 5.0 & 3.9 & 2.2 & 3.6 & 5.8 & 0 & 9 & 10 \\
2 & 6 & 4.3 & 4.8 & 3.0 & 5.0 & 7.3 & 0 & 11 & 8 \\
3 & 5 & 5.7 & 4.1 & 3.0 & 3.9 & 5.8 & 0 & 6 & 13 \\
5 & 6 & 6.0 & 6.0 & 2.9 & 5.3 & 8.3 & 0 & 10 & 9 \\
10 & 6 & 4.1 & 4.9 & 3.1 & 5.1 & 6.6 & 0 & 10 & 9 \\
15 & 6 & 5.3 & 5.3 & 4.0 & 6.2 & 8.2 & 0 & 9 & 10 \\
\bottomrule
\end{tabular*}
\end{subtable}%
\end{table}

\begin{table}[!ht]
\centering\small
\caption{Minimum distances between disk centers in pixels. We count CSR realizations
with a pair closer than $0.75r_{\min}\simeq2.97$ pixels, as the detector cannot
retain both disks. For the perturbed square lattice we give the minimum possible
distance and the $p$-value for $D(V)$ after Holm correction across all $30$ disk tests.}
\label{tab:disk-separation}
\begin{tabular*}{\linewidth}{@{\extracolsep{\fill}}rrrrrrr@{}}
\toprule
\multicolumn{3}{c}{Detected disks} & \multicolumn{2}{c}{CSR with a close pair}
& \multicolumn{2}{c}{Perturbed square lattice}\\
\cmidrule(lr){1-3}\cmidrule(lr){4-5}\cmidrule(l){6-7}
Time (min) & $N$ & Min. distance & Out of $9999$ & \% & Lower bound & Adjusted $p$\\
\midrule
1.5 & 93 & 5.831 & 9896 & 99.0 & 9.939 & 0.0030 \\
2 & 82 & 8.000 & 9745 & 97.5 & 10.585 & 0.0524 \\
3 & 50 & 10.630 & 7313 & 73.1 & 13.555 & 0.0849 \\
5 & 69 & 11.402 & 9252 & 92.5 & 11.539 & 0.1334 \\
10 & 70 & 9.434 & 9278 & 92.8 & 11.456 & 0.0114 \\
15 & 26 & 14.422 & 2997 & 30.0 & 18.798 & 0.1334 \\
\bottomrule
\end{tabular*}
\end{table}
\FloatBarrier
\endgroup

\end{spacing}
\end{document}